\documentclass[12pt]{article}
\usepackage{amsmath,amsfonts,amssymb,amsthm,enumitem}
\usepackage[a4paper,top=2cm,bottom=2cm,left=2.6cm,right=2.6cm]{geometry}
\usepackage{tikz}
\tikzset{
 st/.style={line width=.5pt},
 dt/.style={line width=.75pt,dash pattern=on 0pt off 1.4pt,line cap=round},
 halo/.style={line width=3pt,white},
 bx/.style={draw,line width=.4pt,fill=white,inner sep=1pt,minimum height=7pt,minimum width=8pt,font=\scriptsize},
 lb/.style={font=\scriptsize,inner sep=1pt},
}
\newcommand{\dg}[1]{\begin{tikzpicture}[x=.41cm,y=.41cm,baseline={([yshift=-.55ex]current bounding box.center)}]#1\end{tikzpicture}}
\newcommand{\DgUnit}{\dg{\draw[dt] (0,0)--(0,-1.6);\draw[line width=.4pt,fill=white] (0,0) circle (.17);}}
\newcommand{\DgMult}{\dg{\draw[dt,line join=round] (-.7,0)--(0,-.8)--(.7,0);\draw[dt] (0,-.8)--(0,-1.6);}}
\newcommand{\DgAct}{\dg{\draw[st] (0,0) node[lb,above]{$Y$}--(0,-1.6) node[lb,below]{$Y$};\draw[dt] (.8,0)--(0,-.8);}}
\newcommand{\DgBraid}{\dg{\draw[st] (1,0) node[lb,above]{$Y$} .. controls (1,-.8) and (0,-.8) .. (0,-1.6);
 \draw[halo] (.28,-.62)--(.72,-.98);
 \draw[st] (0,0) node[lb,above]{$X$} .. controls (0,-.8) and (1,-.8) .. (1,-1.6);}}
\newcommand{\DgCoev}{\dg{\draw[st] (0,-1.6) node[lb,below]{$X$}--(0,-.7) arc (180:0:.55)--(1.1,-1.6) node[lb,below]{$X^*$};}}
\newcommand{\DgEv}{\dg{\draw[st] (0,0) node[lb,above]{$X^*$}--(0,-.9) arc (180:360:.55)--(1.1,0) node[lb,above]{$X$};}}
\newcommand{\RhoCore}{\draw[st] (0,0) circle (1);
 \draw[halo] (.552,1.026)--(.247,.807);
 \draw[dt] (1.35,1.6)--(-.996,-.087);
 \draw[dt] (.819,-.574) .. controls (1.25,-.8) and (1.35,-1.1) .. (1.35,-1.6);
 \node[lb] at (-1.35,.6) {$Y$};}
\newcommand{\DgRho}{\dg{\RhoCore}}
\newcommand{\DgTrRho}{\dg{\RhoCore
 \draw[dt] (1.35,-1.6)--(1.35,-1.75) arc (180:360:.5)--(2.35,1.75) arc (0:180:.5)--(1.35,1.6);}}
\newcommand{\DgLoopA}{\dg{\draw[dt] (0,0) circle (.6);}}
\newcommand{\Ring}[2]{\draw[st] (.75,#1) arc (0:180:.75 and .3);
 \draw[halo] (0,#1+.12)--(0,#1+.48);
 \draw[#2] (0,#1+.55)--(0,#1-.55);
 \draw[halo] (-.2,#1-.3)--(.2,#1-.3);
 \draw[st] (-.75,#1) arc (180:360:.75 and .3);}
\newcommand{\DgHopfA}{\dg{\draw[st] (0,1.9) node[lb,above]{$M_i$}--(0,.9);
 \draw[dt] (0,.9)--(0,0);
 \Ring{-.55}{dt}
 \draw[dt] (0,-1.1)--(0,-1.9);
 \node[bx] at (0,.9) {$w$};
 \node[lb] at (-1.5,-.55) {$M_j$};}}
\newcommand{\DgHopfB}{\dg{\draw[st] (0,1.9) node[lb,above]{$M_i$}--(0,1.3);
 \Ring{.75}{st}
 \draw[st] (0,.2)--(0,-.6);
 \draw[dt] (0,-.6)--(0,-1.9);
 \node[bx] at (0,-.6) {$w$};
 \node[lb] at (-1.5,.75) {$M_j$};}}
\newcommand{\DgW}{\dg{\draw[st] (0,1.1) node[lb,above]{$M_i$}--(0,0);
 \draw[dt] (0,0)--(0,-1.1);
 \node[bx] at (0,0) {$w$};}}
\newcommand{\DgTrA}{\dg{\draw[dt] (0,0)--(0,-.9) arc (180:360:.6)--(1.2,.9) arc (0:180:.6)--(0,0);
 \node[bx] at (0,0) {$T$};}}
\newcommand{\DgTrC}{\dg{\draw[dt] (0,1.5)--(0,-1.5);
 \draw[st] (0,-1.5)--(0,-2.3) arc (180:360:.7)--(1.4,2.3) arc (0:180:.7)--(0,1.5);
 \node[bx] at (0,1.5) {$u_{ia}$};
 \node[bx] at (0,0) {$T$};
 \node[bx] at (0,-1.5) {$v_{ia}$};
 \node[lb] at (-.7,-2.4) {$M_i$};}}
\newcommand{\DgFA}{\dg{\draw[dt] (0,1.3)--(0,.6);
 \Ring{.05}{dt}
 \draw[dt] (0,-.5)--(0,-.9) arc (180:360:1)--(2,2.1) arc (0:180:1)--(0,1.3);
 \node[bx] at (0,1.3) {$\rho([Y])$};
 \node[lb] at (-1.5,.05) {$M_j$};}}
\newcommand{\DgHopfLink}{\dg{\draw[st] (0,.55)--(0,1.0) arc (180:0:.65)--(1.3,-1.0) arc (360:180:.65)--(0,-.55);
 \Ring{0}{st}
 \node[lb] at (-1.5,0) {$M_j$};
 \node[lb] at (-.7,1.1) {$M_i$};}}
\usepackage[hidelinks]{hyperref}
\allowdisplaybreaks
\numberwithin{equation}{section}
\DeclareMathOperator{\FP}{FPdim}
\DeclareMathOperator{\qdim}{qdim}
\DeclareMathOperator{\QDim}{QDim}
\DeclareMathOperator{\Irr}{Irr}
\DeclareMathOperator{\Rep}{Rep}
\DeclareMathOperator{\End}{End}
\DeclareMathOperator{\Hom}{Hom}
\DeclareMathOperator{\Aut}{Aut}
\DeclareMathOperator{\tr}{tr}
\DeclareMathOperator{\ord}{ord}
\DeclareMathOperator{\sgn}{sgn}
\makeatletter
\DeclareRobustCommand{\qed}{\ifmmode\mathqed\else\leavevmode\unskip\penalty\@M\hbox{}\nobreak\hfill\quad\hbox{\qedsymbol}\fi}
\makeatother
\makeatletter
\def\thm@space@setup{\thm@preskip=8pt plus 3pt minus 4pt\relax\thm@postskip=\thm@preskip}
\makeatother
\hypersetup{
	pdftitle={Fusion Traces, Twisted Verlinde Formula and Holomorphic Extensions for Vertex Operator Algebras},
	pdfsubject={Mathematics Subject Classification: 17B69},
	pdfkeywords={Vertex operator algebras, quantum dimensions, fusion traces, conformal extensions, orbifolds, twisted modules, Verlinde formula, modular invariance}
}
\begin{document}
	\def \cA{\mathcal{A}}
	\def \cB{\mathcal{B}}
	\def \cC{\mathcal{C}}
	\def \cD{\mathcal{D}}
	\def \cE{\mathcal{E}}
	\def \cH{\mathcal{H}}
	\def \cM{\mathcal{M}}
	\def \cT{\mathcal{T}}
	\def \one{\mathbf{1}}
	\def \id{\mathrm{id}}
	\def \VecCat{\mathrm{Vec}}

	\newtheorem{thm}{Theorem}[section]
	\newtheorem{prop}[thm]{Proposition}
	\newtheorem{coro}[thm]{Corollary}
	\newtheorem{conj}[thm]{Conjecture}
	\newtheorem{example}[thm]{Example}
	\newtheorem{lem}[thm]{Lemma}
	\newtheorem{rem}[thm]{Remark}
	\newtheorem{de}[thm]{Definition}
	\newtheorem{hy}[thm]{Hypothesis}
	\newtheorem{question}[thm]{Question}
	\makeatletter \@addtoreset{equation}{section}
	\def\theequation{\thesection.\arabic{equation}}
	\makeatother
	\renewcommand{\thefootnote}{\fnsymbol{footnote}}

	\begin{center}
		{\Large \bf Fusion Traces, Twisted Verlinde Formula\linebreak and Holomorphic Extensions for\linebreak Vertex Operator Algebras}
	\end{center}

\begin{center}
{Yuhan Gu\\
gyh.guyuhan@outlook.com\\
Department of Mathematics\\
Shanghai University, Shanghai 200444, China}
\end{center}

\begin{center}
{Wenbin Jiang\\
jiangwenbin8899@163.com\\
Department of Mathematics\\
Shanghai University, Shanghai 200444, China}
\end{center}

	\begin{abstract}
		Let $V$ be a strongly rational vertex operator algebra and $A$ a conformal extension of $V$ which is a condensable algebra in the module category of $V$. The right $A$-modules act on $A$ by fusion, and the graded traces of these operators are called fusion traces. There are three main results in this paper. Firstly, it is proved that the modular inversion of a fusion trace is an explicit combination of characters of $V$-modules, and it gives a criterion for $V$ to be the fixed-point subalgebra of a finite group. Secondly, the modular inversion is extended to right $A$-modules which lift to the Drinfeld center, and the twisted Verlinde formula is proved for every finite group of automorphisms of a strongly rational vertex operator algebra. Thirdly, it is proved that if a strongly rational vertex operator algebra realizes the Drinfeld center of a spherical fusion category, then the canonical algebra gives a holomorphic conformal extension only if all spherical dimensions in this fusion category are positive.
	\end{abstract}



	\section{Introduction}\label{sec:intro}

	Let $(V,Y,\one,\omega)$ be a strongly rational vertex operator algebra (VOA) of central charge $c$, that is, $V$ is simple, of CFT type (i.e., $V=\bigoplus_{n\ge0}V_n$ with $V_0=\mathbb{C}\one$), self-contragredient, rational and $C_2$-cofinite. It is known that such VOAs are regular \cite{ABD}. Let $M_0=V,M_1,\ldots,M_{r-1}$ be the simple ordinary $V$-modules, and we call $0,1,\ldots,r-1$ the simple labels. The ordinary $V$-modules form a modular tensor category $\cC=\Rep(V)$, and the Verlinde formula \cite{Verlinde} holds in $\cC$ \cite{HuangV,HuangR}. Let $q=e^{2\pi\mathrm i\tau}$ with $\tau$ in the upper half-plane $\mathbb{H}$, and let $Z_M(\tau)=\tr_Mq^{L(0)-\frac{c}{24}}$ be the character of an ordinary $V$-module $M$. We denote the lowest weight of $M_i$ by $h_i$, and set $a_i(n)=\dim(M_i)_{h_i+n}$, with $a_i(n)=0$ for $n<0$. It was proved in \cite{Z,DLM2} that the characters converge and their span carries a representation of $SL_2(\mathbb{Z})$, and the $S$-matrix of the characters equals the normalized ribbon matrix up to a sign and the duality permutation \cite{DLN,MR}. In particular,
	\[
	Z_i(\tau):=Z_{M_i}(\tau)=q^{h_i-\frac{c}{24}}\sum_{n\ge0}a_i(n)q^n=\sum_j S_{ij}Z_j\Bigl(-\frac{1}{\tau}\Bigr),
	\]
	and as $\tau=\mathrm iy\to0$, the growth of $Z_i(\tau)$ is determined by the lowest weight appearing on the right side, which may be attained away from the vacuum.

	When every nonvacuum simple $V$-module has positive lowest weight, the quantum dimensions in \cite{DJX} are defined as limits of normalized characters. It was proved in \cite{GS} that they are also the limits of ratios of graded dimensions and of their partial sums. We extend these comparisons to objects with multiplicities and arbitrary reference modules, and the common value is called a relative quantum dimension.

	Now let $A$ be a condensable algebra in $\cC$, which corresponds to a conformal extension $V\subset A$ \cite{HKL,CKM2}. We denote the category of right $A$-modules by $\cC_A$ \cite{KO,DMNO,DNO}, and let $\cC_A^0$ be the subcategory of local $A$-modules; see Section~\ref{ss:modcat} for these notions. The complexified Grothendieck ring $K(\cC_A)$ acts on $A$ by the fusion action $\rho$ in \cite{DNRXa}, and the corresponding orbifold theory was developed in \cite{DNRXb}. For $z\in K(\cC_A)$, we call
	\[
	F_z(\tau):=\tr_A\bigl(\rho(z)q^{L(0)-\frac{c}{24}}\bigr)
	\]
	the fusion trace of $z$. We denote by $d_A(Y)$ the spherical dimension of $Y\in\cC_A$, by $d(A)$ the spherical dimension of $A$ in $\cC$, by $\underline Y$ the $V$-module underlying $Y$, and by $\Irr(\cD)$ the set of isomorphism classes of simple objects of a semisimple category $\cD$. For $Y\in\cC_A$ and a simple label $j$, let
	\[
	n_j([Y]):=\sum_{L\in\Irr(\cC_A^0)}d_A(L)\,[\underline{Y\otimes_AL}:M_j],
	\]
	and we extend $n_j$ linearly to $K(\cC_A)$.

	\begin{thm}\label{main:fusion}
		Let $V\ne\mathbb{C}\one$ be strongly rational, and let $V\subset A$ be a finite conformal extension of CFT type such that $A$ is condensable in $\Rep(V)$. Then for every $z\in K(\cC_A)$ and $\tau\in\mathbb{H}$,
		\begin{equation}\label{eq:maininv}
		F_z(\tau)=S_{00}d(A)\sum_j n_j(z)Z_j\Bigl(-\frac{1}{\tau}\Bigr).
		\end{equation}
		In particular, for every right $A$-module $Y$,
		\[
		F_{[Y]}(\tau)=S_{00}d(A)\sum_{L\in\Irr(\cC_A^0)}d_A(L)\,Z_{\underline{Y\otimes_AL}}\Bigl(-\frac{1}{\tau}\Bigr).
		\]
	\end{thm}

	To prove Theorem~\ref{main:fusion}, we combine an identity for generalized Frobenius-Schur indicators in \cite{DNRXa} with modular invariance. The same method inverts the graded traces of the action of $K(\cC_A)$ on a right $A$-module which lifts to the Drinfeld center of $\cC_A$, and this idea comes from the tube algebra \cite{Ocneanu,Izumi}. Taking $A$ as the reference module of relative quantum dimensions, we define
	$$\tau_A(T):=\lim\limits_{n\to\infty}\frac{\tr_{A_n}T}{\dim A_n}\quad\text{for }T\in\End_V(A).$$
	Let $q'=e^{-\frac{2\pi\mathrm i}{\tau}}$. We show that the leading coefficient of \eqref{eq:maininv} in powers of $q'$, normalized by its value at $z=1$, is equal to $\tau_A(\rho(z))$.

	When the vacuum alone has lowest weight, we show that $\tau_A(\rho(z))=n_0(z)$. Thus $\tau_A(T)$ is the coefficient of $\id_A$ when $T\in\End_V(A)$ is expanded in the basis of \cite{DNRXb} indexed by the components, i.e., the indecomposable $\cC_A^0$-bimodule subcategories of $\cC_A$, and this basis is orthogonal with respect to $\tau_A$. We write $A=\bigoplus_iW_i\otimes M_i$ with $W_i=\Hom_V(M_i,A)$, and let $m_i=\dim W_i$. We denote by $\Aut^{\mathrm{alg}}_\cC(A)$ the group of automorphisms of $A$ fixing $V$ pointwise \cite{HKL,DNRXb}, by $\cC_A(\sigma)$ the category of $\sigma$-twisted right $A$-modules, and by $d_i$ the spherical dimension of $M_i$. When the vacuum alone has lowest weight, $d_i=\qdim_VM_i$ and $d(A)=\qdim_VA$, where $\qdim_V$ is the quantum dimension in \cite{DJX}.

	\begin{thm}\label{main:orbifold}
		Let $V\ne\mathbb{C}\one$ be a strongly rational VOA such that every nonvacuum simple $V$-module has positive lowest weight, and let $V\subset A$ be a finite conformal extension of CFT type such that $A$ is condensable in $\Rep(V)$. Then the following are equivalent.
		\begin{enumerate}[
			label=\textup{(\roman*)},
			leftmargin=*,
			itemsep=0pt,
			topsep=0pt,
			parsep=0pt
			]
			\item $V=A^G$ for a finite group $G$ of automorphisms of $A$.
			\item $m_i=d_i$ whenever $m_i>0$.
			\item $\dim\End_V(A)=d(A)$.
			\item $X^*\otimes_AX$ is local for every simple right $A$-module $X$.
			\item $\qdim_VA\le|\Aut^{\mathrm{alg}}_\cC(A)|$.
		\end{enumerate}
		In this case $G=\Aut^{\mathrm{alg}}_\cC(A)$, $|G|=d(A)$ and $\cC_A=\bigoplus_{g\in G}\cC_A(g)$.
	\end{thm}

	The implication from (i) to (ii) is the multiplicity formula in \cite{DJX}, and the equivalence of (i) and (iv) follows from \cite{DNRXa,DNRXb}. We prove the converse implications by comparing the number $\sum_im_i^2$ of components with the sum $d(A)=\sum_im_id_i$ of their dimensions relative to $\dim(\cC_A^0)$. We also show that $|\Aut^{\mathrm{alg}}_\cC(A)|\le\dim\End_V(A)\le\qdim_VA$, so (v) means that $\qdim_VA=|\Aut^{\mathrm{alg}}_\cC(A)|$. For fields, a finite extension is the fixed field of a finite group if and only if its degree is equal to the order of its automorphism group, and it is believed in \cite{DJX} that this also holds for VOAs. The equivalence of (i) and (v) is exactly this equivalence when the vacuum alone has lowest weight. For conformal nets, every finite index subnet is the fixed-point net of a unique finite hypergroup, whose weights are at least one, add up to the index, and are all equal to one if and only if it is a group \cite{Bi}.

	Now let $G$ be a finite group of automorphisms of a strongly rational VOA $A$, and let $V=A^G$, which is strongly rational by \cite{Riesen2}; see also \cite{Miy,CM} for solvable $G$. Then $\cC_A=\bigoplus_{g\in G}\cC_A(g)$, where $\cC_A(g)$ consists of the $g$-twisted $A$-modules and $\cC_A(1)=\cC_A^0\simeq\Rep(A)$ \cite{McR,DNRXb}. Every irreducible untwisted $A$-module $P$ has a canonical lift to the Drinfeld center of $\cC_A$, so $K(\cC_A)$, including the classes of twisted $A$-modules, acts on $P$ by an action $\rho_P$. For $k\in G$, let $P\circ k$ be the module $P$ with the action of $A$ twisted by $k$, and let $G_P=\{k\in G:P\circ k\cong P\}$ be the stabilizer of $P$. We choose unitary $V$-linear automorphisms $\varphi_P(k)$ of $P$, $k\in G_P$, such that for $k,l\in G_P$ and $a\in A$,
	\[
	\varphi_P(k)Y_P(a,z)\varphi_P(k)^{-1}=Y_P(ka,z),\quad \varphi_P(k)\varphi_P(l)=\gamma_P(k,l)\varphi_P(kl).
	\]
	Here $Y_P$ is the vertex operator of $P$, and $\gamma_P$ is the multiplier of the projective representation of $G_P$ on $P$ in orbifold theory \cite{DY,MT,DRX}. For $h\in G$, we show that a simple $Y\in\cC_A(h)$ acts by $\rho_P([Y])=\psi_P(Y)\varphi_P(h)$ for a scalar $\psi_P(Y)$, which is zero unless $h\in G_P$, and that $K(\cC_A)\cong\bigoplus_P\mathbb{C}^{\gamma_P}[G_P]$ as algebras, where $\mathbb{C}^{\gamma_P}[G_P]$ is a twisted group algebra. Let $\Irr(\cC_A^0)^h=\{P\in\Irr(\cC_A^0):h\in G_P\}$, and let $S^A_{00}$ be the vacuum entry of the $S$-matrix of $A$. For simple $X\in\cC_A(h)$ and $P\in\Irr(\cC_A^0)^h$, we define $S_{X,P}:=S^A_{00}d_A(P)\psi_P(X)$.

	\begin{thm}\label{main:verlinde}
		Let $G$ be a finite group of automorphisms of a strongly rational VOA $A$, and let $V=A^G$. For $g,h\in G$ and simple $X\in\cC_A(g)$, $Y\in\cC_A(h)$ and $Z\in\cC_A(gh)$,
		\[
		\dim\Hom_{\cC_A}(Z,X\otimes_AY)=\sum_{P\in\Irr(\cC_A^0)^g\cap\Irr(\cC_A^0)^h}\gamma_P(g,h)\,\frac{S_{X,P}\,S_{Y,P}\,\overline{S_{Z,P}}}{S_{A,P}}.
		\]
	\end{thm}

	The numbers $S_{X,P}$ also give the modular transformations of the trace functions on twisted $A$-modules. For $v\in A$ homogeneous of weight $\mathrm{wt}[v]$ for the operator $L[0]$ in \cite{Z}, we denote by $o(v)$ the degree-zero component of the vertex operator of $v$. Let $h\in G$ and $v\in A^{\langle h\rangle}$. For simple $X\in\cC_A(h)$ with contragredient module $X^*$ and for $P\in\Irr(\cC_A^0)^h$, we put $Z_{X^*}(v,\tau)=\tr_{X^*}o(v)q^{L(0)-\frac{c}{24}}$ and $Z_P(v,(1,h),\tau)=\tr_Po(v)\varphi_P(h)q^{L(0)-\frac{c}{24}}$.

	\begin{thm}\label{main:smatrix}
		Let $G$ be a finite group of automorphisms of a strongly rational VOA $A$, let $V=A^G$ and $h\in G$, and let $X\in\cC_A(h)$ be simple. For homogeneous $v\in A^{\langle h\rangle}$,
		\[
		Z_{X^*}\Bigl(v,-\frac1\tau\Bigr)=\tau^{\mathrm{wt}[v]}\sum_{P\in\Irr(\cC_A^0)^h}S_{X,P}\,Z_P(v,(1,h),\tau),
		\]
		The functions $(v,\tau)\mapsto Z_P(v,(1,h),\tau)$, $P\in\Irr(\cC_A^0)^h$, are linearly independent, and $(S_{X,P})_{X,P}$ is a unitary square matrix.
	\end{thm}

	Thus $S_{X,P}$ is the entry at $(X^*,P)$ of the orbifold $S$-matrix in \cite{DLM2}, and Theorem~\ref{main:verlinde} is the twisted Verlinde formula for an arbitrary finite group $G$. This formula was found in conformal field theory for groups of order two \cite{BFS}, and proved in \cite{DLtw} for groups of prime order and in \cite{JiangSun,JiangSun2} for cyclic groups and $C_p\times C_p$; see also \cite{Zu}. In general, the multipliers cannot be omitted. A genus-zero Verlinde formula with $2$-cocycles was proved in \cite{DM} for $G$-crossed modular categories \cite{Turaev,KiG}, and $\cC_A$ is a $G$-crossed braided fusion category \cite{Ki,Mu,McR}; see also \cite{BBCW}. We realize the twisted characters in \cite{DM} by fusion operators on untwisted $A$-modules, and identify their cocycles with the multipliers $\gamma_P$.

	We say that a modular tensor category with a specified ribbon structure is realized by a strongly rational VOA $V$ if it is ribbon equivalent to $\Rep(V)$. The Drinfeld center $Z(\cA)$ of a spherical fusion category $\cA$ is modular \cite{Muger}. Let $I$ be the right adjoint of the forgetful functor $Z(\cA)\to\cA$. Then the canonical algebra $B=I(\one)$ recovers $\cA$ as its category of right $B$-modules \cite{DMNO,Ostrik}. A strongly rational VOA is called holomorphic if it has no simple modules other than itself, and we denote by $d_x$ the spherical dimension of $x\in\cA$. For a strongly rational VOA $V$ and a ribbon equivalence $\Phi\colon Z(\cA)\to\Rep(V)$, we write $\Phi(B)=\bigoplus_jm_jM_j$, where $M_0=V$.

	\begin{thm}\label{main:center}
		Let $\cA$ be a spherical fusion category, let $V$ be a strongly rational VOA, and let $\Phi\colon Z(\cA)\to\Rep(V)$ be a ribbon equivalence. Then the algebra $\Phi(B)$ gives a holomorphic conformal extension of $V$ if and only if $h_j>0$ for every $j\ne0$ with $m_j>0$. In this case $d_x>0$ for every simple $x\in\cA$.
	\end{thm}

	In the proof, we express the spherical dimension of a simple object of the center as a limit of positive ratios of characters. It was proved in \cite{MRII} that the lowest weights are nonnegative for strongly rational VOAs which realize twisted Drinfeld doubles and have holomorphic conformal extensions. We show that if all simple $V$-modules have positive spherical dimensions, then their lowest weights are nonnegative, and get the following corollary.

	\begin{coro}\label{main:holo}
		Let $V\subseteq W$ be a conformal extension of strongly rational VOAs with $W$ holomorphic. Then every simple $V$-module has positive spherical dimension and nonnegative lowest weight.
	\end{coro}

	In rational conformal field theory, related questions are about twisted partition functions and topological defect lines \cite{PZ,FFRS,CLSWY,CRZ}, noninvertible symmetries of holomorphic chiral algebras \cite{Ray,BKN}, and hypergroup symmetries \cite{GR}.

	This paper is organized as follows: Section~\ref{sec:pre} recalls known results, and Section~\ref{sec:relative} develops relative quantum dimensions. Theorems~\ref{main:fusion} and~\ref{main:orbifold} are proved in Section~\ref{sec:trace}, Theorems~\ref{main:verlinde} and~\ref{main:smatrix} in Sections~\ref{sec:lift} and~\ref{sec:verlinde}, and Theorem~\ref{main:center} and Corollary~\ref{main:holo} in Section~\ref{sec:center}. Section~\ref{sec:examples} gives examples and two open questions.



	\section{Preliminaries}\label{sec:pre}

	In this section, we recall some results from the literature which are needed later. We refer to \cite{FLM,LL} for the basic theory of vertex operator algebras, to \cite{DJX} for quantum dimensions, to \cite{EGNO} for tensor categories, to \cite{DNRXa,DNRXb} for the fusion action, and to \cite{DLMc,DLM2,DRX,McR} for orbifold theory. Throughout this paper, the ground field is $\mathbb{C}$.

	Now we recall twisted modules \cite{DLMtw,DLM2}. Let $V$ be a vertex operator algebra, and let $g$ be an automorphism of $V$ of finite order $T$. Then $V=\bigoplus_{r=0}^{T-1}V^r$ with $V^r=\{v\in V\mid gv=e^{-\frac{2\pi\mathrm ir}{T}}v\}$. We write $\delta(z)=\sum_{n\in\mathbb{Z}}z^n$, and a binomial $(z_1-z_2)^m$ is expanded in nonnegative integral powers of the second variable.

	\begin{de}\label{d:twisted}{\em
		A \emph{weak $g$-twisted $V$-module} is a vector space $M$ equipped with a linear map
		\[
		\begin{aligned}
		Y_M(\cdot,z)\colon V&\to(\End M)[[z^{\frac1T},z^{-\frac1T}]],\\
		v&\mapsto Y_M(v,z)=\sum_{n\in\frac1T\mathbb{Z}}v_nz^{-n-1},
		\end{aligned}
		\]
		such that for $0\le r\le T-1$, $u\in V^r$, $v\in V$ and $w\in M$, we have $Y_M(u,z)=\sum_{n\in\frac rT+\mathbb{Z}}u_nz^{-n-1}$, $u_nw=0$ for $n\gg0$, $Y_M(\one,z)=\id_M$, and the twisted Jacobi identity
		\[
		\begin{aligned}
		&z_0^{-1}\delta\Bigl(\frac{z_1-z_2}{z_0}\Bigr)Y_M(u,z_1)Y_M(v,z_2)-z_0^{-1}\delta\Bigl(\frac{z_2-z_1}{-z_0}\Bigr)Y_M(v,z_2)Y_M(u,z_1)\\
		&\qquad=z_2^{-1}\Bigl(\frac{z_1-z_0}{z_2}\Bigr)^{-\frac rT}\delta\Bigl(\frac{z_1-z_0}{z_2}\Bigr)Y_M(Y(u,z_0)v,z_2).
		\end{aligned}
		\]
		An \emph{admissible $g$-twisted $V$-module} is a weak $g$-twisted $V$-module $M$ with a grading $M=\bigoplus_{n\in\frac1T\mathbb{Z}_{\ge0}}M(n)$ such that $v_mM(n)\subseteq M(n+\mathrm{wt}\,v-m-1)$ for homogeneous $v\in V$. An \emph{(ordinary) $g$-twisted $V$-module} is a weak $g$-twisted $V$-module $M=\bigoplus_{\lambda\in\mathbb{C}}M_\lambda$, where $M_\lambda=\{w\in M\mid L(0)w=\lambda w\}$ and $Y_M(\omega,z)=\sum_{n\in\mathbb{Z}}L(n)z^{-n-2}$, such that $\dim M_\lambda<\infty$ for all $\lambda$ and, for each $\lambda$, $M_{\lambda+\frac nT}=0$ for all sufficiently negative integers $n$.}
	\end{de}
	For $g=1$, we get weak, admissible and ordinary $V$-modules. By a $g$-twisted $V$-module we always mean an ordinary one. We say that $V$ is \emph{$g$-rational} if every admissible $g$-twisted $V$-module is a direct sum of irreducible ones, and \emph{rational} if it is $1$-rational. For a $g$-twisted $V$-module $M$, the restricted dual $M'=\bigoplus_{\lambda\in\mathbb{C}}M_\lambda^*$ with
	\[
	\langle Y_{M'}(v,z)w',w\rangle=\bigl\langle w',Y_M\bigl(e^{zL(1)}(-z^{-2})^{L(0)}v,z^{-1}\bigr)w\bigr\rangle
	\]
	is a $g^{-1}$-twisted $V$-module, which is called the contragredient module of $M$.

	\subsection{Characters, Fusion and Modular Data}

	In this subsection, we recall the modular transformation of characters, which tells us which weights govern a character near the cusp $0$. The normalized columns of its matrix give the characters of the fusion ring.

	The convergence and the modular invariance of the characters were proved in \cite{Z,DLM2}.

	\begin{thm}\label{p:conv}
		For a strongly rational VOA the series defining the ordinary characters converge absolutely on $\mathbb{H}$.
	\end{thm}
	Note that the characters are specializations of genus-one trace functions, and the modular group acts on these functions \cite{Z,DLN}. We denote the resulting representation by $\rho_V$.
	\begin{thm}\label{p:zhu}
		The genus-one trace functions of a strongly rational VOA transform under $SL_2(\mathbb{Z})$. In particular, for every $\gamma\in SL_2(\mathbb{Z})$ and every simple label $i$, the ordinary characters satisfy
		\[
		Z_i(\gamma\tau)=\sum_j\rho_V(\gamma)_{ij}Z_j(\tau),\quad
		Z_i(\tau+1)=\exp\Bigl(2\pi\mathrm i\Bigl(h_i-\frac{c}{24}\Bigr)\Bigr)Z_i(\tau),
		\]
		where $j$ runs over the simple labels.
	\end{thm}
	The same result holds for trace functions with an inserted vector \cite{Z,DLN}, and these functions can distinguish the simple $V$-modules \cite{Z}. For $u\in V$ homogeneous of weight $\mathrm{wt}[u]$ with respect to the operator $L[0]$ in \cite{Z}, we put $Z_i(u,\tau)=\tr_{M_i}o(u)q^{L(0)-\frac{c}{24}}$, where $o(u)$ is the degree-zero component of $Y_{M_i}(u,z)$. Then $Z_i(\one,\tau)=Z_i(\tau)$.
	\begin{thm}\label{p:zhuins}
		For $\gamma=\left(\begin{smallmatrix}a&b\\c&d\end{smallmatrix}\right)\in SL_2(\mathbb{Z})$, homogeneous $u\in V$ and every simple label $i$,
		\[
		Z_i(u,\gamma\tau)=(c\tau+d)^{\mathrm{wt}[u]}\sum_j\rho_V(\gamma)_{ij}Z_j(u,\tau),
		\]
		where $j$ runs over the simple labels, and $\rho_V$ is the representation of Theorem~\ref{p:zhu}, which does not depend on $u$. Moreover, the functions $(u,\tau)\mapsto Z_i(u,\tau)$ of the simple $V$-modules $M_i$ are linearly independent.
	\end{thm}
	Note that the representation acts on the labelled trace functions, and two of their specializations to ordinary characters may be equal. To compare it with the fusion rules, now we recall the categorical structure on $V$-modules. In this structure, the $S$-matrix of the characters becomes a normalized double braiding \cite{HuangR}.
	\begin{thm}\label{p:ribbon}
		The ordinary modules of a strongly rational VOA form a modular tensor category. Its twist is $e^{2\pi\mathrm i L(0)}$, and the contragredient module is the categorical dual.
	\end{thm}
	For the simple objects $X_i$ of a modular category, we denote their spherical dimensions (also called categorical dimensions) by $d_i$, and denote the braiding by $c_{X,Y}$. Without unitarity, a spherical dimension may be negative, but its square is still positive \cite{ENO}.
	\begin{prop}\label{p:square}
		The squared norm of a simple object of a fusion category over $\mathbb{C}$ is totally positive. For a spherical structure it is the square of the spherical dimension of the simple object.
	\end{prop}
	Hence $D=\sqrt{\sum_id_i^2}>0$, and for objects $X,Y$ we use the convention
	\[
	s_{X,Y}:=\frac{1}{D}\tr(c_{Y,X}c_{X,Y}),\quad s_{ij}:=s_{X_i,X_j}=\frac{1}{D}\tr_{X_i\otimes X_j}
	(c_{X_j,X_i}c_{X_i,X_j}),\quad s_{0j}=\frac{d_j}{D}.
	\]
	For a simple label $i$, we denote by $i^*$ the label of the dual $X_i^*$, and for $V$-modules, $M_{i^*}$ is the contragredient module of $M_i$ by Theorem~\ref{p:ribbon}. It is known that the square of $s$ is the duality permutation, and its normalized columns are the characters of the fusion ring \cite{EGNO,DNRXa}.
	\begin{prop}\label{p:s}
		The matrix $s$ is symmetric, and for all simple labels $i,j$, we have $s_{i^*,j^*}=s_{ij}$ and $(s^2)_{ij}=\delta_{i,j^*}$. Sending a simple label $\ell$ to the function $i\mapsto\frac{s_{i\ell}}{s_{0\ell}}$ gives a bijection onto the set of characters of the fusion ring.
	\end{prop}
	Let $N_{ij}^k=[M_i\otimes M_j:M_k]$ be the fusion coefficients of $V$. For a VOA, the fusion matrices $(N_{ij}^k)_{j,k}$ are also diagonalized by the $S$-matrix $S=\rho_V(\left(\begin{smallmatrix}0&-1\\1&0\end{smallmatrix}\right))$ of the characters, and this $S$-matrix is defined without using the braiding \cite{HuangV}.
	\begin{thm}\label{p:verlinde}
		The fusion matrices are simultaneously diagonalized by $S$. More precisely, for all simple labels $i,j,\ell$,
		\[
		\sum_k N_{ij}^k S_{k\ell}
		=\frac{S_{i\ell}S_{j\ell}}{S_{0\ell}}.
		\]
	\end{thm}
	Let $\theta_i$ be the twist of $M_i$, and let $\xi_{\cC}=\frac{1}{D}\sum_i d_i^2\theta_i$. The following proposition from \cite{DLN,MR} shows that the two matrices differ only by a sign and the duality permutation, and this sign is related to the central charge.
	\begin{prop}\label{p:sign}
		For a strongly rational VOA, $S_{ij}=\epsilon s_{i^*,j}$ for all simple labels $i,j$, where $\epsilon=\pm1$, and the sign satisfies $e^{\frac{\pi\mathrm i c}{4}}=\epsilon\xi_{\cC}$.
	\end{prop}
	Since $d_{i^*}=d_i$, and $s$ is symmetric with $s_{i^*,j}=s_{i,j^*}$ by Proposition~\ref{p:s}, we have $S_{ji}=S_{ij}$, $S_{00}=\frac{\epsilon}{D}$, $S_{00}^2D^2=1$, $S_{i0}=S_{00}d_i$, $\sum_kS_{ik}S_{kj}=\sum_ks_{i^*,k}s_{k,j^*}=\delta_{i,j^*}$ and $\frac{S_{i\ell}}{S_{0\ell}}=\frac{s_{i\ell^*}}{s_{0\ell^*}}$. Hence Proposition~\ref{p:s} also holds for $S$ in place of $s$. In particular, $S^2$ is the permutation matrix of $i\mapsto i^*$, and hence $(S^{-1})_{ij}=S_{i^*,j}$. Since contragredient $V$-modules have the same character, we have $Z_{i^*}=Z_i$, and Theorem~\ref{p:zhu} gives
	\begin{equation}\label{eq:charS}
	Z_j\Bigl(-\frac{1}{\tau}\Bigr)=\sum_iS_{ij}Z_i(\tau)=\sum_iS_{i^*,j}Z_i(\tau),\quad Z_k(\tau)=\sum_jS_{kj}Z_j\Bigl(-\frac{1}{\tau}\Bigr).
	\end{equation}

	\subsection{Character Asymptotics}

	The first term of a transformed character controls the graded multiplicities through a Tauberian argument. Here we assume $V\ne\mathbb{C}\one$, and let $b_i(q')^{r_i}$ be the first term of $Z_i(\tau)=\sum_jS_{ij}Z_j(-\frac{1}{\tau})$ in powers of $q'$ after collecting equal exponents. The analytic results needed in this argument were obtained in \cite{GS}. The first one is the eventual monotonicity of the coefficients, which we need in order to pass from cumulative grades to single grades.

	\begin{prop}\label{p:monotone}
		If $i\ne0$, then $a_i(n+1)\ge a_i(n)\ge1$ for all $n\ge0$. Moreover $a_0(n+1)\ge a_0(n)$ for $n\ge1$, and $a_0(n)\ge1$ for $n\ge2$. In particular, for every simple label $i$ there exists $n_i$ such that $a_i(n+1)\ge a_i(n)\ge1$ for $n\ge n_i$.
	\end{prop}
	For functions in a limiting range, $f\sim g$ means $\frac{f}{g}\to1$, and $f=O(g)$ means that $|f|\le C|g|$ in that range for a constant $C>0$. The following lemma about the leading term at the cusp $0$ is also from \cite{GS}.
	\begin{lem}\label{p:first}
		Each first term exists and has $b_i>0$ and $r_i<0$. In particular, for $\tau=\mathrm iy$, we have $Z_i(\tau)\sim b_i(q')^{r_i}$ as $y\to0^{+}$.
	\end{lem}
	The following Tauberian theorem in \cite{Ingham,BJM} gives the asymptotics of the coefficients and of their partial sums.
	\begin{thm}\label{p:ingham}
		Let $R(q)=\sum_{n\ge0}c_nq^n$ have nonnegative coefficients and radius of convergence at least one. Suppose that $R(e^{-t})\sim be^{\frac{\gamma}{t}}$ as $t\to0^{+}$, with $b,\gamma>0$, and that for each $\Delta>0$, $R(e^{-z})=O_\Delta(e^{\frac{\gamma}{|z|}})$ as $z\to0$ in the angular region $|\operatorname{Im}(z)|\le\Delta\operatorname{Re}(z)$, $\operatorname{Re}(z)>0$. Then, as $N\to\infty$,
		\[
		\sum_{n=0}^N c_n\sim\frac{b\,e^{2\sqrt{\gamma N}}}{2\sqrt\pi\,\sqrt[4]{\gamma N}}.
		\]
		If $c_n\le c_{n+1}$ for all $n$, then $c_n\sim\frac{b\sqrt[4]{\gamma}\,e^{2\sqrt{\gamma n}}}{2\sqrt\pi\,\sqrt[4]{n^3}}$ as $n\to\infty$.
	\end{thm}
	We write $\tau=x+\mathrm iy$. On the imaginary axis $\tau=\mathrm iy$, we let $t=2\pi y$. Then $q=e^{-t}$ and $q'=e^{-\frac{4\pi^2}{t}}$. For power series in $q$, we also write $q=e^{-z}$ with $z=-2\pi\mathrm i\tau$, so the angular region in Theorem~\ref{p:ingham} is $|x|\le\Delta y$. It was shown in \cite{GS} that the theorem can be applied to the graded dimensions of each simple $V$-module. For a simple label $i$, we put $R_i(q)=\sum_{n\ge0}a_i(n)q^n$ and $\gamma_i=-4\pi^2r_i$.
	\begin{coro}\label{p:sector}
		For each simple label $i$, the series $R_i(q)$ satisfies the hypotheses of Theorem~\ref{p:ingham} with $b=b_i$ and $\gamma=\gamma_i$.
	\end{coro}
	Comparing these asymptotics for $M_i$ and $V$, we get the scalar quantum dimensions in \cite{DJX}. If the vacuum alone has lowest weight, they are the spherical dimensions \cite{DJX,DLN}.
	\begin{prop}\label{p:djx}
		If every nonvacuum simple $V$-module has strictly positive lowest weight, the quantum dimension of $M_i$ defined by characters is $\frac{S_{i0}}{S_{00}}=d_i>0$ for each simple label $i$.
	\end{prop}

	\subsection{Module Categories and the Fusion Action}\label{ss:modcat}

	The right modules over a condensable algebra $A$ in a modular category form a fusion category, and this category acts on $A$ by double braiding. The action of free right $A$-modules and the categorical trace are the main tools in the proof of Theorem~\ref{main:fusion}. The values of the dimensions introduced in the next section are given by the positive dimension function of a fusion category \cite{ENO,EGNO}.

	\begin{prop}\label{p:fp}
		The Frobenius-Perron dimension is the unique unital character of the Grothendieck ring of a fusion category that is positive on its simple basis.
	\end{prop}
	We use the following definitions of condensable algebras and local modules \cite{KO,DNRXa}.
	\begin{de}\label{d:condensable}{\em
		Let $\cC$ be a modular category. An algebra $(A,m_A,u_A)$ in $\cC$, with associative multiplication $m_A\colon A\otimes A\to A$ and unit $u_A\colon\one\to A$, is \emph{condensable} if it is connected, i.e., $\dim\Hom_\cC(\one,A)=1$, and commutative, i.e., $m_Ac_{A,A}=m_A$, with trivial twist $\theta_A=\id_A$, nonzero spherical dimension $d_\cC(A)\ne0$ and nondegenerate trace pairing, that is, $m_A$ followed by the projection of $A$ onto the summand $u_A(\one)\cong\one$ is a nondegenerate pairing $A\otimes A\to\one$. For such $A$, a right $A$-module $(Y,\mu_Y)$, with $\mu_Y\colon Y\otimes A\to Y$, is \emph{local} if $\mu_Yc_{A,Y}c_{Y,A}=\mu_Y$.}
	\end{de}
	Let $A$ be a condensable algebra in a modular category $\cC$. We denote by $K(\cC_A)=K_0(\cC_A)\otimes_{\mathbb{Z}}\mathbb{C}$ the fusion algebra of the category $\cC_A$ of right $A$-modules, by $\rho$ its action on $A$, by $\alpha(X)=X\otimes A$ the free right $A$-module, by $\underline Y$ the underlying object of $Y\in\cC_A$, and by $\cC_A^0$ the full subcategory of local $A$-modules. For $Y\in\cC_A$, we denote its spherical dimension in $\cC_A$ by $d_A(Y)$. For a fusion subcategory $\cB\subseteq\cC_A$, we write $\dim(\cB)=\sum_{Y\in\Irr(\cB)}d_A(Y)^2$ and $\FP(\cB)=\sum_{Y\in\Irr(\cB)}\FP(Y)^2$. The following results from \cite{KO,CKM2,DNRXa} describe the relations among induction, restriction and the two dimension functions on right $A$-modules.

	\begin{prop}\label{p:adj}
		Induction to modules over a rigid commutative algebra is a tensor functor and is left adjoint to forgetting the action through the natural isomorphism $\Hom_A(\alpha(X),Y)\cong\Hom_{\cC}(X,\underline Y)$.
	\end{prop}
	The spherical dimension of a right $A$-module can be computed from its underlying object \cite{KO,DNRXa}.
	\begin{prop}\label{p:sdim}
		For a rigid commutative algebra of nonzero dimension and trivial twist in a rigid balanced braided category, $d_A(Y)=\frac{d_{\cC}(\underline Y)}{d_{\cC}(A)}$.
	\end{prop}
	The global dimensions of the two categories of right $A$-modules can be obtained by dividing $\dim(\cC)$ by powers of $d_\cC(A)$ \cite{KO,DNRXa,DNRXb}.
	\begin{prop}\label{p:sphdim}
		Let $A$ be a condensable algebra in a modular category $\cC$. Then $\dim(\cC_A)=\frac{\dim(\cC)}{d_\cC(A)}$ and $\dim(\cC_A^0)=\frac{\dim(\cC)}{d_\cC(A)^2}$.
	\end{prop}
	Recall that an algebra $A$ in a braided fusion category is \emph{\'etale} if it is commutative and separable, where separability means that the multiplication $A\otimes A\to A$ splits as a morphism of $A$-bimodules \cite{DMNO}. For a connected \'etale algebra $A$, Frobenius-Perron dimensions of right $A$-modules have the same property, and we do not need any assumption on the signs of spherical dimensions \cite{ENO,DNO}.
	\begin{prop}\label{p:objectdim}
		For a connected \'etale algebra $A$ in a braided fusion category, $\FP_{\cC}(\underline Y)=\FP_{\cC}(A)\FP_{\cC_A}(Y)$.
	\end{prop}
	The global Frobenius-Perron dimension of the category of local $A$-modules was computed in \cite{DMNO}.
	\begin{prop}\label{p:locfp}
		Let $A$ be a connected \'etale algebra in a nondegenerate braided fusion category $\cC$. Then $\FP(\cC_A^0)=\frac{\FP(\cC)}{\FP_{\cC}(A)^2}$.
	\end{prop}
	Throughout this paper, we use the following conventions for right $A$-modules. A right $A$-module is a pair $(M,\mu_M)$ with $\mu_M\colon M\otimes A\to M$. The relative tensor product $M\otimes_AN$ is the coequalizer of $\mu_M\otimes\id_N$ and $\id_M\otimes\mu^l_N$, where $\mu^l_N=\mu_N\circ c_{N,A}^{-1}\colon A\otimes N\to N$ is the left action. For $X\in\cC$ and $M\in\cC_A$, we identify $\alpha(X)\otimes_AM\cong X\otimes M$ and $M\otimes_A\alpha(X)\cong M\otimes X$. For a right $A$-module $M$, we write $W_i(M)=\Hom_\cC(M_i,\underline M)$. Then $\underline M\cong\bigoplus_iW_i(M)\otimes M_i$ when $\cC=\Rep(V)$, and we put $W_i=W_i(A)$. For simple right $A$-modules $X,Y,Z$, we write $N_{XY}^Z=\dim\Hom_{\cC_A}(Z,X\otimes_AY)$. For $z\in K(\cC_A)$, we denote the coefficient of $[Y]$ in $z$ by $[z:Y]$.
	The following proposition from \cite{ENO} shows that gradings by finite groups distribute the Frobenius-Perron dimension evenly.
	\begin{prop}\label{p:grading}
		In a faithful grading of a fusion category by a finite group, the sum of the squared Frobenius-Perron dimensions of the simple objects is the same in every homogeneous component.
	\end{prop}
	For local $L$ and any $Y\in\cC_A$, the braiding induces an isomorphism $L\otimes_AY\cong Y\otimes_AL$ of right $A$-modules \cite{DMNO,DNRXa}. Following the fusion action on $A$ in \cite{DNRXa}, we give the following definition for every right $A$-module.
	\begin{de}\label{d:fusionaction}{\em
		Let $M$ be a right $A$-module. A \emph{fusion action} on $M$ is a unital algebra homomorphism $\rho\colon K(\cC_A)\to\End_\cC(\underline M)$.}
	\end{de}
	Equivalently, a fusion action on $M$ is given by endomorphisms $\rho([Y])$ of $\underline M$, for simple right $A$-modules $Y$, such that
	\[
	\rho([A])=\id_{\underline M},\quad \rho([X])\rho([Y])=\sum_{Z\in\Irr(\cC_A)}N_{XY}^Z\,\rho([Z]).
	\]

	Now we recall the fusion action in \cite{DNRXa}, by which $K(\cC_A)$ acts on $A$ by double braiding. For a fusion subcategory $\cB$ with $\cC_A^0\subseteq\cB\subseteq\cC_A$, we put
	\[
	e_1^{\cB}=\frac{1}{\dim(\cB)}\sum_{Y\in\Irr(\cB)}d_A(Y)[Y],\quad A^{\cB}=\rho(e_1^{\cB})A,\quad e_1=e_1^{\cC_A^0}.
	\]
	We denote the action on $W_i=\Hom_{\cC}(M_i,A)$ by $\rho(z)_i$.
	
	The following results are from \cite{DNRXa}, and they describe the algebra $K(\cC_A)$, the kernel of its action on $A$, the action of free right $A$-modules and the traces of simple right $A$-modules.
	\begin{prop}\label{p:semisimple}
		The algebra $K(\cC_A)$ is semisimple, the classes of local $A$-modules are central, and $e_1$ is a central idempotent.
	\end{prop}
	The central idempotent $e_1$ determines the kernel and the image of the fusion action on $A$ as follows.
	\begin{thm}\label{p:action}
		The fusion action on $A$ induces an algebra isomorphism $e_1K(\cC_A)\cong\End_{\cC}(A)$ and has kernel $(1-e_1)K(\cC_A)$. The nonzero $W_i$ are pairwise inequivalent irreducible representations of this quotient, and $\rho(z)_iw=\rho(z)\circ w$.
	\end{thm}
	By Theorem~\ref{p:action}, the nonzero $W_i$ are irreducible representations of $K(\cC_A)$, and the classes of free right $A$-modules act on them by the following scalars.
	\begin{prop}\label{p:free}
		On $W_i\ne0$, the class of $\alpha(M_j)$ acts as the scalar $\frac{Ds_{ij}}{d_i}$.
	\end{prop}
	Finally, the next proposition describes the traces of the operators $\rho([Y])$ and characterizes local $A$-modules by the fusion action.
	\begin{prop}\label{p:localtrace}
		A simple nonlocal $Y$ has $\tr_{\cC}(\rho([Y]))=0$. A fusion subcategory acts by the dimension character on every $\Hom_{\cC}(X,A)$ exactly when it is contained in $\cC_A^0$.
	\end{prop}
	The invariant subalgebras $A^\cB$ and the fusion subcategories form a Galois correspondence \cite{DNRXa,DNRXb}. For a condensable subalgebra $B\subseteq A$, we regard $A$ as an algebra over $B$, and denote by $(\cC_B^0)_A$ the category of right $A$-modules in $\cC_B^0$.
	\begin{thm}\label{p:galois}
		The map $\cB\mapsto A^\cB$ reverses inclusion and gives a bijection between fusion subcategories of $\cC_A$ containing $\cC_A^0$ and condensable subalgebras of $A$. To a subalgebra $B\subseteq A$ corresponds $(\cC_B^0)_{A}$.
	\end{thm}
	Finally, it was shown in \cite{DNRXa} that the traces on $W_i$ are generalized Frobenius-Schur indicators, which are recalled in Section~\ref{ss:drinfeld}. Here we denote by $\alpha^+(M_i)$ the free right $A$-module $\alpha(M_i)$ with the half-braiding given by the braiding of $\cC$.
	\begin{prop}\label{p:indicator}
		For simple $M_i\subset A$, the value $\tr_{W_i}\rho([Y])_i$ equals the generalized Frobenius-Schur indicator $\nu^{\alpha^+(M_i)}_{(0,-1)}(Y)$.
	\end{prop}
	We use string diagrams in computations, and follow the conventions in \cite{DNRXa,DNRXb}. By \cite{NS}, we may assume that $\cC$ is strict pivotal, so $X^{**}=X$. Diagrams are read from top to bottom. That is, a box $f\colon X\to Y$ has the strand $X$ above it and the strand $Y$ below it, composition is vertical stacking, and the tensor product is horizontal juxtaposition. Solid strands denote objects of $\cC$, and dotted strands denote $A$. We draw the unit $u_A$ and the multiplication $m_A$ of $A$, the action $\mu_Y$, the braiding, and the evaluation $\mathrm{ev}_X\colon X^*\otimes X\to\one$ and coevaluation $\mathrm{coev}_X\colon\one\to X\otimes X^*$ of the left dual as
	\begin{equation}\label{eq:strings}
	u_A=\DgUnit,\quad m_A=\DgMult,\quad \mu_Y=\DgAct,\quad c_{X,Y}=\DgBraid,\quad \mathrm{coev}_X=\DgCoev,\quad \mathrm{ev}_X=\DgEv,
	\end{equation}
	and the right duality is drawn by the same cap and cup with the labels interchanged. If two diagrams differ by planar isotopy, the zigzag identities, braid moves, or moving boxes along strands and through crossings, then they represent the same morphism \cite{JS,Tu}. Closing a strand gives the categorical trace. So boxes can be moved around a closed strand, and a closed strand labelled $X$ is equal to $d_\cC(X)$. For a simple right $A$-module $Y$, the fusion action in \cite{DNRXa,DNRXb} is
	\begin{equation}\label{eq:rhodiag}
	\rho([Y])=\frac{1}{d(A)}\,\DgRho\,,
	\end{equation}
	where the closed strand is $Y$, the dotted strand joins it through $\mu_Y$, and the lower junction, divided by $d(A)$, is the projection $Y\otimes Y^*\to Y\otimes_AY^*$ followed by the right evaluation of $Y$ in $\cC_A$ \cite{KO,DNRXa}. For $w\in W_i$, we move $w$ through a closed strand $M_j$ and evaluate this strand around the simple object $M_i$ by the definition of $s$. Then we get
	\begin{equation}\label{eq:hopf}
	\DgHopfA=\DgHopfB=\frac{Ds_{ij}}{d_i}\,\DgW\,.
	\end{equation}
	Therefore, by Proposition~\ref{p:free} and Theorem~\ref{p:action}, the closed strand $M_j$ around the dotted strand on the left side of \eqref{eq:hopf} is $\rho([\alpha(M_j)])$.

	\subsection{Drinfeld Centers and Canonical Algebras}\label{ss:drinfeld}

	In this subsection, we recall Drinfeld centers. We use the following definition of the Drinfeld center \cite{Muger,EGNO}.

	\begin{de}\label{d:center}{\em
		Let $\cD$ be a fusion category. A \emph{half-braiding} on an object $X$ of $\cD$ is a family of isomorphisms $\sigma_{X,Y}\colon X\otimes Y\to Y\otimes X$, natural in $Y\in\cD$, such that $\sigma_{X,\one}=\id_X$ and $\sigma_{X,Y\otimes Y'}=(\id_Y\otimes\sigma_{X,Y'})(\sigma_{X,Y}\otimes\id_{Y'})$ for all $Y,Y'\in\cD$. The \emph{Drinfeld center} $Z(\cD)$ of $\cD$ is the braided tensor category whose objects are the pairs $(X,\sigma_X)$ of an object $X$ of $\cD$ and a half-braiding $\sigma_X$ on $X$, and whose morphisms $(X,\sigma_X)\to(X',\sigma_{X'})$ are the morphisms $f\colon X\to X'$ of $\cD$ with $(\id_Y\otimes f)\sigma_{X,Y}=\sigma_{X',Y}(f\otimes\id_Y)$ for all $Y\in\cD$. The tensor product of $(X,\sigma_X)$ and $(X',\sigma_{X'})$ is $X\otimes X'$ with the half-braiding $(\sigma_{X,Y}\otimes\id_{X'})(\id_X\otimes\sigma_{X',Y})$, $Y\in\cD$, and the braiding is $c_{(X,\sigma_X),(X',\sigma_{X'})}=\sigma_{X,X'}$.}
	\end{de}
	We denote by $F_\cD\colon Z(\cD)\to\cD$ the functor forgetting the half-braiding, by $I_\cD$ its right adjoint, and by $\sigma_{Q,X}\colon F_\cD Q\otimes X\to X\otimes F_\cD Q$ the half-braiding of $Q\in Z(\cD)$. A lift of $M\in\cD$ to $Z(\cD)$ is a pair $(\widehat M,\phi)$, where $\widehat M\in Z(\cD)$ and $\phi\colon F_\cD\widehat M\to M$ is an isomorphism. The following results on the induced objects and the dimensions of a center are from \cite{ENO,Ostrik,Muger}.

	\begin{prop}\label{p:indobj}
		For a fusion category $\cA$, $F_\cA I_\cA(X)\cong\bigoplus_{x\in\Irr(\cA)}x\otimes X\otimes x^*$ for every $X\in\cA$.
	\end{prop}
	The next proposition describes the modularity and the global dimension of the center.
	\begin{prop}\label{p:centerD}
		For spherical $\cA$, its center with the induced ribbon structure is modular and $\dim(Z(\cA))=\dim(\cA)^2$.
	\end{prop}
	The following projection formula for the right adjoint of a tensor functor is from \cite{FLP}.
	\begin{prop}\label{pre:projection}
		Let $G\colon\cD\to\cE$ be a strong monoidal functor with right adjoint $J$, where $\cD$ is rigid. For $X\in\cE$ and $Q\in\cD$, the natural map $J(X)\otimes Q\to J(X\otimes GQ)$ is an isomorphism.
	\end{prop}
	For a condensable algebra $A$ in a modular category $\cC$, the center of $\cC_A$ can be described by $\cC$ and the local $A$-modules. We denote by $F\colon Z(\cC_A)\to\cC_A$ the forgetful functor, by $I$ its right adjoint, and by $(\cC_A^0)^{\mathrm{rev}}$ the category $\cC_A^0$ with the reverse braiding $c^{\mathrm{rev}}_{P,L}=c_{L,P}^{-1}$. The functor $\alpha^+$ lifts free induction to the center, that is, the half-braiding of $\alpha^+(X)$ is $c_{X,M}\colon\alpha(X)\otimes_AM\to M\otimes_A\alpha(X)$ under the identifications above. The functor $\beta$ lifts the inclusion of local $A$-modules by using the reverse braiding \cite{DMNO,DNRXa}.
	\begin{thm}\label{pre:center}
		There is a pivotal braided equivalence
		\begin{equation}\label{eq:center}
		\cC\boxtimes(\cC_A^0)^{\mathrm{rev}}\xrightarrow{\ \sim\ }Z(\cC_A),\quad (i,P)\longmapsto\alpha^+(M_i)\otimes_A\beta(P).
		\end{equation}
		In particular, $\alpha^+(M_i)$ has label $(i,A)$, $\beta(P)$ has label $(0,P)$, and $F(i,P)=\alpha(M_i)\otimes_AP$.
	\end{thm}
	Since $\cC_A^0$ is modular \cite{KO}, it has a normalized modular matrix $s^A=(s^A_{P,L})_{P,L\in\Irr(\cC_A^0)}$, which is defined as $s$ above with $D_A=\sqrt{\dim(\cC_A^0)}$ in place of $D$. Thus $s^A_{A,L}=\frac{d_A(L)}{D_A}$, and Proposition~\ref{p:s} holds for $s^A$. In $(\cC_A^0)^{\mathrm{rev}}$, the double braiding $c_{L,P}c_{P,L}$ is replaced by its inverse, and the closure of this inverse is the mirror image of a Hopf link. Note that this mirror image is the Hopf link with the orientation of one component reversed, and reversing the orientation of a component replaces its label by the dual \cite{Tu}. Hence $\tr\bigl((c_{L,P}c_{P,L})^{-1}\bigr)=\tr(c_{L,P^*}c_{P^*,L})$, and the normalized modular matrix of $(\cC_A^0)^{\mathrm{rev}}$ is $(s^A_{P^*,L})_{P,L}$.

	Next we recall generalized Frobenius-Schur indicators and the fusion action on the tensor unit. Let $\cD$ be a spherical fusion category. For $Y\in\cD$, we denote by $\mathrm{coev}_Y\colon\one\to Y\otimes Y^*$ the coevaluation and by $\widetilde{\mathrm{ev}}_Y\colon Y\otimes Y^*\to\one$ the pivotal right evaluation, and we use the following partial trace.
	\begin{de}\label{d:ptr}{\em
		For $X,X',Y\in\cD$ and a morphism $g\colon X\otimes Y\to X'\otimes Y$, the \emph{right partial trace} of $g$ over $Y$ is
		\[
		\operatorname{ptr}_Y(g)=(\id_{X'}\otimes\widetilde{\mathrm{ev}}_Y)\circ(g\otimes\id_{Y^*})\circ(\id_X\otimes\mathrm{coev}_Y)\colon X\to X'.
		\]}
	\end{de}
	Thus $\operatorname{ptr}_Y(g)$ closes the strand $Y$ of $g$ on the right, and $\tr(\operatorname{ptr}_Y(g))=\tr(g)$ when $X=X'$. For a central object $Q$ and $f\in\Hom_\cD(F_\cD Q,\one)$, put
	\begin{equation}\label{eq:E}
	E_Q([Y])(f)=\widetilde{\mathrm{ev}}_Y\circ(\id_Y\otimes f\otimes\id_{Y^*})\circ(\sigma_{Q,Y}\otimes\id_{Y^*})\circ(\id_{F_\cD Q}\otimes\mathrm{coev}_Y),
	\end{equation}
	where the associativity and unit isomorphisms are suppressed. Its ordinary trace is the generalized Frobenius-Schur indicator $\nu^Q_{(0,-1)}(Y)$ of $Y$ with central label $Q$ at slope $(0,-1)$ \cite{NScong,DNRXa}. Since a morphism $u\colon Q'\to Q$ of $Z(\cD)$ commutes with half-braidings, we have $E_{Q'}([Y])(f\circ F_\cD u)=E_Q([Y])(f)\circ F_\cD u$.
	
	The following theorem from \cite{DNRXa} shows that these operators identify the fusion algebra of $\cD$ with the endomorphism algebra of $I_\cD(\one)$, and the irreducible representations of this algebra are labelled by simple central objects.
	\begin{thm}\label{pre:unitact}
		For a spherical fusion category $\cD$, the operators \eqref{eq:E} define an algebra isomorphism from $K_0(\cD)\otimes_{\mathbb{Z}}\mathbb{C}$ onto $\End_{Z(\cD)}I_\cD(\one)$. For a simple central object $Q$ with $\Hom_\cD(F_\cD Q,\one)\ne0$, they give an irreducible representation on this space. These spaces exhaust the irreducible representations, and two of them are equivalent exactly when the central objects are isomorphic.
	\end{thm}
	For $\cD=\cC_A$ with tensor unit $A$, we put $J_0=I(A)$, and denote this isomorphism by $\lambda\colon K(\cC_A)\to\End_{Z(\cC_A)}(J_0)$. Under the adjunction, the action of $z$ on $\Hom_{\cC_A}(FQ,A)$ corresponds to postcomposition with $\lambda(z)$ on $\Hom_{Z(\cC_A)}(Q,J_0)$. The fusion action on $A$ in \cite{DNRXa} can be recovered as follows.
	\begin{prop}\label{pre:unitfusion}
		Under the identifications
		\[
		W_i\cong\Hom_{\cC_A}(\alpha(M_i),A)=\Hom_{\cC_A}(F\alpha^+(M_i),A),
		\]
		the action of $z\in K(\cC_A)$ on $\Hom_{\cC_A}(F\alpha^+(M_i),A)$ in Theorem~\ref{pre:unitact} is the operator $\rho(z)_i$ of Theorem~\ref{p:action}.
	\end{prop}
	The following theorem from \cite{NScong} describes how the indicators change under the modular group. Here $\nu^v_{(m,n)}(Y)$ denotes the generalized indicator at slope $(m,n)$, which is extended linearly in the central class $v\in K_0(Z(\cD))\otimes_{\mathbb{Z}}\mathbb{C}$, and $j_0=\mathrm{diag}(1,-1)$.
	\begin{thm}\label{pre:cov}
		For $\gamma\in SL_2(\mathbb{Z})$, acting on central classes by the canonical modular representation, $\nu^{\gamma v}_{(m,n)}(Y)=\nu^{v}_{(m,n)j_0\gamma j_0}(Y)$.
	\end{thm}
	Note that the indicator at slope $(1,0)$ counts morphisms \cite{NScong,DNRXa}.
	\begin{prop}\label{pre:initial}
		For $Q\in Z(\cD)$ and $Y\in\cD$, $\nu^Q_{(1,0)}(Y)=\dim\Hom_{\cD}(F_\cD Q,Y)$.
	\end{prop}
	To change slopes, we use the modular generator in the basis of \eqref{eq:center}, which was computed in \cite{DNRXa}. It acts by the tensor product of the normalized modular matrices of $\cC$ and $(\cC_A^0)^{\mathrm{rev}}$, with the first index $(i,P)$ replaced by $(i^*,P^*)$.
	\begin{prop}\label{pre:centrals}
		In the canonical modular representation of $Z(\cC_A)$, the generator $\mathsf s=\left(\begin{smallmatrix}0&-1\\1&0\end{smallmatrix}\right)$ acts on the simple basis of \eqref{eq:center} by
		\[
		\mathsf s[(i,P)]=\sum_{j,L}s_{i^*,j}\,s^A_{P,L}\,[(j,L)].
		\]
	\end{prop}

	Finally, we recall the canonical algebra of a center. For spherical $\cA$, the object $B=I_\cA(\one)$ with the multiplication induced by the lax tensor structure of $I_\cA$ is a commutative algebra in $Z(\cA)$, which is called the canonical algebra. The following theorem from \cite{Ostrik} shows that its twist is trivial, as required for a VOA extension.
	\begin{thm}\label{p:btwist}
		For spherical $\cA$, the twist of $I_\cA(\one)$ is the identity.
	\end{thm}
	We denote by $X_j$ the simple objects of $Z(\cA)$ with $X_0=\one$, by $s$ its normalized modular matrix, and let $m_j=[B:X_j]$ and $m=(m_j)_j$. It is known that the right $B$-modules recover $\cA$, the local $B$-modules are trivial, and the multiplicity vector of $B$ is fixed by $s$ \cite{DMNO,EO,Ostrik}.
	\begin{prop}\label{p:canalg}
		Let $\cA$ be spherical. The functor $x\mapsto I_\cA(x)$ is a tensor equivalence from $\cA$ to the category of right $B$-modules in $Z(\cA)$, and the local $B$-modules form a category equivalent to $\VecCat$. Moreover $m_0=1$, $m_{j^*}=m_j$ and $sm=m$.
	\end{prop}
	A connected \'etale algebra $B$ in a nondegenerate braided fusion category $\cC$ is called \emph{Lagrangian} if $\FP(B)^2=\FP(\cC)$. Lagrangian algebras identify a modular category with a center \cite{DMNO}, and the pivotal structure is determined by dimensions.
	\begin{coro}\label{p:lag}
		If $B$ is Lagrangian in a nondegenerate braided fusion category $\cC$, the canonical braided functor $\cC\to Z(\cC_B)$, which lifts $X\mapsto X\otimes B$, is an equivalence carrying $B$ to the canonical algebra of $Z(\cC_B)$.
	\end{coro}
	Pivotal structures, and hence twists, can be compared through dimensions \cite{EGNO}.
	\begin{prop}\label{p:pivotal}
		Two pivotal structures on a fusion category differ by a tensor automorphism of the identity functor, whose value at a simple object is the ratio of its two dimensions. In a braided fusion category, the braiding and the pivotal structure determine the twist.
	\end{prop}

	\subsection{Automorphisms, Twisted Modules and Components}\label{ss:aut}

	In this subsection, we recall that twisted right $A$-modules act on $A$ through algebra automorphisms, and the components of $\cC_A$ give a basis of $\End_\cC(A)$ containing these automorphisms. We denote by $\Aut^{\mathrm{alg}}_\cC(A)$ the group of algebra automorphisms of $A$ in $\cC$ \cite{DNRXb}.

	For a VOA extension, these automorphisms are described as follows \cite{HKL,DNRXb}.
	\begin{prop}\label{p:autvoa}
		Let $V$ be strongly rational and let $A$ be a conformal extension of $V$, regarded as an algebra in $\cC=\Rep(V)$. Then $\Aut^{\mathrm{alg}}_\cC(A)$ is the group of automorphisms of the VOA $A$ that fix $V$ pointwise.
	\end{prop}
	For $\sigma\in\Aut^{\mathrm{alg}}_\cC(A)$, a right $A$-module $X$ is called $\sigma$-twisted if
	\begin{equation}\label{eq:twist}
	\mu_X\circ c_{A,X}c_{X,A}=\mu_X\circ(\id_X\otimes\sigma).
	\end{equation}
	These modules form a full subcategory $\cC_A(\sigma)$, and $\cC_A(1)=\cC_A^0$.

	The following results about automorphisms, twisted $A$-modules and components were proved in \cite{DNRXb}.
	\begin{thm}\label{p:autfinite}
		The group $\Aut^{\mathrm{alg}}_\cC(A)$ is finite, and its elements are linearly independent in $\End_\cC(A)$.
	\end{thm}
	Each of these automorphisms is realized by the fusion action of the corresponding twisted $A$-modules.
	\begin{thm}\label{p:twistnonzero}
		For $\sigma\in\Aut^{\mathrm{alg}}_\cC(A)$, the category $\cC_A(\sigma)$ is nonzero, and $\rho([X])=d_A(X)\sigma$ for $X\in\cC_A(\sigma)$.
	\end{thm}
	For a group of such automorphisms, the corresponding twisted $A$-modules form a graded fusion subcategory.
	\begin{thm}\label{p:twistgrading}
		For a subgroup $G\subseteq\Aut^{\mathrm{alg}}_\cC(A)$, the sum $\bigoplus_{g\in G}\cC_A(g)$ is a fusion subcategory faithfully graded by $G$ with neutral component $\cC_A^0$, and its invariant subalgebra is $A^G$.
	\end{thm}
	For local $L$ and $Y\in\cC_A$, tensoring on both sides makes $\cC_A$ a $\cC_A^0$-bimodule category, and its indecomposable $\cC_A^0$-bimodule subcategories are called the components of $\cC_A$. These are the summands of the bimodule decomposition in \cite{DNRXb}. For a component $\cM$, we write $\dim(\cM)=\sum_{X\in\Irr(\cM)}d_A(X)^2$ and $\FP(\cM)=\sum_{X\in\Irr(\cM)}\FP(X)^2$, denote by $\cM^*$ the full subcategory of duals of objects of $\cM$, and put
	\[
	\bar g_\cM=\frac{1}{\dim(\cC_A^0)}\sum_{X\in\Irr(\cM)}d_A(X)[X].
	\]
	Extending $d_A$ linearly to $K(\cC_A)$, we have $d_A(\bar g_\cM)=\frac{\dim(\cM)}{\dim(\cC_A^0)}$, and $\bar g_{\cC_A^0}=e_1$.
	\begin{thm}\label{p:canonical}
		For every component $\cM$ and every simple $X\in\cM$, $e_1[X]=[X]e_1=\frac{d_A(X)}{d_A(\bar g_\cM)}\bar g_\cM$. The elements $\bar g_\cM$ form a basis of $e_1K(\cC_A)$, and the operators $\rho(\bar g_\cM)$ form a basis of $\End_\cC(A)$.
	\end{thm}
	Among these components, the categories of twisted $A$-modules are characterized by their Frobenius-Perron dimensions.
	\begin{thm}\label{p:canonicalaut}
		The components $\cM$ with $\FP(\cM)=\FP(\cC_A^0)$ are exactly the categories $\cC_A(\sigma)$ with $\sigma\in\Aut^{\mathrm{alg}}_\cC(A)$. For such $\cM$, $\sigma=\rho(\bar g_\cM)=\frac{1}{\dim(\cC_A^0)}\sum_{X\in\Irr(\cM)}d_A(X)\rho([X])$.
	\end{thm}

	The following properties of components are contained in \cite{DNRXb}, and we give proofs in the form needed in this paper. Firstly, we describe components by tensoring with local $A$-modules.

	\begin{lem}\label{lem:components}
		Simple right $A$-modules $X$ and $X'$ lie in the same component if and only if $X'$ is a summand of $X\otimes_AL$ for some $L\in\Irr(\cC_A^0)$. The category $\cC_A^0$ is a component, and $\cM^*$ is a component whenever $\cM$ is.
	\end{lem}
	\begin{proof}
		Since $L\otimes_AX\cong X\otimes_AL$ for local $L$, the $\cC_A^0$-bimodule subcategory generated by a simple $X$ is spanned by the simple summands of the modules $X\otimes_AL$. Note that the relation $X'\subseteq X\otimes_AL$ is reflexive since $A$ is local and $X\otimes_AA\cong X$. It is symmetric since $\Hom_A(X'\otimes_AL^*,X)\cong\Hom_A(X',X\otimes_AL)$, and it is transitive since tensor products of local $A$-modules are local. So the components are the spans of its equivalence classes, and the class of $A$ consists of the simple local $A$-modules. If $X'\subseteq X\otimes_AL$, then $X'^*\subseteq L^*\otimes_AX^*\cong X^*\otimes_AL^*$. Thus the duals of the simple objects in the class of $X$ form the class of $X^*$, and $\cM^*$ is a component.
	\end{proof}
	Next, we count the simple summands of the modules $X\otimes_AL$, weighted by the dimensions of the local modules $L$.
	\begin{lem}\label{lem:pf}
		Let $X$ be simple in the component $\cM$, and let $X'$ be simple. If $X'\in\cM$, then
		\begin{equation}\label{eq:pf}
		\sum_{L\in\Irr(\cC_A^0)}d_A(L)[X\otimes_AL:X']=\frac{d_A(X)d_A(X')}{d_A(\bar g_\cM)},
		\end{equation}
		and if $X'\notin\cM$, the sum vanishes.
	\end{lem}
	\begin{proof}
		The sum is the coefficient of $[X']$ in $\dim(\cC_A^0)[X]e_1$, which is equal to $\frac{\dim(\cC_A^0)d_A(X)}{d_A(\bar g_\cM)}\bar g_\cM$ by Theorem~\ref{p:canonical}.
	\end{proof}
	When the spherical dimensions are positive, Lemma~\ref{lem:pf} gives the following lower bound for $d_A(\bar g_\cM)$.
	\begin{lem}\label{lem:index}
		Suppose that $d_A(Y)>0$ for every simple $Y\in\cC_A$. Then $d_A(\bar g_\cM)\ge1$ for every component $\cM$, and equality holds if and only if $X^*\otimes_AX$ is local for some, equivalently every, simple $X\in\cM$.
	\end{lem}
	\begin{proof}
		By rigidity, we have $[X\otimes_AL:X]=[X^*\otimes_AX:L]$. Putting $X'=X$ in \eqref{eq:pf}, we get $\sum_Ld_A(L)[X^*\otimes_AX:L]=\frac{d_A(X)^2}{d_A(\bar g_\cM)}$. The left side is the dimension of the largest local summand of $X^*\otimes_AX$. It is positive and at most $d_A(X^*\otimes_AX)=d_A(X)^2$, and the equality holds if and only if $X^*\otimes_AX$ is local. Since $d_A(\bar g_\cM)$ does not depend on $X$, the proof is complete.
	\end{proof}
	The elements $\bar g_\cM$ also satisfy the following identities.
	\begin{lem}\label{lem:gsum}
		$\bar g_\cM e_1=\bar g_\cM$ for every component $\cM$, $\bar g_{\cC_A^0}=e_1$, $\sum_\cM\bar g_\cM=d(A)e_1^{\cC_A}$ and $\sum_\cM d_A(\bar g_\cM)=d(A)$.
	\end{lem}
	\begin{proof}
		For simple $X\in\cM$, we have $d_A(X)[X]e_1=\frac{d_A(X)^2}{d_A(\bar g_\cM)}\bar g_\cM$ by Theorem~\ref{p:canonical}. Summing over $\Irr(\cM)$, dividing by $\dim(\cC_A^0)$ and using $d_A(\bar g_\cM)=\frac{\dim(\cM)}{\dim(\cC_A^0)}$, we get $\bar g_\cM e_1=\bar g_\cM$. Note that $\bar g_{\cC_A^0}=e_1$ by definition. Summing over all components, we get $\sum_\cM\bar g_\cM=\frac{\dim(\cC_A)}{\dim(\cC_A^0)}e_1^{\cC_A}$ and $\sum_\cM d_A(\bar g_\cM)=\frac{\dim(\cC_A)}{\dim(\cC_A^0)}$. Moreover, $\frac{\dim(\cC_A)}{\dim(\cC_A^0)}=d(A)$ by Proposition~\ref{p:sphdim}.
	\end{proof}
	Finally, we recall the formal codegrees in \cite{Ocod}. For an irreducible representation $W$ of $K(\cC_A)$, we denote its character by $\chi_W$. The coefficient $[z:A]$ of $[A]$ in $z\in K(\cC_A)$ can be decomposed into the characters $\chi_W$ of the semisimple algebra $K(\cC_A)$, and the formal codegree $f_W$ of $W$ is defined by this decomposition, which we call the Plancherel formula.
	\begin{prop}\label{p:plancherelgen}
		For every irreducible representation $W$ of $K(\cC_A)$, there is a unique nonzero number $f_W$ such that
		\[
		[z:A]=\sum_W\frac{\chi_W(z)}{f_W}\quad\text{for }z\in K(\cC_A),
		\]
		where $W$ runs over the irreducible representations of $K(\cC_A)$ up to equivalence.
	\end{prop}
	For the group algebra of a finite group $\Gamma$, if we replace $[z:A]$ by the coefficient of the unit of $\Gamma$, then this is the classical Plancherel formula with $f_W=\frac{|\Gamma|}{\dim W}$. The formal codegrees of the nonzero multiplicity spaces $W_i$ of $A$ were computed in \cite{Ocod,DNRXa}.
	\begin{prop}\label{p:codeg}
		If $W_i=\Hom_\cC(M_i,A)$ is nonzero, then $f_{W_i}=\frac{\dim(\cC_A)}{d_i}$.
	\end{prop}

	\subsection{Conformal Extensions and Orbifolds}\label{ss:orb}

	By the extension theory in \cite{HKL,CKM2}, we can pass between algebras in $\Rep(V)$ and VOA extensions of $V$, and the orbifold theory of finite groups gives the extensions $A^G\subset A$. For a strongly rational VOA $V$, the category $\Rep(V)$ has the natural vertex tensor category structure in \cite{HuangR}, so the next two theorems can be applied to $\cC=\Rep(V)$.
	\begin{thm}\label{p:hkl}
		Let $\cC$ be a category of modules for a VOA $V$, containing $V$, with a natural vertex tensor category structure. A VOA $U\supseteq V$ with the conformal vector of $V$ such that $U\in\cC$ is the same as a commutative associative algebra $(U,\mu,\iota)$ in $\cC$ whose unit $\iota\colon V\to U$ is injective and whose twist is trivial. Here $\mu$ corresponds to the vertex operator of $U$, regarded as an intertwining operator of type $\binom{U}{U\,U}$ among $V$-modules.
	\end{thm}
	Note that in \cite{HKL}, it is also assumed that $V$ is simple with one-dimensional weight-zero space, $\cC$ is semisimple, and the simple objects of $\cC$ have nonnegative lowest weights, where $V$ is the only one of lowest weight zero. Under these assumptions, $U$ has one-dimensional weight-zero space if and only if the algebra is haploid. The following theorem from \cite{HKL,CKM2} shows that the modules of an extension are the local modules of the corresponding algebra.
	\begin{thm}\label{p:localvoa}
		Let $\cC$ be a category of modules for a VOA $V$, containing $V$, with a natural vertex tensor category structure, and let $U\supseteq V$ be a VOA with the conformal vector of $V$ such that $U\in\cC$. Then the category of grading-restricted generalized $U$-modules whose restrictions to $V$ lie in $\cC$ is isomorphic, as a braided tensor category, to the category $\cC_U^0$ of local $U$-modules in $\cC$.
	\end{thm}
	The strong rationality of an extension can be detected by its spherical dimension \cite{McIndex}.
	\begin{thm}\label{p:finiteindex}
		Let $V\subseteq U$ be an extension with common conformal vector, where $V$ is strongly rational. Then $U$ is strongly rational if and only if $U$ is simple, of CFT type and has nonzero spherical dimension as a $V$-module.
	\end{thm}
	Conversely, a simple extension of CFT type gives an algebra with the following properties.
	\begin{prop}\label{p:extcond}
		If $V$ is strongly rational and $U\supseteq V$ is a simple extension of CFT type with common conformal vector, then $U$ is strongly rational, and $U$ is a connected commutative algebra in $\Rep(V)$ with trivial twist, nonzero dimension and nondegenerate trace pairing.
	\end{prop}
	Here $U$ is a commutative algebra with trivial twist by Theorem~\ref{p:hkl}. Now we show that $U$ is connected. Note that a $V$-homomorphism $f\colon V\to U$ is determined by $w=f(\one)$, which satisfies $L(-1)w=0$. For $u\in U$ and $n\ge0$, the identity $[L(-1),u_{n+1}]=-(n+1)u_n$ gives $u_nw=-\frac{1}{n+1}L(-1)u_{n+1}w$. Since $u_nw=0$ for large $n$, $w$ is vacuum-like, that is, $u_nw=0$ for all $u\in U$ and $n\ge0$. By \cite{Li94}, $u\mapsto u_{-1}w$ is an endomorphism of the simple $U$-module $U$ which maps $\one$ to $w$. So $w\in\mathbb{C}\one$ since $\End_U(U)=\mathbb{C}$. By \cite{CMSY}, $U$ is strongly rational, and hence its dimension is nonzero by Theorem~\ref{p:finiteindex}. Finally, $U$ is simple as a module over itself, so its trace pairing is nondegenerate by \cite{KO}.
	The following proposition from \cite{HKL,DNRXa} shows that every simple extension of CFT type is condensable when the vacuum alone has lowest weight.
	\begin{prop}\label{p:condensable}
		If $V$ is strongly rational and every nonvacuum simple $V$-module has positive lowest weight, then $\Rep(V)$ is pseudounitary, and every simple finite conformal extension of $V$ of CFT type is condensable in $\Rep(V)$.
	\end{prop}

	Now let $A$ be a simple VOA and $G$ a finite group of automorphisms of $A$. The following theorem was proved in \cite{Miy,CM} for solvable $G$, and in \cite{Riesen2} for arbitrary $G$. In \cite{Riesen2}, it is shown that $A^G$ is $C_2$-cofinite, and then the strong rationality of $A^G$ follows from \cite{McR}.
	\begin{thm}\label{p:orbrat}
		For a finite group $G$ of automorphisms of a strongly rational VOA $A$, the fixed-point subalgebra $A^G$ is strongly rational.
	\end{thm}
	When $A$ is strongly rational, so is $A^G$ by Theorem~\ref{p:orbrat}, and twisted $A$-modules can be described by right modules over the algebra $A$ \cite{McR,DNRXb}.
	\begin{thm}\label{p:gtwist}
		Suppose that $A^G$ has a vertex tensor category of modules containing $A$, for instance that $A$ is strongly rational, and regard $A$ as an algebra in it. Every right $A$-module in this category is a direct sum of $g$-twisted $A$-modules, $g\in G$, and the objects of the category $\cC_A(g)$ of Section~\ref{ss:aut} are exactly the $g$-twisted $A$-modules whose restrictions to $A^G$ lie in the category, with matching monodromy conventions.
	\end{thm}
	The following theorem from \cite{DLMc,McCompact,Ki} shows that the constituents of $A$ generate a copy of $\Rep(G)$.
	\begin{thm}\label{p:compact}
		For a compact Lie group $G$ acting continuously on a simple VOA $A$, suppose that the irreducible $A^G$-constituents of $A$ belong to a braided vertex tensor category. The functor $E\mapsto(E\otimes A)^G$ gives a tensor equivalence from $\Rep(G)$ onto the tensor subcategory generated by these constituents. For finite $G$, it carries the regular algebra $\mathrm{Fun}(G)$ to the algebra $A$.
	\end{thm}
	The modular invariance can be extended to twisted $A$-modules with insertions of commuting automorphisms \cite{DLM2}. For $k\in\Aut(A)$ and a weak $g$-twisted $A$-module $M$, we write $M\circ k=(M,Y_M(k\,\cdot,z))$, which is a weak $k^{-1}gk$-twisted $A$-module. For commuting $g,h\in G$ and a $g$-twisted $A$-module $M$ with $M\circ h\cong M$, let $\varphi(h)$ be an operator on $M$ such that $\varphi(h)Y_M(v,z)\varphi(h)^{-1}=Y_M(hv,z)$, and we put $Z_M(v,(g,h),\tau)=\tr_Mo(v)\varphi(h)q^{L(0)-\frac{c}{24}}$.
	\begin{thm}\label{p:dlm}
		Let $A$ be $C_2$-cofinite and $g$-rational for every $g\in G$. For commuting $g,h\in G$, a $g$-twisted $A$-module $M$ with $M\circ h\cong M$, and $v\in A$ homogeneous for $L[0]$ and fixed by $g$ and $h$, the function $\tau^{-\mathrm{wt}[v]}Z_M(v,(g,h),-\frac1\tau)$ is a linear combination of the functions $Z_N(v,(h,g^{-1}),\tau)$, where $N$ runs over the irreducible $h$-twisted $A$-modules with $N\circ g\cong N$. On an irreducible $g$-twisted $A$-module, $e^{2\pi\mathrm iL(0)}$ implements $g$ or $g^{-1}$, depending on the convention for twisted $A$-modules.
	\end{thm}
	For the pair $(g,1)$, the coefficients in
	\[
	Z_M\Bigl(v,(g,1),-\frac{1}{\tau}\Bigr)=\tau^{\mathrm{wt}[v]}\sum_NS_{M,N}Z_N\bigl(v,(1,g^{-1}),\tau\bigr)
	\]
	form the orbifold $S$-matrix in \cite{DLM2}, which is also used in \cite{DLtw,JiangSun}.
	The restriction of a twisted $A$-module to $A^G$ can be described by projective representations of stabilizers. For an irreducible $g$-twisted $A$-module $M$, let $G_M=\{k\in G:M\circ k\cong M\}$ be its stabilizer. If we choose operators $\varphi(k)$ as above for $k\in G_M$, then we get a projective representation of $G_M$ on $M$ with a multiplier $\alpha_M$. The following theorem from \cite{DY,MT,DRX} shows that every irreducible $A^G$-module appears in a twisted $A$-module, and this projective representation decomposes $M$ as an $A^G$-module.
	\begin{thm}\label{pre:stab}
		Let $A$ be simple of CFT type, and let $A^G$ be rational, $C_2$-cofinite, self-contragredient and of CFT type. Every irreducible $A^G$-module occurs in an irreducible $g$-twisted $A$-module for some $g\in G$. For an irreducible $g$-twisted $A$-module $M$, we have $M=\bigoplus_\lambda W_\lambda\otimes M_\lambda$, where $\lambda$ runs over all irreducible $\alpha_M$-projective representations $W_\lambda$ of $G_M$, and the $M_\lambda$ are irreducible and pairwise inequivalent $A^G$-modules.
	\end{thm}
	We use the following notion for braided fusion categories \cite{EGNO}.
	\begin{de}\label{d:tannakian}{\em
		A braided fusion category $\cE$ is \emph{symmetric} if $c_{Y,X}c_{X,Y}=\id_{X\otimes Y}$ for all $X,Y\in\cE$. A symmetric fusion category is \emph{Tannakian} if it is braided equivalent to the category $\Rep(G)$ of finite-dimensional representations of a finite group $G$, with the braiding given by the flip of tensor factors. A fusion subcategory of a braided fusion category is called Tannakian if it is Tannakian with the restricted braiding.}
	\end{de}
	Now let $A$ be a strongly rational VOA, let $G$ be a finite group of automorphisms of $A$, and let $V=A^G$, which is strongly rational by Theorem~\ref{p:orbrat}. Let $\cC=\Rep(V)$. In the next four propositions, we collect some known facts in this setting, which will be used in Section~\ref{sec:verlinde}. Since $V$ contains the conformal vector of $A$, Proposition~\ref{p:extcond} can be applied to $V\subset A$, and the summands of $A$ are described by Theorem~\ref{p:compact} and \cite{DLMc,Ki}.
	\begin{prop}\label{p:orbsetup}
		The algebra $A$ is condensable in $\cC$, and the simple summands of $A$ generate a Tannakian subcategory $\cE\subseteq\cC$ equivalent to $\Rep(G)$, under which $A$ corresponds to the regular algebra $\mathrm{Fun}(G)$. In particular, $d(A)=|G|$.
	\end{prop}
	Since $A$ is condensable, we can apply Proposition~\ref{p:sphdim} to $A$. Together with $D^2=\dim(\cC)$, we have the following proposition.
	\begin{prop}\label{p:orbdim}
		We have $\dim(\cC_A)=d(A)\dim(\cC_A^0)$ and $D^2=d(A)^2\dim(\cC_A^0)$.
	\end{prop}
	The grading of $\cC_A$ by twisted $A$-modules is given by Theorems~\ref{p:twistgrading} and~\ref{p:gtwist} \cite{McR,DNRXb}, and its neutral component is described by Theorem~\ref{p:localvoa} \cite{HKL,CKM2}.
	\begin{prop}\label{p:orbgrading}
		The category $\cC_A=\bigoplus_{g\in G}\cC_A(g)$ is faithfully graded by $G$, where $\cC_A(g)$ consists of the $g$-twisted $A$-modules, and $\cC_A(1)=\cC_A^0\simeq\Rep(A)$.
	\end{prop}
	For every $g\in G$, the fixed-point subalgebra $A^{\langle g\rangle}$ is strongly rational by Theorem~\ref{p:orbrat}. Then the argument in \cite{ADJR} gives the $g$-rationality of $A$.
	\begin{prop}\label{p:grational}
		The VOA $A$ is $g$-rational for every $g\in G$. In particular, Theorem~\ref{p:dlm} applies to $A$ and $G$.
	\end{prop}
	Hence the orbifold $S$-matrix in \cite{DLM2} is defined. We use the left action $\mu^l_N$ in Section~\ref{ss:modcat}. Under this left action, the braiding $c_{X,M}$ is the half-braiding of $\alpha^+(X)$ for $X\in\cC$ and $M\in\cC_A$. If we use the opposite left action, then $g$ should be replaced by $g^{-1}$ in some statements of Section~\ref{sec:verlinde}.

	Note that each $k\in G$ is an algebra automorphism of $A$ in $\cC$. For $M\in\cC_A$, we put $M\circ k=(\underline M,\mu_M\circ(\id_{\underline M}\otimes k))$, which is $M$ with the action of $A$ twisted by $k$, as for the twisted $A$-modules above. If we use the notation ${}^kM=(\underline M,\mu_M\circ(\id_{\underline M}\otimes k^{-1}))$, then ${}^kM=M\circ k^{-1}$. This defines a strict action of $G$ on $\cC_A$ by tensor autoequivalences which are the identity on underlying objects. Indeed, the relations defining $(M\circ k)\otimes_A(N\circ k)$ are those of $M\otimes_AN$ precomposed with the automorphism $\id\otimes k\otimes\id$. Since the double braiding is natural, \eqref{eq:twist} gives $\cC_A(g)\circ k=\cC_A(k^{-1}gk)$. In particular, $G$ permutes $\Irr(\cC_A^0)$. For $P\in\Irr(\cC_A^0)$ and $h\in G$, we put
	\[
	G_P=\{k\in G:P\circ k\cong P\},\quad \Irr(\cC_A^0)^h=\{P\in\Irr(\cC_A^0):h\in G_P\}.
	\]
	For $k\in G_P$, let $\varphi_P(k)$ be a nonzero element of $\Hom_{\cC_A}(P\circ k^{-1},P)$ such that $\varphi_P(1)=\id_P$. Equivalently, $\varphi_P(k)$ is a $V$-linear automorphism of $\underline P$ such that
	\begin{equation}\label{eq:phi}
	\varphi_P(k)\circ\mu_P=\mu_P\circ(\varphi_P(k)\otimes k),
	\end{equation}
	that is, $\varphi_P(k)Y_P(a,z)\varphi_P(k)^{-1}=Y_P(ka,z)$ under Theorem~\ref{p:localvoa}. By Schur's lemma, $\varphi_P(k)$ is unique up to a scalar. Since $\varphi_P(k)\varphi_P(l)$ satisfies \eqref{eq:phi} with $kl$, there exists a $2$-cocycle $\gamma_P\in Z^2(G_P,\mathbb{C}^\times)$ such that
	\begin{equation}\label{eq:cocycle}
	\varphi_P(k)\varphi_P(l)=\gamma_P(k,l)\varphi_P(kl).
	\end{equation}
	This is the multiplier of the projective representation of $G_P$ on $P$ in Theorem~\ref{pre:stab}. If we replace $\varphi_P(k)$ by $\lambda(k)\varphi_P(k)$, then $\gamma_P$ is changed by the coboundary of $\lambda$.

	\section{Relative Quantum Dimensions}\label{sec:relative}

	In this section, we use relative quantum dimensions to compare the graded dimensions of an object with multiplicities in a finite semisimple category with those of an arbitrary reference module. This extends the comparisons in \cite{GS}. For a conformal extension $A$, the natural denominator is $Z_A$, and a summand $M_i$ of lowest weight $h_i$ contributes $(M_i)_n$, of dimension $a_i(n-h_i)$, to $A_n$. The limits are determined by the first terms of the transformed characters at the cusp $0$. When a single simple $V$-module has lowest weight, we locate the lowest weight by the modular matrix, and then the quantum dimensions of right $A$-modules are identified with Frobenius-Perron dimensions; see \cite{DJX,DRX} for twisted modules of an orbifold. Taking $A$ as the reference module, we get a functional $\tau_A$ on $\End_V(A)$. Throughout this section, $V$ is a nontrivial strongly rational vertex operator algebra of central charge $c$, with the notation in Section~\ref{sec:intro}, and $\cC=\Rep(V)$.

	\begin{de}\label{d:reference}{\em
		Let $\cE$ be a finite semisimple $\mathbb{C}$-linear category. A \emph{reference module} is a nonzero ordinary $V$-module $P=\bigoplus_ip_iM_i$, $p_i\in\mathbb{Z}_{\ge0}$. For objects $E_i$ of $\cE$, one for each $M_i$, we call $X:=\bigoplus_iE_i\boxtimes M_i$ an \emph{object with multiplicities} in $\cE$, and put
		\[
		X[n]:=\bigoplus_i E_i^{\oplus a_i(n)},\quad
		X[\le N]:=\bigoplus_{n=0}^N X[n],
		\]
		\[
		p(n):=\sum_i p_i a_i(n),\quad
		p_{\le N}:=\sum_{n=0}^N p(n),\quad Z_P:=\sum_i p_iZ_i .
		\]
		For a nonzero row $w=(w_i)_i$ of nonnegative numbers, we put
		\[
		r(w):=\min_{w_i>0}r_i,\quad b(w):=\sum_{r_i=r(w)}w_i b_i ,
		\]
		and we write $p:=(p_i)_i$. For $X\ne0$, we put $r_X:=\min_{E_i\ne0}r_i$.}
	\end{de}
	In $K_0(\cE)\otimes_{\mathbb{Z}}\mathbb{R}$, the coordinate of $[E_i]$ at a simple object is its multiplicity in $E_i$. So each coordinate of $[X[n]]$ is a finite nonnegative sum of graded dimensions, and we compare classes by these coordinates. For integers $t_i$, we put $C_w(n):=\sum_iw_i a_i(n-t_i)$, and we let $\gamma:=-4\pi^2r(w)$. The following lemma gives the asymptotics which determine the three limits.

	\begin{lem}\label{l:finite}
		For all $t_i\in\mathbb{Z}$, as $n\to\infty$ and $N\to\infty$, respectively,
		\begin{equation}
		C_w(n)\sim\frac{b(w)\sqrt[4]{\gamma}}{2\sqrt\pi\,\sqrt[4]{n^3}}e^{2\sqrt{\gamma n}},\quad
		\sum_{n=0}^N C_w(n)\sim
		\frac{b(w)}{2\sqrt\pi\,\sqrt[4]{\gamma N}}e^{2\sqrt{\gamma N}} .
		\label{eq:sumasy}
		\end{equation}
	\end{lem}
	\begin{proof}
		Firstly, we consider a single unshifted row $a_i(n)$. By Corollary~\ref{p:sector}, the series $R_i(q)$ satisfies the hypotheses of Theorem~\ref{p:ingham} with $b=b_i>0$ and $\gamma=\gamma_i>0$, and we get the second formula of \eqref{eq:sumasy}. If we replace the finitely many coefficients $a_i(n)$, $n<n_i$, by zero, then neither these hypotheses nor the asymptotics change. By Proposition~\ref{p:monotone}, the new coefficients $c_n$ satisfy $c_n\le c_{n+1}$ for all $n$. So we also get the first formula by Theorem~\ref{p:ingham}. Note that a fixed shift changes neither formula, and in a finite sum the rows with $r_i>r(w)$ are of lower exponential order.
	\end{proof}

	Using Lemma~\ref{l:finite}, we compare the graded dimensions of $X$ with those of $P$ as follows.
	\begin{prop}\label{prop:relative}
		Let $V\ne\mathbb{C}\one$ be strongly rational, and let $\tau=\mathrm iy$ with $y>0$. In every simple coordinate the limits
		\begin{equation}\label{eq:mainrel}
		\lim\limits_{n\to\infty}\frac{[X[n]]}{p(n)},\quad
		\lim\limits_{N\to\infty}\frac{[X[\le N]]}{p_{\le N}},\quad
		\lim\limits_{y\to0^{+}}\frac{\sum_i[E_i]Z_i(\tau)}{Z_P(\tau)}
		\end{equation}
		exist in $[0,\infty]$ and are equal. They do not change if the grade indices of the summands of $X$ and of $P$ are shifted by fixed integers.
	\end{prop}
	\begin{proof}
		For a simple $E$ of $\cE$, we put $w_i=[E_i:E]$. If $w\ne0$, then by Lemma~\ref{p:first} we have $\sum_i w_i Z_i(\tau)\sim b(w)(q')^{r(w)}$ as $y\to0^{+}$. Dividing this formula and \eqref{eq:sumasy} by the same expressions for $p$, we see that in all three cases, and after any fixed shifts, the limit is
		\begin{equation}\label{eq:relativecase}
		\begin{cases}
		0&r(w)>r(p),\\
		\frac{b(w)}{b(p)}&r(w)=r(p),\\
			+\infty&r(w)<r(p),
		\end{cases}
		\end{equation}
		where the denominators are eventually positive.
	\end{proof}
	Note that the values of these limits are determined by the first terms. When a single simple $V$-module has lowest weight, they are Frobenius-Perron dimensions, since the lowest weight can be located by the modular matrix as follows. Let $s$ be the normalized modular matrix of $\Rep(V)$ with $s_{0j}=\frac{d_j}{D}$ and $D=\sqrt{\sum_id_i^2}$, and let $S$ be the $S$-matrix in Proposition~\ref{p:sign}, so that $S_{ij}=\epsilon s_{i^*,j}$. By Propositions~\ref{p:s} and~\ref{p:fp}, there is a unique label $\varpi$ such that $\frac{s_{i\varpi}}{s_{0\varpi}}=\FP(M_i)$ for all $i$. Let $h_*:=\min_jh_j$ and $J:=\{j:h_j=h_*\}$. The lowest weight may be attained away from the vacuum. For example, the nonvacuum simple module of $L(-\frac{22}{5},0)$ has lowest weight $-\frac{1}{5}$ \cite{FZ,Wang}. The following lemma shows that the lowest weight is attained at the unique column of $S$ with positive entries, as proposed in \cite{Gannon}.

	\begin{lem}\label{l:least}
		Let $V$ be strongly rational. Then $S_{0\varpi}>0$ and $h_\varpi=\min_jh_j$. In particular $S_{i\varpi}=S_{0\varpi}\FP(M_i)>0$ for every $i$, and $\varpi$ is the only label whose column of $S$ has positive entries.
	\end{lem}
	\begin{proof}
		Let $L_i=\sum_{j\in J}S_{ij}a_j(0)$. By Theorem~\ref{p:zhu}, we have $Z_i(\mathrm i y)=\sum_jS_{ij}Z_j(\frac{\mathrm i}{y})$, and $Z_j(\frac{\mathrm i}{y})=\exp\bigl(-\frac{2\pi}{y}(h_j-\frac{c}{24})\bigr)\bigl(a_j(0)+o(1)\bigr)$ as $y\to0^{+}$. Hence
		\[
		L_i=\lim\limits_{y\to0^{+}}\exp\Bigl(\frac{2\pi}{y}\Bigl(h_*-\frac{c}{24}\Bigr)\Bigr)Z_i(\mathrm i y)\ge0,
		\]
		and the vector $L=(L_i)_i$ is nonzero since $S$ is invertible and $a_j(0)\ge1$. Since $S_{ij}=\epsilon s_{i^*,j}$ by Proposition~\ref{p:sign}, $(S^{-1})_{ij}=S_{i^*,j}$ and $\FP(M_{i^*})=\FP(M_i)$, we get $S_{i\varpi}=\epsilon s_{i^*,\varpi}=S_{0\varpi}\FP(M_i)$ and $(S^{-1})_{\varpi i}=S_{\varpi^*,i}=\epsilon s_{\varpi i}=S_{0\varpi}\FP(M_i)$. Applying $S^{-1}$ to $L$, we see that $S_{0\varpi}\sum_i\FP(M_i)L_i$ is equal to $a_\varpi(0)$ if $\varpi\in J$, and is $0$ otherwise. Note that the sum $\sum_i\FP(M_i)L_i$ is positive, and $S_{0\varpi}=\frac{\epsilon d_\varpi}{D}\ne0$ by Proposition~\ref{p:square}. Hence $\varpi\in J$ and $S_{0\varpi}=\frac{a_\varpi(0)}{\sum_i\FP(M_i)L_i}>0$. If every entry of a column $\ell$ of $S$ is positive, then $i\mapsto\frac{S_{i\ell}}{S_{0\ell}}$ is a character of the fusion ring which is positive on the simple basis, and so is $i\mapsto\frac{S_{i\varpi}}{S_{0\varpi}}=\FP(M_i)$. By Proposition~\ref{p:fp}, these two characters are equal, and hence $\ell=\varpi$ by Proposition~\ref{p:s} for $S$.
	\end{proof}

	Now we compute the common value of the limits in Proposition~\ref{prop:relative}.
	\begin{prop}\label{prop:relvalue}
		Let $X\ne0$. The common value of the limits \eqref{eq:mainrel} is finite in every coordinate if and only if $r_X\ge r(p)$. It is zero if $r_X>r(p)$, and if $r_X=r(p)$ it is
		\[
		\frac{1}{b(p)}\sum_{r_i=r(p)}b_i[E_i].
		\]
		If $M_u$ alone has lowest conformal weight, the common value is $\frac{1}{\FP(P)}\sum_i\FP(M_i)[E_i]$.
	\end{prop}
	\begin{proof}
		For a simple $E$ of $\cE$, let $w_i=[E_i:E]$ be as in the proof of Proposition~\ref{prop:relative}. Then the coordinate at $E$ is given by \eqref{eq:relativecase}. Since $r(w)\ge r_X$ for every $E$, and the equality holds for some $E$, we get the first two assertions. If $J=\{u\}$, then $u=\varpi$ by Lemma~\ref{l:least}, and the coefficient of $(q')^{h_u-\frac{c}{24}}$ in $Z_i$ is $S_{iu}a_u(0)=S_{0u}\FP(M_i)a_u(0)\ne0$. So $r_i=h_u-\frac{c}{24}$ and $b_i=b_0\FP(M_i)$ for every $i$, and we get the last value.
	\end{proof}

	The previous propositions lead us to the following definition.
	\begin{de}\label{d:relqdim}{\em
		For $X\ne0$, we denote the common value of the limits \eqref{eq:mainrel} by $\QDim_{V,\cE}(X\mid P)$ when it is finite, and call it the \emph{relative quantum dimension} of $X$ with respect to $P$. We also put $\QDim_{V,\cE}(0\mid P):=0$.}
	\end{de}
	Since characters are additive,
	\[
	\QDim_{V,\cE}(X\oplus X'\mid P)=\QDim_{V,\cE}(X\mid P)+\QDim_{V,\cE}(X'\mid P)
	\]
	whenever the right side is finite. If $J=\{u\}$, the relative quantum dimension is also multiplicative. Indeed, let $X'=\bigoplus_jE'_j\boxtimes M_j$ be an object with multiplicities in a finite semisimple $\mathbb{C}$-linear category $\cE'$, let $P'$ be a nonzero ordinary $V$-module, and put $X\otimes X':=\bigoplus_{i,j}(E_i\boxtimes E'_j)\boxtimes(M_i\otimes M_j)$. Since $\FP$ is multiplicative under fusion, Proposition~\ref{prop:relvalue} gives
	\[
	\QDim_{V,\cE\boxtimes\cE'}(X\otimes X'\mid P\otimes P')=\QDim_{V,\cE}(X\mid P)\otimes\QDim_{V,\cE'}(X'\mid P'),
	\]
	where $K_0(\cE\boxtimes\cE')$ is identified with $K_0(\cE)\otimes_{\mathbb{Z}}K_0(\cE')$.

	Now we take a finite conformal extension $V\subset A$ of CFT type as the reference module, where $A=\bigoplus_iW_i\otimes M_i$ and $m_i=\dim W_i$ are as in Section~\ref{sec:intro}, and we put $m=(m_i)_i$. Note that a nonzero map $M_i\to A$ is injective and $A$ is graded by nonnegative integers, so $h_i\in\mathbb{Z}_{\ge0}$ whenever $m_i>0$. A $V$-endomorphism $T$ of $A$ acts on $W_i$ by $T_i(w)=T\circ w$, and it corresponds to $\bigoplus_iT_i\otimes\id_{M_i}$. Let
	\[
	\tau_A(T):=\frac{1}{b(m)}\sum_{m_i>0,\ r_i=r(m)}b_i\tr_{W_i}T_i .
	\]
	
	We have the analogy of Proposition~\ref{prop:relative}.
	\begin{prop}\label{c:trace}
		Let $T\in\End_V(A)$, and let $\tau=\mathrm iy$ with $y>0$. As $n\to\infty$, $N\to\infty$ and $y\to0^{+}$, respectively,
		\[
		\frac{\tr_{A_n}T}{\dim A_n},\quad
		\frac{\sum_{n\le N}\tr_{A_n}T}{\sum_{n\le N}\dim A_n},\quad
		\frac{\tr_A\bigl(Tq^{L(0)-\frac{c}{24}}\bigr)}{Z_A(\tau)}
		\]
		tend to $\tau_A(T)$. For $\lambda\in\mathbb{C}$, the proportion of the eigenvalue $\lambda$ of $T$ on $A_n$, counted with algebraic multiplicity, tends as $n\to\infty$ to
		\[
		\frac{1}{b(m)}\sum_{m_i>0,\ r_i=r(m)}b_i\operatorname{mult}_\lambda(T_i).
		\]
	\end{prop}
	\begin{proof}
		Since $\tr_{A_n}T=\sum_i a_i(n-h_i)\tr T_i$, the first assertion follows from Propositions~\ref{prop:relative} and~\ref{prop:relvalue} applied to each $M_i$ and $A$. For the eigenvalues, we apply the first assertion to the projection onto the generalized $\lambda$-eigenspace, whose traces on the spaces $W_i$ are $\operatorname{mult}_\lambda(T_i)$.
	\end{proof}
	For a condensable $A$, we denote by $\underline Y$ the $V$-module obtained by restricting a right $A$-module $Y$ to $V$, and let $d(A)=d_\cC(A)$. By Proposition~\ref{p:localtrace}, we have $\rho([L])=d_A(L)\id_A$ for $L\in\cC_A^0$, so $\tau_A(\rho([L]))=d_A(L)$ for every $J$. For nonlocal right $A$-modules, we use the categorical trace, which can be computed in two ways as follows.

	\begin{lem}\label{l:twotraces}
		For $T\in\End_V(A)$ and $w\in K(\cC_A)$,
		\[
		\tr_{\cC}T=\sum_i d_i\tr_{W_i}T_i,\quad
		\tr_{\cC}\rho(w)=d(A)\sum_{L\in\Irr(\cC_A^0)}d_A(L)[w:L].
		\]
	\end{lem}
	\begin{proof}
		We choose inclusions $u_{ia}:M_i\to A$ and projections $v_{ia}:A\to M_i$ for each copy such that $\sum_{i,a}u_{ia}v_{ia}=\id_A$. By the cyclicity of the trace, we have
		\[
		\tr_\cC T=\DgTrA=\sum_{i,a}\DgTrC=\sum_{i,a}(T_i)_{aa}d_i .
		\]
		For simple $Y$, by Proposition~\ref{p:localtrace}, the trace is zero if $Y$ is nonlocal, and $\rho([Y])=d_A(Y)\id_A$ if $Y$ is local. In the latter case, \eqref{eq:rhodiag} gives
		\[
		\tr_\cC\rho([Y])=\frac{1}{d(A)}\,\DgTrRho=d_A(Y)\,\DgLoopA=d(A)d_A(Y).
		\]
		The second identity follows by linearity.
	\end{proof}

	The following corollary shows that the ratio of the character of a right $A$-module to the character of $A$ gives its Frobenius-Perron dimension over $A$.
	\begin{coro}\label{c:modratio}
		If $J=\{u\}$ and $A$ is condensable, then for every right $A$-module $Y$, $\frac{Z_{\underline Y}(\tau)}{Z_A(\tau)}\to\FP_{\cC_A}(Y)$ as $y\to0^{+}$, where $\tau=\mathrm iy$. For local $Y$ the ratio gives its ordinary quantum dimension over $A$.
	\end{coro}
	\begin{proof}
		By Proposition~\ref{prop:relvalue}, the limit is $\frac{\FP_{\cC}(\underline Y)}{\FP_{\cC}(A)}$, which is equal to $\FP_{\cC_A}(Y)$ by Proposition~\ref{p:objectdim}. For local $Y$, Theorem~\ref{p:localvoa} identifies its grading operator with the one obtained by restriction to $V$. So the numerator and the denominator are its character and the vacuum character over $A$, respectively.
	\end{proof}
	For a right $A$-module $M$, we denote by $\qdim_AM$ the limit of $\frac{Z_{\underline M}(\mathrm iy)}{Z_A(\mathrm iy)}$ as $y\to0^{+}$ if it exists. Since the conformal vector of $A$ lies in $V$, $Z_{\underline M}$ is the character of $M$, even if $M$ is a twisted $A$-module. Thus when $J=\{u\}$, Corollary~\ref{c:modratio} gives $\qdim_AM=\FP_{\cC_A}(M)$ for every right $A$-module $M$, twisted or not.

	\section{Fusion Traces and Group Orbifolds}\label{sec:trace}

	In this section, we compute the modular transform of a fusion trace by evaluating a categorical trace in two ways. One way is through the multiplicity spaces of $A$, on which free right $A$-modules act by scalars, and the other way is through the local summands of products of right $A$-modules. Then comparing leading terms at the cusp $0$, we relate the functional $\tau_A$ to the fusion action. When the vacuum alone has lowest conformal weight, this relation becomes a criterion for group orbifolds by using the components of $\cC_A$ \cite{DNRXb}. In Example~\ref{e:u4b}, we illustrate this criterion by the extension generated by two Ising vectors \cite{LYY,JZ}. Throughout this section, $V\ne\mathbb{C}\one$ is a strongly rational vertex operator algebra, and $V\subset A$ is a finite conformal extension of CFT type such that $A$ is condensable in $\cC=\Rep(V)$.

	Note that the unit of $K(\cC_A)$ is $1=[A]$. We use the fusion trace $F_z$, the $V$-module $\underline Y$ underlying a right $A$-module $Y$ and the numbers $n_j(z)$ in Section~\ref{sec:intro}, the idempotent $e_1$, the matrices $S$ and $s$, $D$ and $d_i=d_\cC(M_i)$ in Section~\ref{sec:pre}, and the functional $\tau_A$ in Proposition~\ref{c:trace}. For $z\in K(\cC_A)$, we put $\chi_i(z):=\tr_{W_i}\rho(z)_i$, and $\chi_i:=0$ when $m_i=0$. Then $F_z=\sum_i\chi_i(z)Z_i$.

	\begin{lem}\label{l:nrestrict}
		For every $z\in K(\cC_A)$, $\sum_jn_j(z)[M_j]$ is the restriction to $V$ of $\dim(\cC_A^0)\,ze_1$.
	\end{lem}
	\begin{proof}
		Since both sides are linear in $z$, we may assume that $z=[Y]$ for a right $A$-module $Y$. Then $\dim(\cC_A^0)[Y]e_1=\sum_{L\in\Irr(\cC_A^0)}d_A(L)[Y\otimes_AL]$, and its restriction to $V$ is
		$$\sum_Ld_A(L)\sum_j[\underline{Y\otimes_AL}:M_j]\,[M_j]=\sum_jn_j([Y])[M_j],$$
		which is what we want.
	\end{proof}

  	We now show that $n_j$ and $\chi_i$ can be expressed in terms of each other.

	\begin{lem}\label{l:fourier}
		For every $z\in K(\cC_A)$, we have
		\[
		S_{00}d(A)n_j(z)=\sum_iS_{ij}\chi_i(z),\quad
		\chi_i(z)=S_{00}d(A)\sum_jS_{i^*,j}n_j(z).
		\]
	\end{lem}
	\begin{proof}
		It is enough to consider $z=[Y]$. Let $w=[\alpha(M_j)\otimes_A Y]$. By Proposition~\ref{p:free} in the form \eqref{eq:hopf}, Lemma~\ref{l:twotraces} and Proposition~\ref{p:sign}, we have
		\[
		\tr_\cC\rho(w)=\DgFA=\sum_i\chi_i([Y])\,\DgHopfLink=D\sum_i s_{ij}\chi_i([Y])=\frac{1}{S_{00}}\sum_iS_{i^*,j}\chi_i([Y]).
		\]
		For local simple $L$, by rigidity and Proposition~\ref{p:adj}, we have
		\[
		[w:L]=\dim\Hom_A(\alpha(M_j),L\otimes_A Y^*)=[\underline{L\otimes_A Y^*}:M_j]=[\underline{Y\otimes_A L^*}:M_{j^*}].
		\]
		The last equality comes from dualizing $Y\otimes_A L^*$, since the $V$-module underlying the dual of a right $A$-module is the dual of its underlying $V$-module. Summing with $d_A(L)=d_A(L^*)$ in Lemma~\ref{l:twotraces}, we get $\tr_\cC\rho(w)=d(A)n_{j^*}([Y])$. Replacing $j$ by $j^*$ and using $S_{i^*,j^*}=S_{ij}$, we get the first identity. Note that $\sum_jS_{k^*,j}S_{ij}=\delta_{ki}$ by Proposition~\ref{p:s} for $S$. So multiplying the first identity by $S_{k^*,j}$ and summing over $j$, we get the second identity.
	\end{proof}
	By Proposition~\ref{p:indicator}, the second identity of Lemma~\ref{l:fourier} expresses the generalized Frobenius-Schur indicators of right $A$-modules by their restrictions to $V$. This identity appears in \cite{DNRXa} as a step in the proof that the nonzero $W_i$ are irreducible.
	\begin{proof}[Proof of Theorem~\ref{main:fusion}]
		Since $F_z=\sum_i\chi_i(z)Z_i$, Lemma~\ref{l:fourier} and \eqref{eq:charS} give
		\[
		F_z(\tau)=S_{00}d(A)\sum_jn_j(z)\sum_iS_{i^*,j}Z_i(\tau)
		=S_{00}d(A)\sum_j n_j(z)Z_j\Bigl(-\frac{1}{\tau}\Bigr),
		\]
		which is \eqref{eq:maininv}. The formula for $[Y]$ comes from the definition of $n_j([Y])$.
	\end{proof}

	For arbitrary $J$, the expansion \eqref{eq:maininv} determines $\tau_A\circ\rho$. Note that the exponents $h_j+k-\frac{c}{24}$, $k\ge0$, form a discrete set bounded below. For $z\in K(\cC_A)$ and such an exponent $v$, we put $c_v(z):=\sum n_j(z)a_j(k)$, where the sum is over the finitely many pairs $(j,k)$ with $h_j+k-\frac{c}{24}=v$. Then $\sum_jn_j(z)Z_j(-\frac{1}{\tau})=\sum_vc_v(z)(q')^v$. Recall the multiplicity vector $m=(m_i)_i$ of $A$ and the numbers $r(m)$ and $b(m)$ in Definition~\ref{d:reference}. The following theorem shows that the leading coefficient of \eqref{eq:maininv}, normalized by its value at $z=1$, is equal to $\tau_A(\rho(z))$.

	\begin{thm}\label{t:leading}
		Let $V\ne\mathbb{C}\one$ be a strongly rational VOA, let $V\subset A$ be a finite conformal extension of CFT type such that $A$ is condensable in $\Rep(V)$, and let $z\in K(\cC_A)$. Then $c_v(z)=0$ for $v<r(m)$, $S_{00}d(A)c_{r(m)}(1)=b(m)>0$, and
		\[
		\tau_A(\rho(z))=\frac{c_{r(m)}(z)}{c_{r(m)}(1)}.
		\]
	\end{thm}
	\begin{proof}
		Let $\tau=\mathrm iy$ with $y>0$. Then $q'=e^{-\frac{2\pi}{y}}\in(0,1)$, and $q'\to0^{+}$ as $y\to0^{+}$. Firstly, we consider a series $\sum_vg_v(q')^v$ which converges absolutely over a discrete set of exponents bounded below, and let $v_0$ be the least $v$ with $g_v\ne0$. If $\delta$ is the gap to the next exponent and $0<q'\le q'_0<1$, then the remaining terms are bounded by $(q')^{v_0}(\frac{q'}{q'_0})^\delta\sum_{v>v_0}|g_v|(q'_0)^{v-v_0}$. So the sum is $g_{v_0}(q')^{v_0}(1+o(1))$ as $y\to0^{+}$. By Theorem~\ref{main:fusion}, we have $F_z(\tau)=S_{00}d(A)\sum_vc_v(z)(q')^v$. For $z=1$, this is $Z_A(\tau)=\sum_im_iZ_i(\tau)=b(m)(q')^{r(m)}(1+o(1))$ as $y\to0^{+}$ by Lemma~\ref{p:first}, and hence $S_{00}d(A)c_{r(m)}(1)=b(m)$. Since $|\chi_i(z)|\le Km_i$ for some $K$ and $Z_i(\tau)>0$, we have $|F_z(\tau)|\le KZ_A(\tau)$. Thus $F_z(\tau)=O((q')^{r(m)})$ as $y\to0^{+}$, and $c_v(z)=0$ for $v<r(m)$. Dividing the two expansions, we see that $\frac{F_z(\tau)}{Z_A(\tau)}$ tends to $\frac{c_{r(m)}(z)}{c_{r(m)}(1)}$ as $y\to0^{+}$. By Proposition~\ref{c:trace}, this limit is $\tau_A(\rho(z))$, and the proof is complete.
	\end{proof}

	Now we consider the special case of automorphisms. Let $\sigma\in\Aut^{\mathrm{alg}}_\cC(A)$, and let $X$ be a simple $\sigma$-twisted $A$-module. By Theorem~\ref{p:twistnonzero}, we have $\rho([X])=d_A(X)\sigma$, and the modules $X\otimes_AL$ are also $\sigma$-twisted. Therefore, by Theorem~\ref{main:fusion}, $\tr_A(\sigma q^{L(0)-\frac{c}{24}})$ is a linear combination of the characters at $-\frac{1}{\tau}$ of $\sigma$-twisted $A$-modules restricted to $V$. This is the form of Theorem~\ref{p:dlm} for the pair $(1,\sigma)$. Theorem~\ref{main:fusion} can also be applied to simple right $A$-modules whose normalized operators are not automorphisms.

	Lemma~\ref{l:fourier} also gives constraints on the restrictions of right $A$-modules to $V$. For $z=1$, its second identity recovers the multiplicities $m_i$ of $A$ from the restrictions of the local $A$-modules to $V$. For $m_i=0$, it gives $\sum_jS_{i^*,j}n_j(z)=0$, which is a system of linear constraints on the multiplicities of simple $V$-modules in the restriction of every right $A$-module to $V$.

	From now on, we assume that every nonvacuum simple $V$-module has positive lowest weight, that is, the vacuum alone has lowest conformal weight. So $J=\{0\}$ and $h_j>0$ for $j\ne0$. Firstly, we give the consequences of $J=\{0\}$ for dimensions and leading terms.

	\begin{lem}\label{lem:positive}
		$d_i=\FP(M_i)>0$ for every $i$, $d(A)=\FP_\cC(A)=\qdim_VA$, and $d_A(Y)=\FP_{\cC_A}(Y)>0$ for every nonzero $Y\in\cC_A$. For every fusion subcategory $\cB\subseteq\cC_A$, $\dim(\cB)=\FP(\cB)$.
	\end{lem}
	\begin{proof}
		By Propositions~\ref{p:djx} and~\ref{p:sign}, we have $d_i=\frac{S_{i0}}{S_{00}}=\qdim_VM_i>0$ for every $i$. By Proposition~\ref{p:s}, these numbers form a character of the fusion ring, so $d_i=\FP(M_i)$ by Proposition~\ref{p:fp}. Then the statements on $\cC_A$ follow from Propositions~\ref{p:sdim} and~\ref{p:objectdim}.
	\end{proof}
	Next, we determine the first terms of the characters at the cusp $0$.
	\begin{lem}\label{lem:leading}
		$c>0$, and $r_i=-\frac{c}{24}$, $b_i=\frac{d_i}{D}$ for every $i$. Moreover $S_{00}=\frac{1}{D}$, $\dim(\cC_A^0)=\frac{D^2}{d(A)^2}$ and $S_{00}d(A)=\frac{1}{\sqrt{\dim(\cC_A^0)}}$.
	\end{lem}
	\begin{proof}
		Since $a_0(0)=1$ and $h_j>0$ for $j\ne0$, the first term of $Z_0$ is $S_{00}(q')^{-\frac{c}{24}}$, and we get $b_0=S_{00}$ and $r_0=-\frac{c}{24}<0$ by Lemma~\ref{p:first}. Since $S_{00}=\frac{\epsilon}{D}$ by Proposition~\ref{p:sign} and $b_0>0$, we have $\epsilon=1$ and $S_{00}=\frac{1}{D}$. For every $i$, the coefficient of $(q')^{-\frac{c}{24}}$ in $Z_i(\tau)=\sum_jS_{ij}Z_j(-\frac{1}{\tau})$ is $S_{i0}=\frac{d_i}{D}$, which is positive by Lemma~\ref{lem:positive}, and all other exponents are larger. So $r_i=-\frac{c}{24}$ and $b_i=\frac{d_i}{D}$. Finally, by Proposition~\ref{p:locfp} and Lemma~\ref{lem:positive}, we have $\dim(\cC_A^0)=\frac{\FP(\cC)}{\FP_\cC(A)^2}=\frac{D^2}{d(A)^2}$.
	\end{proof}

	The following lemma shows that for every $J$, the coefficient $n_0(z)$ of the vacuum character in Theorem~\ref{main:fusion} counts the local $A$-modules in $z$ weighted by their dimensions.

	\begin{lem}\label{lem:restrict}
		For every $z\in K(\cC_A)$, $n_0(z)=\sum_{L\in\Irr(\cC_A^0)}d_A(L)[z:L]$. In particular $n_0(1)=1$. These identities hold for every $J$. If $J=\{0\}$, then $n_j([Y])\ge0$ for every right $A$-module $Y$ and every $j$.
	\end{lem}
	\begin{proof}
		For simple $L$, by Proposition~\ref{p:adj} and rigidity, we have
		\[
		[\underline{Y\otimes_AL}:V]=\dim\Hom_A(A,Y\otimes_AL)=\dim\Hom_A(L^*,Y)=[Y:L^*].
		\]
		Summing against $d_A(L)=d_A(L^*)$, we get $n_0([Y])=\sum_Ld_A(L)[Y:L]$, and both sides are linear. Since $d_A(A)=1$, we have $n_0(1)=1$. If $J=\{0\}$, then $n_j([Y])$ is a sum of nonnegative terms by Lemma~\ref{lem:positive}.
	\end{proof}
	Now we show that $\tau_A\circ\rho$ is the coefficient $n_0$ of the vacuum character.
	\begin{thm}\label{t:trace}
		Let $V\ne\mathbb{C}\one$ be a strongly rational VOA such that every nonvacuum simple $V$-module has positive lowest weight, and let $V\subset A$ be a finite conformal extension of CFT type such that $A$ is condensable in $\Rep(V)$. Then $\tau_A(\rho(z))=n_0(z)$ for every $z\in K(\cC_A)$.
	\end{thm}
	\begin{proof}
		By Lemma~\ref{lem:leading}, we have $r(m)=-\frac{c}{24}$, and the only pair $(j,k)$ with $h_j+k=0$ is $(0,0)$. Hence $c_{r(m)}(z)=n_0(z)$, and $c_{r(m)}(1)=1$ by Lemma~\ref{lem:restrict}. So we get $\tau_A(\rho(z))=n_0(z)$ by Theorem~\ref{t:leading}.
	\end{proof}
	Now we consider the components recalled in Section~\ref{sec:pre}. By Lemma~\ref{lem:positive}, the hypothesis of Lemma~\ref{lem:index} holds, so $d_A(\bar g_\cM)\ge1$ for every component $\cM$.
	Since $\rho(e_1)=\id_A$, Theorem~\ref{p:canonical} shows that every simple $X$ in a component $\cM$ satisfies
	\begin{equation}\label{eq:componentaction}
	\rho([X])=\frac{d_A(X)}{d_A(\bar g_\cM)}\rho(\bar g_\cM).
	\end{equation}
	Thus the simple right $A$-modules in the same component act by multiples of the same operator. Let $z\mapsto z^*$ be the conjugate-linear extension of $[X]\mapsto[X^*]$. It is an anti-involution of $K(\cC_A)$ fixing $e_1$, and $\bar g_\cM^*=\bar g_{\cM^*}$, where $\cM^*$ is a component by Lemma~\ref{lem:components}. Since $e_1$ is central by Proposition~\ref{p:semisimple}, the kernel $(1-e_1)K(\cC_A)$ of $\rho$ is stable under this anti-involution. So $\rho(z)^*=\rho(z^*)$ defines an anti-involution of $\End_V(A)$. The products of the basis elements $\bar g_\cM$ of the ring $e_1K(\cC_A)$ were computed in \cite{DNRXb}. Now we identify $\tau_A\circ\rho$ with the coefficient of the unit of this ring.

	\begin{prop}\label{prop:unitcoef}
		For every $z\in K(\cC_A)$, $\tau_A(\rho(z))$ is the coefficient of the unit $e_1=\bar g_{\cC_A^0}$ in the expansion of $e_1z$ in the basis $\{\bar g_\cM\}$ of the ring $e_1K(\cC_A)$.
	\end{prop}
	\begin{proof}
		By Theorem~\ref{t:trace} and Lemma~\ref{lem:restrict}, we have $\tau_A(\rho(w))=\sum_Ld_A(L)[w:L]$ for $w\in K(\cC_A)$, and $[L\otimes_AY:A]=[Y:L^*]$ gives
		\begin{equation}\label{eq:taucoef}
		\tau_A(\rho(w))=\dim(\cC_A^0)[e_1w:A].
		\end{equation}
		Since $[\bar g_\cM:A]=\delta_{\cM,\cC_A^0}\dim(\cC_A^0)^{-1}$, the right side is the coefficient of $e_1$ in $e_1w$ for the basis $\{\bar g_\cM\}$ of Theorem~\ref{p:canonical}.
	\end{proof}
	The coefficient of the unit gives an inner product on the fusion operators. For $T,T'\in\End_V(A)$, we put $\langle T,T'\rangle:=\tau_A(T^*T')$.
	\begin{prop}\label{prop:orth}
		The form $\langle\cdot,\cdot\rangle$ is Hermitian and positive definite on $\End_V(A)$. The operators $\rho(\bar g_\cM)$ form a basis of $\End_V(A)$ with
		\begin{equation}\label{eq:orth}
		\tau_A\bigl(\rho(\bar g_{\cM^*})\rho(\bar g_{\cM'})\bigr)=\delta_{\cM,\cM'}d_A(\bar g_\cM),
		\end{equation}
		and there are $\sum_im_i^2$ components. The coefficient of $\rho(\bar g_\cM)$ in $T\in\End_V(A)$ is $\frac{\tau_A(\rho(\bar g_{\cM^*})T)}{d_A(\bar g_\cM)}$, and the coefficient of $\id_A=\rho(\bar g_{\cC_A^0})$ is $\tau_A(T)$.
	\end{prop}
	\begin{proof}
		For simple $X,X'$, we have $[X^*\otimes_AX':A]=\dim\Hom_A(X,X')=\delta_{X,X'}$. Let $v=e_1z$ and $v'=e_1z'$. Since $e_1$ is a central idempotent by Proposition~\ref{p:semisimple} and is fixed by the anti-involution, \eqref{eq:taucoef} gives
		\[
		\tau_A\bigl(\rho(z)^*\rho(z')\bigr)=\dim(\cC_A^0)[v^*v':A]=\dim(\cC_A^0)\sum_X\overline{[v:X]}\,[v':X].
		\]
		Thus this form is Hermitian. It is positive definite on $\End_V(A)$ since $\rho(z)=0$ if and only if $e_1z=0$ by Theorem~\ref{p:action}. Note that the elements $\bar g_\cM\in e_1K(\cC_A)$ have disjoint supports, so $\langle\rho(\bar g_\cM),\rho(\bar g_{\cM'})\rangle=\delta_{\cM,\cM'}\frac{\dim(\cM)}{\dim(\cC_A^0)}$, which is \eqref{eq:orth}. By Theorem~\ref{p:canonical}, these operators form a basis of $\End_V(A)$, and the dimension of $\End_V(A)$ is $\sum_im_i^2$. Finally, the coefficient formulas follow from \eqref{eq:orth}, since $\rho(\bar g_{\cC_A^0})=\rho(e_1)=\id_A$ and $d_A(e_1)=1$.
	\end{proof}
	By Proposition~\ref{prop:unitcoef}, \eqref{eq:orth} is equivalent to the formula in \cite{DNRXb} for the coefficient of the unit in $\bar g_{\cM^*}\bar g_{\cM'}$. This formula is stated there with Frobenius-Perron dimensions, which agree with $d_A$ by Lemma~\ref{lem:positive}. By Proposition~\ref{c:trace}, 
	$$\langle T,T\rangle=\lim\limits_{n\to\infty}\frac{\tr_{A_n}(T^*T)}{\dim A_n}.$$
	By Lemma~\ref{lem:positive}, we have $\FP(\cM)=\dim(\cM)$ for every component. Therefore, the components in Theorem~\ref{p:canonicalaut} are those with $d_A(\bar g_\cM)=1$, and the corresponding automorphism is $\rho(\bar g_\cM)$. Thus $\sigma\mapsto\cC_A(\sigma)$ is a bijection from $\Aut^{\mathrm{alg}}_\cC(A)$ onto the components $\cM$ with $d_A(\bar g_\cM)=1$, and its inverse is $\cM\mapsto\rho(\bar g_\cM)$. This description of $\Aut^{\mathrm{alg}}_\cC(A)$ by the components with $d_A(\bar g_\cM)=1$ is from \cite{DNRXb}, and so is the criterion in Lemma~\ref{lem:index} in terms of the locality of $X^*\otimes_AX$. 
	
	The following corollary shows that the orthogonality relation \eqref{eq:orth} characterizes these automorphisms among all normalized fusion operators.

	\begin{coro}\label{c:autcrit}
		Let $X$ be a simple right $A$-module in the component $\cM$. The operator $T=\frac{\rho([X])}{d_A(X)}$ satisfies $\langle T,T\rangle=\frac{1}{d_A(\bar g_\cM)}\le1$. Equality holds if and only if $X^*\otimes_AX$ is local, if and only if $\frac{\rho([X])}{d_A(X)}$ is an automorphism of the VOA $A$. In this case $\sigma=\rho(\bar g_\cM)$ lies in $\Aut^{\mathrm{alg}}_\cC(A)$, $\cM=\cC_A(\sigma)$, and the order of $\sigma$ is the least $N\ge1$ for which $X^{\otimes_AN}$ is local.
	\end{coro}
	\begin{proof}
		By \eqref{eq:componentaction}, we have $\frac{\rho([X])}{d_A(X)}=\frac{\rho(\bar g_\cM)}{d_A(\bar g_\cM)}$, and $\langle T,T\rangle=\frac{1}{d_A(\bar g_\cM)}$ by \eqref{eq:orth}. By Lemma~\ref{lem:index}, $d_A(\bar g_\cM)\ge1$, and the equality holds if and only if $X^*\otimes_AX$ is local. If $d_A(\bar g_\cM)=1$, then the bijection above gives $\sigma=\rho(\bar g_\cM)\in\Aut^{\mathrm{alg}}_\cC(A)$ with $\cM=\cC_A(\sigma)$, and $\frac{\rho([X])}{d_A(X)}=\sigma$. 
		
		Conversely, let $\sigma=\frac{\rho([X])}{d_A(X)}$ be an automorphism of the VOA $A$. Note that $\sigma$ is a $V$-module map fixing the vacuum vector, and $V$ appears in $A$ with multiplicity one. So $\sigma$ fixes $V$ pointwise, and it lies in $\Aut^{\mathrm{alg}}_\cC(A)$ by Proposition~\ref{p:autvoa}. Then $\sigma=\rho(\bar g_{\cM'})$ for the component $\cM'=\cC_A(\sigma)$, and $\frac{\rho(\bar g_\cM)}{d_A(\bar g_\cM)}=\rho(\bar g_{\cM'})$ implies $\cM=\cM'$ by Proposition~\ref{prop:orth}. 
		
		Finally, since $X\in\cC_A(\sigma)$, we have $X^{\otimes_AN}\in\cC_A(\sigma^N)$ by Theorem~\ref{p:twistgrading}. By Theorem~\ref{p:twistnonzero}, a simple module $Y\in\cC_A(\sigma')$ satisfies $\rho([Y])=d_A(Y)\sigma'$, so it lies in $\cC_A(\sigma')$ for only one $\sigma'$. Hence $X^{\otimes_AN}$ is local if and only if $\sigma^N=1$, and the proof is complete.
	\end{proof}
	Now we show that group orbifolds are characterized by the condition that $d_A(\bar g_\cM)=1$ for every component $\cM$. Recall that $d_i=\qdim_VM_i$ and $d(A)=\qdim_VA$ by Lemma~\ref{lem:positive}.
	\begin{proof}[Proof of Theorem~\ref{main:orbifold}]
		By Proposition~\ref{p:adj}, we have $m_i=[\alpha(M_i):A]\le d_A(\alpha(M_i))=d_i$. By Theorem~\ref{p:canonical}, there are $\dim\End_V(A)=\sum_im_i^2$ components, so Lemmas~\ref{lem:index} and~\ref{lem:gsum} give
		\[
		\sum_im_i^2\le\sum_\cM d_A(\bar g_\cM)=d(A)=\sum_im_id_i.
		\]
		The inequality is an equality if and only if $d_A(\bar g_\cM)=1$ for every $\cM$, and $\sum_im_i^2=\sum_im_id_i$ if and only if (ii) holds. Together with Lemma~\ref{lem:index}, we get the equivalence of (ii), (iii) and (iv).
		
		Now we assume (iv) and put $G=\Aut^{\mathrm{alg}}_\cC(A)$. Then $d_A(\bar g_\cM)=1$ for every component $\cM$, and hence $\cM$ is equal to some $\cC_A(g)$. So $\bigoplus_{g\in G}\cC_A(g)=\cC_A$, and $A^G=A^{\cC_A}=V$ by Theorems~\ref{p:twistgrading} and~\ref{p:galois}. Conversely, if $V=A^G$, then $G\subseteq\Aut^{\mathrm{alg}}_\cC(A)$, and we get $\bigoplus_{g\in G}\cC_A(g)=\cC_A$ by the same theorems. Since the categories $\cC_A(g)$ are components $\cM$ with $d_A(\bar g_\cM)=1$, (iv) holds by Lemma~\ref{lem:index}. Finally, the bijection before Corollary~\ref{c:autcrit} gives $G=\Aut^{\mathrm{alg}}_\cC(A)$ and $|G|=\sum_im_i^2=d(A)$.
		
		It remains to consider (v). By Proposition~\ref{p:autvoa}, the automorphisms of the VOA $A$ fixing $V$ are the elements of $\Aut^{\mathrm{alg}}_\cC(A)$, and they are linearly independent in $\End_V(A)$ by Theorem~\ref{p:autfinite}. Together with the inequality above and Lemma~\ref{lem:positive}, we get
		\[
		|\Aut^{\mathrm{alg}}_\cC(A)|\le\sum_im_i^2\le d(A)=\qdim_VA .
		\]
		If (v) holds, then both inequalities are equalities, so (iii) holds. Conversely, (i) gives $|\Aut^{\mathrm{alg}}_\cC(A)|=d(A)$, and hence (v) holds. This completes the proof.
	\end{proof}
	The proof also gives the following inequalities.
	\begin{coro}\label{c:orbineq}
		$|\Aut^{\mathrm{alg}}_\cC(A)|\le\dim\End_V(A)=\sum_im_i^2\le d(A)=\qdim_VA$, and $m_i\le d_i=\qdim_VM_i$ whenever $m_i>0$.
	\end{coro}
	\begin{proof}
		The first inequality comes from Theorem~\ref{p:autfinite}, and the others were shown in the proof of Theorem~\ref{main:orbifold}.
	\end{proof}
	Thus both inequalities in Corollary~\ref{c:orbineq} are equalities if and only if $V$ is a fixed-point subalgebra.

	\section{Fusion Actions on Lifts to the Drinfeld Center}\label{sec:lift}

	The fusion action of $K(\cC_A)$ on $A$ by double braiding was introduced in \cite{DNRXa}, and it was related there to the Drinfeld center $Z(\cC_A)$ through generalized Frobenius-Schur indicators. In \cite{DNRXb}, this action was applied to the automorphisms of $A$, the twisted $A$-modules and the components of $\cC_A$.
	
	In this section, we extend this action from $A$ to the right $A$-modules which lift to $Z(\cC_A)$, such as twisted $A$-modules. Then the modular inversion in Section~\ref{sec:trace} extends to the graded traces of these actions. In the resulting formulas, the dimensions $d_A(L)$, which form the vacuum row of the $S$-matrix of $A$ up to a factor, are replaced by the other rows of this matrix and by the fusion characters of $\cC$. 
	
	Throughout this section, $V\ne\mathbb{C}\one$ is a strongly rational vertex operator algebra, and $V\subset A$ is a finite conformal extension of CFT type such that $A$ is condensable in $\cC=\Rep(V)$. We use the letters $i,j,k,p$ to denote simple labels of $\cC$, where $0$ is the vacuum, and we use $P,L$ to denote simple local $A$-modules.

	The following definition introduces the traces of a fusion action on the multiplicity spaces $W_i(M)$ and the graded traces of a fusion action on $\underline M$.

	\begin{de}\label{d:fusiontrace}{\em
		Let $\rho$ be a fusion action on a right $A$-module $M$, as in Definition~\ref{d:fusionaction}. For $z\in K(\cC_A)$, postcomposition with $\rho(z)$ induces an operator $\rho(z)_i$ on $W_i(M)$, and we put
		\[
		\chi_i^\rho(z):=\tr_{W_i(M)}\rho(z)_i,\quad F_{\rho,z}(\tau):=\tr_{\underline M}\bigl(\rho(z)q^{L(0)-\frac{c}{24}}\bigr).
		\]}
	\end{de}
	Since $\rho(z)$ acts on the summand $W_i(M)\otimes M_i$ of $\underline M$ by $\rho(z)_i\otimes\id$, we have $F_{\rho,z}(\tau)=\sum_i\chi_i^\rho(z)Z_i(\tau)$. When $M=A$ and the fusion action is the one in Theorem~\ref{p:action}, this is the fusion trace $F_z$ in Section~\ref{sec:intro}.

	Now we construct a fusion action from a lift to $Z(\cC_A)$, and we use the functors $F$ and $I$ and the labels $(i,P)$ of the simple central objects in Theorem~\ref{pre:center}. For this construction, we need the multiplicity spaces and the endomorphism algebra defined by
	\[
	\mathcal W_{i,P}:=\Hom_{\cC_A}(\alpha(M_i)\otimes_AP,M),\quad
	\cT_M:=\End_{Z(\cC_A)}I(M).
	\]
	By adjunction, $\mathcal W_{i,P}$ is identified with $\Hom_{Z(\cC_A)}((i,P),I(M))$, and by Proposition~\ref{p:adj}, $\mathcal W_{i,A}$ is identified with $W_i(M)$. Then postcomposition on these spaces defines an algebra homomorphism $\pi_M\colon\cT_M\to\End_V(\underline M)$. Recall the isomorphism $\lambda\colon K(\cC_A)\to\End_{Z(\cC_A)}(J_0)$ in Section~\ref{sec:pre}, where $J_0=I(A)$. Let $(\widehat M,\phi)$ be a lift of $M$ to $Z(\cC_A)$, and let $\Phi_{\widehat M}\colon J_0\otimes_A\widehat M\to I(M)$ be the isomorphism in Proposition~\ref{pre:projection} followed by $I(\phi)$. For $z\in K(\cC_A)$, we put
	\[
	\lambda_{\widehat M}(z):=\Phi_{\widehat M}\bigl(\lambda(z)\otimes_A\id_{\widehat M}\bigr)\Phi_{\widehat M}^{-1},
	\quad \rho_{\widehat M}(z):=\pi_M\bigl(\lambda_{\widehat M}(z)\bigr).
	\]
	Let $\beta(P)$ be the lift of a local $A$-module $P$ given by the braiding. We write $\rho_P:=\rho_{\beta(P)}$. 
	
	Firstly, we determine the algebra $\cT_M$.

	\begin{prop}\label{p:central-blocks}
		For every $M\in\cC_A$, postcomposition induces an algebra isomorphism
		\[
		\cT_M\cong\prod_{(i,P):\,\mathcal W_{i,P}\ne0}\End_{\mathbb{C}}\mathcal W_{i,P}.
		\]
	\end{prop}
	\begin{proof}
		By Theorem~\ref{pre:center} and adjunction,
		\[
		\Hom_{Z(\cC_A)}((i,P),I(M))\cong\Hom_{\cC_A}(F(i,P),M)=\mathcal W_{i,P}.
		\] Since $Z(\cC_A)$ is semisimple by Proposition~\ref{p:centerD}, evaluation gives an isomorphism
		\[
		\bigoplus_{(i,P)}\mathcal W_{i,P}\otimes_{\mathbb{C}}(i,P)\xrightarrow{\ \sim\ }I(M).
		\]
		There are no nonzero morphisms between distinct simple central objects. Hence an endomorphism of $I(M)$ is the same as an endomorphism of each nonzero $\mathcal W_{i,P}$, and composition is componentwise.
	\end{proof}

	The following proposition shows that only the factors with $P=A$ act on $\underline M$.

	\begin{prop}\label{p:block}
		Under the isomorphism of Proposition~\ref{p:central-blocks}, $\pi_M$ is the projection
		\begin{equation}\label{eq:blocks}
		\prod_{(i,P):\,\mathcal W_{i,P}\ne0}\End_{\mathbb{C}}\mathcal W_{i,P}
		\longrightarrow
		\prod_{i:\,W_i(M)\ne0}\End_{\mathbb{C}}W_i(M)
		\end{equation}
		onto the factors with $P=A$. Its image is $\End_V(\underline M)$, and the nonzero $W_i(M)$ are pairwise inequivalent irreducible $\cT_M$-modules.
	\end{prop}
	\begin{proof}
		By Proposition~\ref{p:adj}, we have $W_i(M)\cong\mathcal W_{i,A}$, and only the factor of $(i,A)$ in the product of Proposition~\ref{p:central-blocks} acts on this space. Let $T_i\in\End_{\mathbb{C}}W_i(M)$ be a family of matrices. Then it extends by zero to the other factors, and its image acts on $\underline M$ by $\bigoplus_iT_i\otimes\id_{M_i}$. By Schur's lemma, every $V$-endomorphism of $\underline M$ is of this form. Thus
		\[
		\ker\pi_M=\prod_{\substack{P\ne A\\ \mathcal W_{i,P}\ne0}}\End_{\mathbb{C}}\mathcal W_{i,P},
		\quad \operatorname{im}\pi_M=\End_V(\underline M).
		\]
		Each matrix algebra acts irreducibly on its column space. Moreover, the idempotent of the factor of $(i,A)$ acts by the identity on $W_i(M)$ and by zero on $W_j(M)$ for $j\ne i$.
	\end{proof}

	The following theorem shows that the transported operators preserve the multiplication of $K(\cC_A)$, and it gives the fusion actions which we use in the rest of this section. For a local $A$-module $P$, we write $\rho_P=\rho_{\beta(P)}$, where $\beta(P)$ is the lift of $P$ in Theorem~\ref{pre:center}.

	\begin{thm}\label{thm:action}
		Let $V\ne\mathbb{C}\one$ be a strongly rational VOA, and let $V\subset A$ be a finite conformal extension of CFT type such that $A$ is condensable in $\Rep(V)$. Then each lift $(\widehat M,\phi)$ of a right $A$-module $M$ to $Z(\cC_A)$ gives a unital algebra homomorphism $\lambda_{\widehat M}\colon K(\cC_A)\to\cT_M$, and $\rho_{\widehat M}=\pi_M\circ\lambda_{\widehat M}$ is a fusion action on $M$. In particular, $\rho_P$ is a fusion action on every local $A$-module $P$, and $\rho_A$ is the fusion action $\rho$ of Theorem~\ref{p:action}.
	\end{thm}
	\begin{proof}
		By Proposition~\ref{pre:projection}, $\Phi_{\widehat M}$ is an isomorphism. Tensoring with $\id_{\widehat M}$ and conjugating by $\Phi_{\widehat M}$ preserve identities and composition. Since $\lambda$ is a unital algebra homomorphism by Theorem~\ref{pre:unitact}, we have $\lambda_{\widehat M}([A])=\id_{I(M)}$ and $\lambda_{\widehat M}(zz')=\lambda_{\widehat M}(z)\lambda_{\widehat M}(z')$ for $z,z'\in K(\cC_A)$. Composing with \eqref{eq:blocks}, we get $\rho_{\widehat M}$ is a fusion action.
		
		A local $A$-module $P$ has the lift $\beta(P)$ in Theorem~\ref{pre:center}, and for $P=A$, this lift is the unit of $Z(\cC_A)$. In this case, the transport gives $\lambda$ itself, and by Proposition~\ref{pre:unitfusion}, its action on $W_i\cong\Hom_{Z(\cC_A)}(\alpha^+(M_i),J_0)$ is $\rho(z)_i$.
	\end{proof}

	If $\phi$ is replaced by $a\phi$ with $a\in\Aut_{\cC_A}(M)$, then $\lambda_{\widehat M}$ is conjugated by $I(a)$, and by the naturality of the adjunction, $\rho_{\widehat M}$ is conjugated by $\underline a$. For simple $M$, this change is a scalar, so each fusion operator depends only on the isomorphism class of the lift.

	Now we compute the characters of $\rho_{\widehat M}$ and the modular inversion of its graded traces. Their coefficients are given by the $S$-matrix of $A$, so we first relate it to the $S$-matrix of $V$. Since $d(A)\ne0$, it follows from Theorem~\ref{p:finiteindex} that $A$ is strongly rational. By Theorem~\ref{p:localvoa}, the simple $A$-modules are the simple local $A$-modules. So the $S$-matrix $S^A$ of the characters of $A$ is indexed by $\Irr(\cC_A^0)$, and by Theorem~\ref{p:zhuins}, we have 
	$$Z_P(v,-\frac{1}{\tau})=\tau^{\mathrm{wt}[v]}\sum_QS^A_{P,Q}Z_Q(v,\tau)$$
	for homogeneous $v\in A$. We write $0$ for the index of $A$. Moreover, by Theorem~\ref{p:localvoa}, $\Rep(A)$ is identified with $\cC_A^0$ as braided tensor categories, and both twists are given by $e^{2\pi\mathrm iL(0)}$ by Theorem~\ref{p:ribbon}. Since the twist of a braided fusion category determines its pivotal structure \cite{EGNO}, the two spherical structures are the same.

	\begin{lem}\label{l:S00}
		We have $S^A_{00}=S_{00}d(A)$. In particular, $\epsilon_A=\epsilon$, $S^A_{P,L}=\epsilon s^A_{P^*,L}$, $(S^A_{00})^2=\frac{1}{\dim(\cC_A^0)}$ and $S^A_{0P}=S^A_{00}d_A(P)$ for $P,L\in\Irr(\cC_A^0)$.
	\end{lem}
	\begin{proof}
		Let $v\in V$ be homogeneous. Applying Theorem~\ref{p:zhuins} for $V$, we get $Z_A(v,-\frac{1}{\tau})=\sum_i[A:M_i]Z_i(v,-\frac{1}{\tau})=\tau^{\mathrm{wt}[v]}\sum_{i,j}[A:M_i]S_{ij}Z_j(v,\tau)$. On the other hand, applying Theorem~\ref{p:zhuins} for $A$, we get 
		$$Z_A(v,-\frac{1}{\tau})=\tau^{\mathrm{wt}[v]}\sum_PS^A_{0P}\sum_j[\underline P:M_j]Z_j(v,\tau).$$
		By Theorem~\ref{p:zhuins}, the functions $(v,\tau)\mapsto Z_j(v,\tau)$ are linearly independent. Note that $[\underline P:M_0]=\dim\Hom_{\cC_A}(A,P)$, so the vacuum $M_0$ occurs in $\underline P$ only for $P=A$. Comparing the coefficients of $Z_0$, we get 
		$$S^A_{00}=\sum_i[A:M_i]S_{i0}=S_{00}\sum_i[A:M_i]d_i=S_{00}d(A),$$
		where $S_{i0}=S_{00}d_i$ by Proposition~\ref{p:sign}. By Propositions~\ref{p:square} and~\ref{p:sphdim}, we have $d(A)=\frac{\dim(\cC)}{\dim(\cC_A)}>0$. Since $S_{00}=\frac{\epsilon}{D}$ and $S^A_{00}=\frac{\epsilon_A}{D_A}$ with $D,D_A>0$, we get $\epsilon_A=\epsilon$. The other assertions follow from $S^A_{P,L}=\epsilon s^A_{P^*,L}$, $s^A_{A,P}=\frac{d_A(P)}{D_A}$ and $D_A^2=\dim(\cC_A^0)$.
	\end{proof}

	Let $\widehat M$ be a lift of $M$ to $Z(\cC_A)$, and let $z\in K(\cC_A)$. We write $F_{\widehat M,z}:=F_{\rho_{\widehat M},z}$. For $P\in\Irr(\cC_A^0)$, we define the linear functional $n_j^P\colon K(\cC_A)\to\mathbb{C}$ on simple classes by
	\begin{equation}\label{eq:n}
	n_j^P([Y]):=\sum_{L\in\Irr(\cC_A^0)}\frac{S^A_{P,L}}{S^A_{00}}\,[\underline{Y\otimes_AL}:M_j].
	\end{equation}
	Since $S^A_{0L}=S^A_{00}d_A(L)$ by Lemma~\ref{l:S00}, we have $n_j^A=n_j$. For the lift $\beta(P)$, we write $F_{P,z}:=F_{\beta(P),z}$ and $\chi_{i,P}:=\chi_i^{\rho_P}$, where we put $\chi_{i,P}:=0$ if $W_i(P)=0$. Then $F_{A,z}=F_z$. In order to compute $\rho_{\widehat M}$ on $W_i(M)$, we move the lift across the adjunction, and we put $Q_i=\alpha^+(M_i)$. Then the characters are expressed through the action on the tensor unit in Theorem~\ref{pre:unitact}.

	\begin{lem}\label{l:transport}
		Let $\widehat M$ be a lift of $M$ to $Z(\cC_A)$. Then $W_i(M)$ is isomorphic, as a representation of $K(\cC_A)$, to the representation of Theorem~\ref{pre:unitact} on
		\[
		\Hom_{\cC_A}\bigl(F(Q_i\otimes_A\widehat M^*),A\bigr).
		\]
		For simple local $P$, the nonzero $W_i(P)$ are pairwise inequivalent irreducible representations of $K(\cC_A)$.
	\end{lem}
	\begin{proof}
		By Proposition~\ref{p:adj} and the central adjunction, we have 
		$$W_i(M)\cong\Hom_{Z(\cC_A)}(Q_i,I(M)).$$
		Composing with $\Phi_{\widehat M}^{-1}$ and then using rigidity and adjunction, we get
		\[
		\Hom_{Z(\cC_A)}(Q_i,J_0\otimes_A\widehat M)
		\cong\Hom_{Z(\cC_A)}(Q_i\otimes_A\widehat M^*,J_0)
		\cong\Hom_{\cC_A}\bigl(F(Q_i\otimes_A\widehat M^*),A\bigr).
		\]
		Moving $\widehat M^*$ across the Hom sign carries postcomposition with $\lambda(z)\otimes_A\id$ to postcomposition with $\lambda(z)$, and under the adjunction, the latter is the action in Theorem~\ref{pre:unitact}. This proves the first assertion. If $\widehat M=\beta(P)$, then the central object $Q_i\otimes_A\widehat M^*$ has label $(i,P^*)$. These are distinct simple objects for distinct $i$, so the second assertion follows from Theorem~\ref{pre:unitact}.
	\end{proof}

	By Lemma~\ref{l:transport}, the characters are generalized Frobenius-Schur indicators, and we evaluate them by changing the slope. Recall from \eqref{eq:E} that $\nu^Q_{(0,-1)}(Y)$ is the trace of the operator of $[Y]$ on $\Hom_{\cC_A}(FQ,A)$.

	\begin{lem}\label{l:indicator}
		Let $Q=(i,P^*)$ with $P\in\Irr(\cC_A^0)$. For every $Y\in\cC_A$,
		\[
		\nu^{Q}_{(0,-1)}(Y)
		=\sum_{j,L}S_{i^*,j}\,S^A_{P^*,L}\dim\Hom_{\cC_A}(\alpha(M_j)\otimes_AL,Y).
		\]
	\end{lem}
	\begin{proof}
		Note that $j_0\mathsf s^{-1}j_0=\mathsf s$ and $(1,0)\mathsf s=(0,-1)$. So by Theorem~\ref{pre:cov}, we have $\nu^Q_{(0,-1)}(Y)=\nu^{\mathsf s^{-1}[Q]}_{(1,0)}(Y)$. By Proposition~\ref{pre:centrals} and Proposition~\ref{p:s} for $s$ and $s^A$, we see that $\mathsf s^2$ sends $[(i,P)]$ to $[(i^*,P^*)]$, and hence $\mathsf s^{-1}[Q]=\mathsf s[Q^*]$. Since $Q^*$ has label $(i^*,P)$, we get from Proposition~\ref{pre:centrals}, Proposition~\ref{p:sign} and Lemma~\ref{l:S00} that
		\[
		\mathsf s^{-1}[Q]=\sum_{j,L}s_{ij}\,s^A_{P,L}[(j,L)]=\sum_{j,L}S_{i^*,j}\,S^A_{P^*,L}[(j,L)].
		\]
		By Proposition~\ref{pre:initial}, the indicator of $(j,L)$ at the slope $(1,0)$ is $\dim\Hom_{\cC_A}(\alpha(M_j)\otimes_AL,Y)$. So the formula follows by linearity.
	\end{proof}

	For a local $A$-module, we get the following inversion formula from the indicators. Note that it reduces to Theorem~\ref{main:fusion} for $P=A$.

	\begin{thm}\label{thm:local}
		Let $V\ne\mathbb{C}\one$ be a strongly rational VOA, let $V\subset A$ be a finite conformal extension of CFT type such that $A$ is condensable in $\Rep(V)$, and let $P$ be a simple local $A$-module. Then for every $z\in K(\cC_A)$,
		\begin{align}
		\chi_{i,P}(z)&=S_{00}d(A)\sum_jS_{i^*,j}\,n_j^P(z),\label{eq:local-block}\\
		F_{P,z}(\tau)&=S_{00}d(A)\sum_jn_j^P(z)Z_j\Bigl(-\frac{1}{\tau}\Bigr).\label{eq:local-function}
		\end{align}
	\end{thm}
	\begin{proof}
		By Lemma~\ref{l:transport}, we have $\chi_{i,P}([Y])=\nu^{(i,P^*)}_{(0,-1)}(Y)$. By rigidity and Proposition~\ref{p:adj}, we have
		\[
		\Hom_{\cC_A}(\alpha(M_j)\otimes_AL,Y)
		\cong\Hom_{\cC_A}(\alpha(M_j),Y\otimes_AL^*)
		\cong\Hom_\cC(M_j,\underline{Y\otimes_AL^*}).
		\]
		Replacing $L$ by $L^*$ in Lemma~\ref{l:indicator} and using $S^A_{P^*,L^*}=S^A_{P,L}$, we get $\chi_{i,P}([Y])=S^A_{00}\sum_jS_{i^*,j}n_j^P([Y])$. Then \eqref{eq:local-block} follows from Lemma~\ref{l:S00} and linearity. Since $\underline P=\bigoplus_iW_i(P)\otimes M_i$, we get from \eqref{eq:charS} that
		\begin{align*}
		F_{P,z}(\tau)&=\sum_i\chi_{i,P}(z)Z_i(\tau)\\
		&=S_{00}d(A)\sum_jn_j^P(z)\sum_iS_{i^*,j}Z_i(\tau)\\
		&=S_{00}d(A)\sum_jn_j^P(z)Z_j\Bigl(-\frac{1}{\tau}\Bigr),
		\end{align*}
		which is \eqref{eq:local-function}.
	\end{proof}

	For $P=A$, \eqref{eq:local-block} and \eqref{eq:local-function} are the second identity of Lemma~\ref{l:fourier} and \eqref{eq:maininv}, respectively. Let $P$ be an irreducible $A$-module, regarded as a simple local module. Then by Lemma~\ref{l:transport}, $\rho_P$ is the action of $K(\cC_A)$ on the spaces $W_i(P)=\Hom_V(M_i,P)$ obtained from the central objects $\alpha^+(M_i)\otimes_A\beta(P^*)$ by the construction in Theorem~\ref{pre:unitact}, and \eqref{eq:local-function} is the modular inversion of its trace functions on $P$. For an arbitrary $P$, the coefficients involve the whole row of $S^A$ indexed by $P$, and these data are needed when the underlying right $A$-module of a lift lies in a nonidentity twisted sector. The following lemma reduces a general lift to a local one.

	\begin{lem}\label{l:branchlift}
		For a lift $\widehat M$ of $M$ to $Z(\cC_A)$ with label $(p,P)$, there is an isomorphism of representations of $K(\cC_A)$
		\[
		W_i(M)\cong\bigoplus_kW_k(P)^{\oplus N_{i,p^*}^{k}}.
		\]
	\end{lem}
	\begin{proof}
		In the category $\cC\boxtimes(\cC_A^0)^{\mathrm{rev}}$ in Theorem~\ref{pre:center}, the central object in Lemma~\ref{l:transport} decomposes as
		\[
		(i,A)\otimes_A(p^*,P^*)\cong(M_i\otimes M_{p^*},P^*)\cong\bigoplus_k(k,P^*)^{\oplus N_{i,p^*}^{k}}.
		\]
		Applying $\Hom_{\cC_A}(F(-),A)$ to each summand, we get the space $W_k(P)$ by Lemma~\ref{l:transport}, and these identifications intertwine postcomposition with $\lambda(z)$.
	\end{proof}

	For a simple right $A$-module $M$ with a lift to $Z(\cC_A)$ of label $(p,P)$, we denote by $\rho_{(p,P)}$ the fusion action of this lift, and write $\chi_i^{(p,P)}$ and $F_{(p,P),z}$ for its characters and graded traces. The following theorem is the main result of this section.

	\begin{thm}\label{thm:lift}
		Let $V\ne\mathbb{C}\one$ be a strongly rational VOA, let $V\subset A$ be a finite conformal extension of CFT type such that $A$ is condensable in $\Rep(V)$, and let $M$ be a simple right $A$-module with a lift to $Z(\cC_A)$ of label $(p,P)$. Then for every $z\in K(\cC_A)$,
		\begin{equation}\label{eq:liftchar}
		\chi_i^{(p,P)}(z)=S_{00}d(A)\sum_jS_{i^*,j}\frac{S_{pj}}{S_{0j}}\,n_j^P(z),
		\end{equation}
		and
		\begin{equation}\label{eq:lift}
		F_{(p,P),z}(\tau)=S_{00}d(A)\sum_j\frac{S_{pj}}{S_{0j}}\,n_j^P(z)Z_j\Bigl(-\frac{1}{\tau}\Bigr).
		\end{equation}
		In particular, this holds when $M$ lies in a nonidentity twisted sector.
	\end{thm}
	\begin{proof}
		By Proposition~\ref{p:s} for $S$, the map $[M_k]\mapsto\frac{S_{k^*,j}}{S_{0j}}$ is a character of the fusion ring of $\cC$. So we have $\sum_kN_{i,p^*}^kS_{k^*,j}=\frac{S_{i^*,j}S_{pj}}{S_{0j}}$. Then by Lemma~\ref{l:branchlift} and \eqref{eq:local-block}, we get
		\begin{align*}
		\chi_i^{(p,P)}(z)&=\sum_kN_{i,p^*}^k\chi_{k,P}(z)\\
		&=S_{00}d(A)\sum_jn_j^P(z)\sum_kN_{i,p^*}^kS_{k^*,j}\\
		&=S_{00}d(A)\sum_jS_{i^*,j}\frac{S_{pj}}{S_{0j}}\,n_j^P(z).
		\end{align*}
		Summing against $Z_i(\tau)$ and using \eqref{eq:charS} as in the proof of Theorem~\ref{thm:local}, we get \eqref{eq:lift}.
	\end{proof}

	The transformed trace depends on both labels of the lift. However, when the vacuum alone has lowest weight, the following corollary shows that its limit depends only on the local label. Recall that $[z:Y]$ is the coefficient of $[Y]$ in $z$.

	\begin{coro}\label{c:lift-limit}
		Suppose that the vacuum alone has lowest conformal weight. For every simple $M\in\cC_A$ with a lift to $Z(\cC_A)$ of label $(p,P)$ and every $z\in K(\cC_A)$,
		\[
		\lim\limits_{y\to0^{+}}\frac{F_{(p,P),z}(\mathrm iy)}{Z_{\underline M}(\mathrm iy)}
		=\sum_{L\in\Irr(\cC_A^0)}\frac{S^A_{P,L}}{S^A_{0P}}\,[z:L^*].
		\]
	\end{coro}
	\begin{proof}
		Since the action is unital, the denominator is $F_{(p,P),[A]}$. In \eqref{eq:lift}, only $j=0$ contributes to the coefficient of $(q')^{-\frac{c}{24}}$, and its factor is $S_{00}d(A)\frac{S_{p0}}{S_{00}}=S_{00}d(A)d_p\ne0$. All the other exponents are larger. Since $\alpha(M_0)=A$, we have
		\[
		[\underline{Y\otimes_AL}:M_0]=\dim\Hom_{\cC_A}(A,Y\otimes_AL)=\dim\Hom_{\cC_A}(L^*,Y).
		\]
		Hence $n_0^P(z)=\sum_L\frac{S^A_{P,L}}{S^A_{00}}[z:L^*]$, and we have $n_0^P([A])=\frac{S^A_{P0}}{S^A_{00}}=d_A(P)\ne0$ by Lemma~\ref{l:S00}. As in the proof of Theorem~\ref{t:leading}, the quotient tends to the quotient of the two coefficients of $(q')^{-\frac{c}{24}}$, and this is also true when the coefficient of the numerator vanishes. This quotient is the asserted value.
	\end{proof}

	Since a vector of $V$ commutes with the fusion action, the inversion also holds for trace functions with an inserted vector of $V$. Recall the functions $Z_j(u,\tau)$ in Theorem~\ref{p:zhuins}. For $M$ and $(p,P)$ as above, $z\in K(\cC_A)$ and homogeneous $u\in V$, we put
	$$F_{(p,P),z}(u,\tau):=\tr_{\underline M}\bigl(\rho_{(p,P)}(z)o(u)q^{L(0)-\frac{c}{24}}\bigr).$$

	\begin{coro}\label{c:insertions}
		Let $M$ be a simple right $A$-module with a lift to $Z(\cC_A)$ of label $(p,P)$, let $z\in K(\cC_A)$, and let $u\in V$ be homogeneous of weight $\mathrm{wt}[u]$ for $L[0]$. Then we have
		\begin{align*}
		F_{(p,P),z}(u,\tau)
		&=\tau^{-\mathrm{wt}[u]}S_{00}d(A)\sum_j\frac{S_{pj}}{S_{0j}}\,n_j^P(z)Z_{j^*}\Bigl(u,-\frac{1}{\tau}\Bigr)\\
		&=\Bigl(-\frac{1}{\tau}\Bigr)^{\mathrm{wt}[u]}S_{00}d(A)\sum_j\frac{S_{pj}}{S_{0j}}\,n_j^P(z)Z_j\Bigl(u,-\frac{1}{\tau}\Bigr).
		\end{align*}
	\end{coro}
	\begin{proof}
		For simplicity, we write $w=\mathrm{wt}[u]$. Since $u\in V$, the operator $o(u)$ acts on $W_i(M)\otimes M_i$ by $\id\otimes o(u)$. Hence 
		$$F_{(p,P),z}(u,\tau)=\sum_i\chi_i^{(p,P)}(z)Z_i(u,\tau).$$
		By Theorem~\ref{p:zhuins} with $\gamma=\mathsf s$, we have 
		$$Z_i(u,-\frac{1}{\tau})=\tau^w\sum_kS_{ik}Z_k(u,\tau).$$
		Since $(S^{-1})_{ij}=S_{i^*,j}$, we get 
		$$Z_i(u,\tau)=\tau^{-w}\sum_jS_{i^*,j}Z_j(u,-\frac{1}{\tau}).$$
		Inserting \eqref{eq:liftchar} and using $\sum_iS_{i^*,k}S_{i^*,j}=\delta_{k,j^*}$ from Proposition~\ref{p:s} for $S$, we get
		\begin{align*}
		F_{(p,P),z}(u,\tau)&=\tau^{-w}S_{00}d(A)\sum_{k,j}\frac{S_{pk}}{S_{0k}}n_k^P(z)\Bigl(\sum_iS_{i^*,k}S_{i^*,j}\Bigr)Z_j\Bigl(u,-\frac{1}{\tau}\Bigr)\\
		&=\tau^{-w}S_{00}d(A)\sum_j\frac{S_{p,j^*}}{S_{0,j^*}}n_{j^*}^P(z)Z_j\Bigl(u,-\frac{1}{\tau}\Bigr).
		\end{align*}
		Replacing $j$ by $j^*$, we get the first formula. Since $\rho_V(-I)=S^2$, Theorem~\ref{p:zhuins} with $\gamma=-I$ gives $Z_j(u,\tau)=(-1)^wZ_{j^*}(u,\tau)$. This turns the first formula into the second one.
	\end{proof}

	For $u=\one$, Corollary~\ref{c:insertions} is Theorem~\ref{thm:lift}, and for $(p,P)=(0,A)$, it is the form of Theorem~\ref{main:fusion} with insertions. The two formulas differ by the replacement of $j$ by $j^*$, so they depend on the identification $S_{ij}=\epsilon s_{i^*,j}$ in Proposition~\ref{p:sign}, where $s_{ij}$ is defined by the double braiding of $X_i$ and $X_j$, so that $S_{ij}$ is given by the double braiding of $X_i^*$ and $X_j$. For example, let $V_L$ be a lattice VOA, and let $u=h(-1)\one$ with $h\in\mathbb{C}\otimes_{\mathbb{Z}} L$. Then the operator $o(u)=h(0)$ acts on the summand of weight $\beta$ by $\langle h,\beta\rangle$. So $Z_{-\lambda+L}(u,\tau)=-Z_{\lambda+L}(u,\tau)$, which is consistent with the second formula. In this case, the first formula can also be verified directly by Poisson summation. If $V=A^G$ for a finite group $G$, then Corollary~\ref{c:insertions} gives the trace functions in Theorem~\ref{p:dlm} with insertions from $A^G$. In this case, the coefficients are given by the modular data of $\cC$ and $\cC_A^0$, and the inserted fusion operators can be noninvertible.

	\section{Graded Fusion Actions and the Twisted Verlinde Formula}\label{sec:verlinde}

	In this section, we show that on an untwisted module of an orbifold, the fusion action in Section~\ref{sec:lift} is compatible with the grading of $\cC_A$ by the group. This relates the fusion action to the projective representations of the stabilizers in orbifold theory. Then we apply a Plancherel formula for the coefficient of the unit to products of three classes, and combining it with the modular inversion in Section~\ref{sec:lift}, we get the twisted Verlinde formula. The count of irreducible twisted $A$-modules in Corollary~\ref{c:sectors} was obtained in \cite{DLM2,DRX}, and the corresponding count for $G$-crossed braided extensions was obtained in \cite{BBCW,Bi20}. It was proved in \cite{DM} that the crossed fusion ring of a $G$-crossed braided fusion category decomposes into twisted group algebras, and the $S$-matrix of $A^G$ was expressed through twisted $S$-matrices in \cite{DRX20}. In Example~\ref{e:icos}, we consider the icosahedral orbifold of $L_{\mathfrak{sl}_2}(1,0)$.

	Throughout this section, $A$ is a strongly rational vertex operator algebra of central charge $c$, $G$ is a finite group of automorphisms of $A$, $V=A^G$, which is strongly rational by Theorem~\ref{p:orbrat}, and $\cC=\Rep(V)$. Note that we do not assume that the vacuum alone has lowest weight. We use Propositions~\ref{p:orbsetup}-\ref{p:grational} and the conventions and notation in Section~\ref{ss:orb}.

	\begin{lem}\label{l:endodecomp}
		For every $M\in\cC_A$, inside $\End_\cC(\underline M)$ we have
		\[
		\End_V(\underline M)=\bigoplus_{k\in G}\Hom_{\cC_A}(M\circ k,M).
		\]
		In particular, for $P\in\Irr(\cC_A^0)$, $\End_V(P)=\bigoplus_{k\in G_P}\mathbb{C}\varphi_P(k)\cong\mathbb{C}^{\gamma_P}[G_P]$.
	\end{lem}
	\begin{proof}
		Let $A\otimes A$ be the $A$-bimodule whose left action is given by multiplication on the first factor and whose right action is given by multiplication on the second factor. For $k\in G$, let $A^{(k)}$ be $A$ with the left action given by multiplication and the right action $\mu_A(\id\otimes k)$. Then the maps $\mu_A(\id\otimes k)$ form a bimodule map $A\otimes A\to\bigoplus_{k\in G}A^{(k)}$. Under the equivalence $\cE\simeq\Rep(G)$ in Proposition~\ref{p:orbsetup}, this map becomes the isomorphism
		\[
		\mathrm{Fun}(G\times G)\to\bigoplus_k\mathrm{Fun}(G),\quad F\mapsto(x\mapsto F(x,xk))_k,
		\]
		up to replacing $k$ by $k^{-1}$. So it is an isomorphism. Tensoring over $A$ with $M$ on the left, we get an isomorphism of right $A$-modules
		\[
		\Psi=(\mu_{M\circ k})_{k\in G}\colon\alpha(\underline M)=\underline M\otimes A\xrightarrow{\ \sim\ }\bigoplus_{k\in G}M\circ k .
		\]
		By Proposition~\ref{p:adj}, we have 
		$$\End_\cC(\underline M)\cong\Hom_{\cC_A}(\alpha(\underline M),M)\cong\bigoplus_k\Hom_{\cC_A}(M\circ k,M),$$
		and the composite sends $(S_k)_k$ to 
		$$\sum_kS_k\circ\mu_{M\circ k}\circ(\id\otimes u_A)=\sum_kS_k,$$
		where $u_A$ is the unit of $A$. This proves the decomposition. Now let $P$ be simple. Then $\Hom_{\cC_A}(P\circ k,P)$ is $\mathbb{C}\varphi_P(k^{-1})$ if $k\in G_P$, and it is zero otherwise. Since $k\mapsto k^{-1}$ is a bijection of $G_P$, we get $\End_V(P)=\bigoplus_{k\in G_P}\mathbb{C}\varphi_P(k)$. Finally, \eqref{eq:cocycle} identifies the algebra with the twisted group algebra.
	\end{proof}

	Note that for untwisted $A$-modules, Lemma~\ref{l:endodecomp} is equivalent to the decomposition of $P$ in Theorem~\ref{pre:stab}, and the multiplier of this decomposition is $\gamma_P$.

	Now we describe the action $\rho_P$ in Theorem~\ref{thm:action} on an untwisted $A$-module explicitly. Fix $P\in\Irr(\cC_A^0)$. The lift of $P^*$ given by the braiding is $\beta(P^*)=(0,P^*)$, and 
	$$F(\alpha^+(X)\otimes_A\beta(P^*))=\alpha(X)\otimes_AP^*$$
	for $X\in\cC$. We define
	\begin{equation}\label{eq:theta}
	\begin{gathered}
	\Theta_X\colon\Hom_\cC(X,\underline P)\to\Hom_{\cC_A}(\alpha(X)\otimes_AP^*,A),\\
	\Theta_X(T):=\widetilde{\mathrm{ev}}_P\circ\bigl(\mu_P(T\otimes\id_A)\otimes_A\id_{P^*}\bigr).
	\end{gathered}
	\end{equation}
	By Proposition~\ref{p:adj} and rigidity, $\Theta_X$ is an isomorphism which is natural in $X$, and we have
	\begin{equation}\label{eq:thetanat}
	\Theta_X(T)=\Theta_P(\id_P)\circ F\bigl(\alpha^+(T)\otimes_A\id_{\beta(P^*)}\bigr),
	\end{equation}
	where $\Theta_P=\Theta_{\underline P}$. Recall the operators $E_Q(z)$ in \eqref{eq:E}, which are extended linearly in $z\in K(\cC_A)$. Note that all tensor products of right $A$-modules below are over $A$.

	\begin{prop}\label{p:untwaction}
		The action $\rho_P$ of Theorem~\ref{thm:action} is the unique algebra homomorphism $K(\cC_A)\to\End_V(P)$ such that
		\begin{equation}\label{eq:rhodef}
		\Theta_X(\rho_P(z)\circ T)=E_{\alpha^+(X)\otimes_A\beta(P^*)}(z)\bigl(\Theta_X(T)\bigr)
		\end{equation}
		for all $X\in\cC$, $T\in\Hom_\cC(X,\underline P)$ and $z\in K(\cC_A)$. Moreover, for every $i$ with $W_i(P)\ne0$, $\Theta_{M_i}$ is an isomorphism of representations of $K(\cC_A)$ from $W_i(P)$ onto the irreducible representation of central label $(i,P^*)$.
	\end{prop}
	\begin{proof}
		We put 
		$$\rho'_P(z):=\Theta_P^{-1}\bigl(E(z)\Theta_P(\id_P)\bigr).$$
		Then by \eqref{eq:thetanat} and the naturality of $E$ after \eqref{eq:E}, we get \eqref{eq:rhodef} for $\rho'_P$ and all $X$ and $T$. Since $E$ is an algebra action by Theorem~\ref{pre:unitact} and $\Theta$ is injective, $\rho'_P$ is a unital algebra homomorphism, and it is the unique map satisfying \eqref{eq:rhodef}. Unwinding the adjunction isomorphisms in the proof of Lemma~\ref{l:transport} for the lift $\beta(P)$, we get $\Theta$. So $\rho'_P$ is the action $\rho_P$ in Theorem~\ref{thm:action}. The last assertion is \eqref{eq:rhodef} with $X=M_i$.
	\end{proof}

	The following proposition shows that these actions together recover the fusion algebra.

	\begin{prop}\label{p:untwiso}
		The map $\bigoplus_P\rho_P\colon K(\cC_A)\to\bigoplus_{P\in\Irr(\cC_A^0)}\End_V(P)$ is an algebra isomorphism.
	\end{prop}
	\begin{proof}
		The labels $(i,P^*)$ are distinct for distinct pairs, and $\Hom_{\cC_A}(F(i,P^*),A)\cong W_i(P)$. Hence, by Proposition~\ref{p:untwaction}, the $W_i(P)$ for all $i$ and $P$ are pairwise inequivalent irreducible representations of $K(\cC_A)$, and by Theorem~\ref{pre:unitact}, every irreducible representation of $K(\cC_A)$ is isomorphic to one of them. Since $K(\cC_A)$ is semisimple by Proposition~\ref{p:semisimple}, the assertion follows from Wedderburn's theorem and $\End_V(P)=\bigoplus_i\End_{\mathbb{C}}W_i(P)$.
	\end{proof}

	The following lemma shows that objects which lift to $Z(\cC_A)$ act on each $W_i(P)$ by scalars, and these scalars are given by the $S$-matrices of $V$ and $A$. For $P,L\in\Irr(\cC_A^0)$, we put $\omega_P(L)=\frac{S^A_{P,L^*}}{S^A_{0P}}$.

	\begin{lem}\label{l:hopf}
		Let $Y\in\cC_A$ have a lift $\widehat Y$ to $Z(\cC_A)$, and let $Q\in Z(\cC_A)$ be simple. Then $E_Q([Y])$ is the scalar $\frac{1}{d(Q)}\tr(c_{\widehat Y,Q}c_{Q,\widehat Y})$, where the trace is taken in $Z(\cC_A)$. Consequently:
		\begin{enumerate}[
			label=\textup{(\roman*)},
			leftmargin=*,
			itemsep=0pt,
			topsep=0pt,
			parsep=0pt
			]
			\item for $L\in\Irr(\cC_A^0)$, $\rho_P([L])=\omega_P(L)\id_P$;
			\item if $\widehat Y$ has label $(p,P')$, then $\rho_P([Y])$ acts on $W_i(P)$ by $\frac{S_{i^*,p}}{S_{0i}}\cdot\frac{S^A_{P,P'^*}}{S^A_{0P}}$.
		\end{enumerate}
	\end{lem}
	\begin{proof}
		Since the half-braiding of $\widehat Y$ is natural and trivial on $A$, we have $\id_Y\otimes_Af=(f\otimes_A\id_Y)\circ c_{\widehat Y,FQ}$ for $f\colon FQ\to A$. Since $\sigma_{Q,Y}=c_{Q,\widehat Y}$ is the braiding of $Z(\cC_A)$, \eqref{eq:E} becomes
		$$E_Q([Y])(f)=f\circ\operatorname{ptr}_{\widehat Y}(c_{\widehat Y,Q}c_{Q,\widehat Y}).$$
		The partial trace of an endomorphism of $Q\otimes_A\widehat Y$ in $Z(\cC_A)$ is an endomorphism of the simple object $Q$, and hence it is the scalar $\frac{1}{d(Q)}\tr(c_{\widehat Y,Q}c_{Q,\widehat Y})$. Now let $Q=(i,P^*)$, and let $\widehat Y$ have label $(p,P')$. By Theorem~\ref{pre:center}, this trace is the product of the traces of the double braidings of $X_i$ and $X_p$ in $\cC$ and of $P^*$ and $P'$ in $(\cC_A^0)^{\mathrm{rev}}$. By the definition of $s$ and the description of the normalized modular matrix of $(\cC_A^0)^{\mathrm{rev}}$ in Section~\ref{ss:drinfeld}, these two traces are $Ds_{ip}$ and $D_As^A_{P,P'}$, respectively. Moreover, $d(Q)=d_id_A(P)$. Since $d_i=Ds_{0i}$ and $d_A(P)=D_As^A_{A,P}$, the scalar is $\frac{s_{ip}}{s_{0i}}\cdot\frac{s^A_{P,P'}}{s^A_{A,P}}$, and Proposition~\ref{p:sign}, Lemma~\ref{l:S00} and Proposition~\ref{p:s} for $S^A$ turn it into $\frac{S_{i^*,p}}{S_{0i}}\cdot\frac{S^A_{P,P'^*}}{S^A_{0P}}$. Then (ii) follows from Proposition~\ref{p:untwaction}. For (i), we take the lift $\beta(L)=(0,L)$. Since $S_{i^*,0}=S_{0i}$, the scalar on $W_i(P)$ is $\frac{S^A_{P,L^*}}{S^A_{0P}}$, which does not depend on $i$.
	\end{proof}

	Now we show that a twisted $A$-module of sector $h$ twists the free right $A$-modules by $h$ when it is moved across them. For $N\in\cC$ and $a\in\Hom_\cC(N,A)$, we put $f_a:=\mu_A(a\otimes\id_A)\in\Hom_{\cC_A}(\alpha(N),A)$. By Proposition~\ref{p:adj}, every element of $\Hom_{\cC_A}(\alpha(N),A)$ is of this form.

	\begin{lem}\label{l:twistfree}
		Let $Y\in\cC_A(h)$. Then, as morphisms $\alpha(N)\otimes_AY\to Y$,
		\[
		(\id_Y\otimes_Af_a)\circ\sigma_{\alpha^+(N),Y}=f_{h\circ a}\otimes_A\id_Y .
		\]
	\end{lem}
	\begin{proof}
		Under the identifications in Sections~\ref{ss:modcat} and~\ref{ss:drinfeld}, the left side is $\mu_Y(\id_Y\otimes a)c_{N,Y}$, and the right side is $\mu^l_Y((h\circ a)\otimes\id_Y)$. By the naturality of the braiding and \eqref{eq:twist}, we have
		\begin{align*}
		\mu_Y(\id_Y\otimes a)c_{N,Y}&=\mu_Yc_{A,Y}(a\otimes\id_Y)\\
		&=\mu_Y(\id_Y\otimes h)c_{Y,A}^{-1}(a\otimes\id_Y)\\
		&=\mu_Yc_{Y,A}^{-1}\bigl((h\circ a)\otimes\id_Y\bigr),
		\end{align*}
		which is the right side.
	\end{proof}

	Since the half-braiding of a tensor product is composed of the half-braidings of its factors, Lemma~\ref{l:twistfree} gives the following product rule for the operators $E_Q([Y])$ in \eqref{eq:E}.

	\begin{lem}\label{l:leibniz}
		Let $Q\in Z(\cC_A)$, $f\in\Hom_{\cC_A}(FQ,A)$, $N\in\cC$, $a\in\Hom_\cC(N,A)$ and $Y\in\cC_A(h)$. Then
		\begin{equation}\label{eq:leibniz}
		E_{Q\otimes_A\alpha^+(N)}([Y])\bigl(f\otimes_Af_a\bigr)=E_Q([Y])(f)\otimes_Af_{h\circ a}.
		\end{equation}
		In particular $E_{\alpha^+(N)}([Y])(f_a)=d_A(Y)f_{h\circ a}$, and $\rho([Y])=d_A(Y)h$.
	\end{lem}
	\begin{proof}
		The half-braiding of $Q\otimes_A\alpha^+(N)$ with $Y$ is $(\sigma_{Q,Y}\otimes_A\id)(\id\otimes_A\sigma_{\alpha^+(N),Y})$. Hence, by the interchange law and Lemma~\ref{l:twistfree}, we have
		\[
		(\id_Y\otimes_Af\otimes_Af_a)\circ\sigma_{Q\otimes_A\alpha^+(N),Y}
		=\bigl((\id_Y\otimes_Af)\sigma_{Q,Y}\bigr)\circ\bigl(\id_{FQ}\otimes_Af_{h\circ a}\otimes_A\id_Y\bigr).
		\]
		Inserting this into \eqref{eq:E}, we get the right side of \eqref{eq:leibniz}. For $Q=\one$ and $f=\id_A$, we have $E_\one([Y])(\id_A)=\widetilde{\mathrm{ev}}_Y\mathrm{coev}_Y=d_A(Y)$. For $P=A$, the map $\Theta_N$ in \eqref{eq:theta} is $a\mapsto f_a$. So \eqref{eq:rhodef} gives $\rho([Y])\circ a=d_A(Y)h\circ a$ for all $a$.
	\end{proof}

	The last assertion is Theorem~\ref{p:twistnonzero} for the automorphism $h$. The product of the algebra $I(A)$ in $Z(\cC_A)$ is $f\otimes f'\mapsto f\otimes_Af'$ on morphisms into $A$. The following lemma matches this product with the action of $A$ on $P$. For $X,N\in\cC$, let
	\[
	\begin{aligned}
	\Gamma_{X,N}\colon\alpha^+(X\otimes N)\otimes_A\beta(P^*)
	&\cong\alpha^+(X)\otimes_A\alpha^+(N)\otimes_A\beta(P^*)\\
	&\longrightarrow\alpha^+(X)\otimes_A\beta(P^*)\otimes_A\alpha^+(N)
	\end{aligned}
	\]
	be the monoidal structure of $\alpha^+$ followed by $\id\otimes_Ac^{Z(\cC_A)}_{\alpha^+(N),\beta(P^*)}$.

	\begin{lem}\label{l:dictionary}
		Let $X,N\in\cC$, $T\in\Hom_\cC(X,\underline P)$ and $a\in\Hom_\cC(N,A)$. Then
		\begin{equation}\label{eq:dictionary}
		\Theta_{X\otimes N}\bigl(\mu_P\circ(T\otimes a)\bigr)=\bigl(\Theta_X(T)\otimes_Af_a\bigr)\circ F(\Gamma_{X,N}).
		\end{equation}
	\end{lem}
	\begin{proof}
		We identify both sides with morphisms $X\otimes N\otimes P^*\to A$. Since the braiding of $Z(\cC_A)$ is the half-braiding of $\alpha^+(N)$, we have $F(\Gamma_{X,N})=\id_X\otimes c_{N,P^*}$. We write $e=\widetilde{\mathrm{ev}}_P\circ\pi\colon P\otimes P^*\to A$, where $\pi$ is the projection onto $P\otimes_AP^*$. By the naturality of the braiding, the right side of \eqref{eq:dictionary} is
		\[
		\begin{aligned}
		&\mu_A\circ\bigl(e(T\otimes\id_{P^*})\otimes a\bigr)\circ(\id_X\otimes c_{N,P^*})\\
		&\qquad=\mu_A(e\otimes\id_A)(\id_P\otimes c_{A,P^*})\circ(T\otimes a\otimes\id_{P^*}),
		\end{aligned}
		\]
		and the left side is $e(\mu_P\otimes\id_{P^*})\circ(T\otimes a\otimes\id_{P^*})$. So it suffices to show that
		\[
		\mu_A(e\otimes\id_A)(\id_P\otimes c_{A,P^*})=e(\mu_P\otimes\id_{P^*})\quad\text{on }P\otimes A\otimes P^*.
		\]
		Note that $e$ factors through $P\otimes_AP^*$, so $e(\mu_P\otimes\id)=e(\id_P\otimes\mu_{P^*}c^{-1}_{P^*,A})$. Since $P^*$ is local, we have $\mu_{P^*}c^{-1}_{P^*,A}=\mu_{P^*}c_{A,P^*}$. Moreover, $\widetilde{\mathrm{ev}}_P$ is a morphism of right $A$-modules, and hence $e(\id_P\otimes\mu_{P^*})=\mu_A(e\otimes\id_A)$. These identities give the claim.
	\end{proof}

	The following theorem is the first main result of this section.

	\begin{thm}\label{t:graded}
		Let $G$ be a finite group of automorphisms of a strongly rational VOA $A$, let $V=A^G$ and $h\in G$, and let $P\in\Irr(\cC_A^0)$ and $Y\in\cC_A(h)$. Then
		\[
		\rho_P([Y])\circ\mu_P=\mu_P\circ\bigl(\rho_P([Y])\otimes h\bigr).
		\]
		Hence $\rho_P([Y])\in\Hom_{\cC_A}(P\circ h^{-1},P)$. In particular $\rho_P([Y])=0$ if $h\notin G_P$, and for $h\in G_P$ there is a unique $\psi_P(Y)\in\mathbb{C}$ with $\rho_P([Y])=\psi_P(Y)\varphi_P(h)$.
	\end{thm}
	\begin{proof}
		Firstly, we apply \eqref{eq:rhodef} with $X=\underline P\otimes A$ and $T=\mu_P$. Then we apply Lemma~\ref{l:dictionary} with $T=\id_P$ and $a=\id_A$, the naturality of $E$, Lemma~\ref{l:leibniz} with $Q=\alpha^+(\underline P)\otimes_A\beta(P^*)$ and \eqref{eq:rhodef} with $X=\underline P$. Finally, we apply Lemma~\ref{l:dictionary} with $T=\rho_P([Y])$ and $a=h$. Then we get
		\begin{align*}
		\Theta_{\underline P\otimes A}\bigl(\rho_P([Y])\mu_P\bigr)
		&=E([Y])\Bigl(\bigl(\Theta_P(\id_P)\otimes_Af_{\id_A}\bigr)\circ F(\Gamma_{\underline P,A})\Bigr)\\
		&=\Bigl(E([Y])\bigl(\Theta_P(\id_P)\bigr)\otimes_Af_h\Bigr)\circ F(\Gamma_{\underline P,A})\\
		&=\bigl(\Theta_P(\rho_P([Y]))\otimes_Af_h\bigr)\circ F(\Gamma_{\underline P,A})\\
		&=\Theta_{\underline P\otimes A}\bigl(\mu_P(\rho_P([Y])\otimes h)\bigr).
		\end{align*}
		Since $\Theta_{\underline P\otimes A}$ is injective, the identity follows. This identity means that $\rho_P([Y])\mu_P(\id\otimes h^{-1})=\mu_P(\rho_P([Y])\otimes\id)$, so $\rho_P([Y])$ is a morphism $P\circ h^{-1}\to P$. Then the remaining assertions follow from \eqref{eq:phi}.
	\end{proof}

	For $h\notin G_P$, we put $\psi_P(Y):=0$. By Lemmas~\ref{l:hopf} and~\ref{l:leibniz}, we have
	\begin{equation}\label{eq:psilocal}
	\psi_P(L)=\omega_P(L)=\frac{S^A_{P,L^*}}{S^A_{0P}}\quad\text{for }L\in\Irr(\cC_A^0),\qquad
	\psi_A(Y)=d_A(Y)\quad\text{for }\varphi_A(h)=h.
	\end{equation}
	In particular, $\gamma_A=1$ since $G$ acts on $A$ by a genuine representation. The $G$-crossed braided extensions of a nondegenerate braided fusion category were classified in \cite{ENO10}. The following theorem shows that the grading determines the fusion algebra of the extension $\cC_A$ of $\cC_A^0$ through the multipliers $\gamma_P$.

	\begin{thm}\label{t:structure}
		Let $G$ be a finite group of automorphisms of a strongly rational VOA $A$, and let $V=A^G$. Grade $K(\cC_A)=\bigoplus_{g\in G}K(\cC_A)_g$ by $K(\cC_A)_g=\operatorname{span}\{[Y]:Y\in\Irr(\cC_A(g))\}$, and grade $\End_V(P)$ by placing $\varphi_P(k)$ in degree $k$. Then the isomorphism $\bigoplus_P\rho_P$ of Proposition~\ref{p:untwiso} is $G$-graded. Hence
		\[
		K(\cC_A)\cong\bigoplus_{P\in\Irr(\cC_A^0)}\mathbb{C}^{\gamma_P}[G_P],\quad [Y]\longmapsto\bigl(\psi_P(Y)\varphi_P(h)\bigr)_P\quad\text{for }Y\in\Irr(\cC_A(h)).
		\]
	\end{thm}
	\begin{proof}
		By Theorem~\ref{t:graded}, we have $\rho_P(K(\cC_A)_h)\subseteq\mathbb{C}\varphi_P(h)$, which is the part of degree $h$ of $\End_V(P)$ by Lemma~\ref{l:endodecomp}. Hence $\bigoplus_P\rho_P$ preserves degrees. By Lemma~\ref{l:endodecomp} again, its target is $\bigoplus_P\mathbb{C}^{\gamma_P}[G_P]$.
	\end{proof}

	Comparing the homogeneous parts, we can count the simple objects of each sector. For $G$-crossed braided extensions of modular categories, this count was proved in \cite{Bi20}.

	\begin{coro}\label{c:sectors}
		For each $h\in G$, the map $Y\mapsto(\psi_P(Y))_{P\in\Irr(\cC_A^0)^h}$ induces a linear isomorphism $K(\cC_A)_h\cong\mathbb{C}^{\Irr(\cC_A^0)^h}$. In particular $|\Irr(\cC_A(h))|=|\Irr(\cC_A^0)^h|$ for every $h\in G$, and $|\Irr(\cC_A)|=\sum_P|G_P|=|G|\cdot|\Irr(\cC_A^0)/G|$.
	\end{coro}
	\begin{proof}
		Note that the part of degree $h$ of $\bigoplus_P\mathbb{C}^{\gamma_P}[G_P]$ is $\bigoplus_{P\in\Irr(\cC_A^0)^h}\mathbb{C}\varphi_P(h)$. So the first assertion follows from Theorem~\ref{t:structure}. Counting dimensions, we get $|\Irr(\cC_A(h))|=|\Irr(\cC_A^0)^h|$. The last equality follows from $\dim K(\cC_A)=\sum_P\dim\End_V(P)$ and Burnside's lemma.
	\end{proof}

	Now we show that the actions for intermediate orbifolds are compatible. Let $H\le G$ and $B=A^H$. By Theorem~\ref{p:orbrat}, $B$ is strongly rational. Then $B$ is a condensable algebra in $\cC$, $\cC_B^0\simeq\Rep(B)$, and $A$ is a condensable algebra in $\Rep(B)$. By Theorems~\ref{p:galois} and~\ref{p:twistgrading}, the category of right $A$-modules in $\cC_B^0$ is
	\[
	\cC_A^{(H)}=(\cC_B^0)_A=\bigoplus_{k\in H}\cC_A(k)\subseteq\cC_A,
	\]
	which is a full tensor subcategory with the same duality, spherical structure and local $A$-modules. Let $K(\cC_A^{(H)})\subseteq K(\cC_A)$ be its fusion algebra, and let $\rho^B_P\colon K(\cC_A^{(H)})\to\End_B(P)$ be the action in Proposition~\ref{p:untwaction} for the extension $B\subseteq A$.

	\begin{lem}\label{l:compatible}
		For $P\in\Irr(\cC_A^0)$ and $z\in K(\cC_A^{(H)})$, we have $\rho_P(z)=\rho^B_P(z)$.
	\end{lem}
	\begin{proof}
		Let $X'\in\cC_B^0$ and $T'\in\Hom_B(X',\underline P)$. The canonical projection $\pi\colon\alpha(\underline{X'})=\underline{X'}\otimes A\to X'\otimes_BA=\alpha_B(X')$ is a morphism of right $A$-modules. Since $T'$ is $B$-linear and $A$ is commutative, $\mu_P(T'\otimes\id_A)$ factors through $\pi$. So the maps \eqref{eq:theta} for the two extensions satisfy 
		$$\Theta_{\underline{X'}}(T')=\Theta^B_{X'}(T')\circ(\pi\otimes_A\id_{P^*}).$$
		Let $Y\in\cC_A^{(H)}$. Then the half-braidings of $\alpha^+(\underline{X'})\otimes_A\beta(P^*)$ and of $\alpha_B^+(X')\otimes_A\beta_B(P^*)$ with $Y$ are both induced by the braiding of $\cC$, and $\pi\otimes_A\id_{P^*}$ intertwines them. Since \eqref{eq:E} involves only these half-braidings and the duality of $Y$, which is the same in $\cC_A^{(H)}$ and $\cC_A$, we have
		\begin{align*}
		\Theta_{\underline{X'}}\bigl(\rho_P([Y])T'\bigr)
		&=E([Y])\bigl(\Theta^B_{X'}(T')\bigr)\circ(\pi\otimes_A\id)\\
		&=\Theta^B_{X'}\bigl(\rho^B_P([Y])T'\bigr)\circ(\pi\otimes_A\id)\\
		&=\Theta_{\underline{X'}}\bigl(\rho^B_P([Y])T'\bigr).
		\end{align*}
		Note that the $B$-module $\underline P$ lies in $\cC_B^0$ because $P\in\cC_A^{(H)}$. Taking $X'$ to be this $B$-module and $T'=\id$, we get the assertion.
	\end{proof}

	For $T\in\End_V(P)$, we denote its categorical trace in $\cC$ by $\tr_\cC T=\sum_id_i\tr_{W_i(P)}T$, and we denote by $\kappa_P(T)$ the coefficient of $\id_P$ when $T$ is expanded in the basis $\{\varphi_P(k)\}_{k\in G_P}$ in Lemma~\ref{l:endodecomp}.

	\begin{prop}\label{p:twtrace}
		For $P\in\Irr(\cC_A^0)$ and $z\in K(\cC_A)$,
		\begin{equation}\label{eq:twtrace}
		\tr_\cC\rho_P(z)=d(A)\sum_{L\in\Irr(\cC_A^0)}\frac{S^A_{P,L}}{S^A_{00}}[z:L^*].
		\end{equation}
		Consequently $\tr_\cC\varphi_P(k)=0$ for $k\in G_P\setminus\{1\}$, and $\kappa_P=\frac{\tr_\cC(\cdot)}{d_\cC(\underline P)}$ with $d_\cC(\underline P)=d(A)d_A(P)$. If moreover the vacuum alone has lowest conformal weight, then for every $T\in\End_V(P)$,
		\[
		\kappa_P(T)=\lim\limits_{y\to0^{+}}\frac{\tr_PTq^{L(0)}}{\tr_Pq^{L(0)}}\Big|_{\tau=\mathrm iy}.
		\]
	\end{prop}
	\begin{proof}
		Note that $\tr_{W_i(P)}\rho_P(z)=S_{00}d(A)\sum_jS_{i^*,j}n^P_j(z)$ by Proposition~\ref{p:untwaction} and Theorem~\ref{thm:local}. Since $d_i=\frac{S_{0i}}{S_{00}}$ and $d_{i^*}=d_i$, Proposition~\ref{p:s} for $S$ gives $\sum_id_iS_{i^*,j}=\frac{\delta_{j,0}}{S_{00}}$. So we get $\tr_\cC\rho_P(z)=d(A)n_0^P(z)$. Moreover, 
		$$[\underline{Y\otimes_AL}:M_0]=\dim\Hom_{\cC_A}(A,Y\otimes_AL)=[Y:L^*],$$
		and this gives \eqref{eq:twtrace}. If $Y\in\Irr(\cC_A(k))$ with $k\ne1$, then $Y$ is not local, so $\tr_\cC(\psi_P(Y)\varphi_P(k))=0$. Moreover, by Corollary~\ref{c:sectors}, some $\psi_P(Y)$ is nonzero when $k\in G_P$. By Proposition~\ref{p:sdim}, we have $\tr_\cC\id_P=d_\cC(\underline P)=d(A)d_A(P)$. The limit formula is Corollary~\ref{c:lift-limit} for the lift $\beta(P)$. Indeed, its value $\sum_L\frac{S^A_{P,L}}{S^A_{0P}}[z:L^*]$ is equal to $\frac{\tr_\cC\rho_P(z)}{d_\cC(\underline P)}$ by \eqref{eq:twtrace}, and every $T\in\End_V(P)$ is of the form $\rho_P(z)$ by Proposition~\ref{p:untwiso}.
	\end{proof}

	Thus an operator $\varphi_P(k)$ with $k\ne1$ has vanishing categorical trace. Moreover, when the vacuum alone has lowest weight, its graded trace is negligible compared with the character of $P$ in the high-temperature limit. For $P=A$, these statements follow from Lemma~\ref{l:twotraces} and Theorem~\ref{t:trace}. The traces of all untwisted $A$-modules determine the coefficient of the unit, and the following theorem gives the Plancherel formula in Proposition~\ref{p:plancherelgen} for $K(\cC_A)$ explicitly.

	\begin{thm}\label{t:plancherel}
		Let $G$ be a finite group of automorphisms of a strongly rational VOA $A$, and let $V=A^G$. Then for every $z\in K(\cC_A)$,
		\begin{equation}\label{eq:plancherel}
		[z:A]=\sum_{P\in\Irr(\cC_A^0)}\frac{d_A(P)^2}{\dim(\cC_A^0)}\kappa_P\bigl(\rho_P(z)\bigr)
		=\frac{1}{d(A)\dim(\cC_A^0)}\sum_{P\in\Irr(\cC_A^0)}d_A(P)\tr_\cC\rho_P(z).
		\end{equation}
	\end{thm}
	\begin{proof}
		Since both sides are linear, we may assume that $z=[Y]$ with $Y\in\Irr(\cC_A(h))$. If $h\ne1$, then both sides vanish by Theorem~\ref{t:graded}. If $h=1$, then $Y=L$ is local, and by \eqref{eq:psilocal}, we have $\kappa_P(\rho_P([L]))=\frac{S^A_{P,L^*}}{S^A_{0P}}$. Since $\frac{d_A(P)^2}{\dim(\cC_A^0)}=(S^A_{0P})^2$ by Lemma~\ref{l:S00}, the right side is $\sum_PS^A_{0P}S^A_{P,L^*}=\delta_{L,A}$ by Proposition~\ref{p:s} for $S^A$. The second expression follows from Proposition~\ref{p:twtrace}.
	\end{proof}

	For $P=A$, the summand of \eqref{eq:plancherel} is $\frac{1}{\dim(\cC_A^0)}\kappa_A(\rho(z))$. When the vacuum alone has lowest conformal weight, $\kappa_A$ is the functional $\tau_A$ in Section~\ref{sec:relative} by Propositions~\ref{c:trace} and~\ref{p:twtrace}. So in this case, \eqref{eq:plancherel} refines Proposition~\ref{prop:unitcoef}. Combining \eqref{eq:plancherel} with $\kappa_P=\frac{\tr_\cC}{d_\cC(\underline P)}$, we get
	\[
	[z:A]=\sum_{i,P}\frac{d_i\,d_A(P)}{\dim(\cC_A)}\tr_{W_i(P)}\rho_P(z).
	\]
	Hence, by Proposition~\ref{p:plancherelgen}, the formal codegree of the irreducible representation $W_i(P)$ of $K(\cC_A)$ is $\frac{\dim(\cC_A)}{d_id_A(P)}$. This extends Proposition~\ref{p:codeg} from $A$ to all $P$. For the Verlinde formula, we need to normalize the operators $\varphi_P(k)$.

	\begin{lem}\label{l:unitary}
		The algebra $K(\cC_A)$ is a finite-dimensional $C^*$-algebra with $[Y]^*=[Y^*]$. There are inner products on the $W_i(P)$ for which every $\rho_P$ is a $*$-representation, and then each $\varphi_P(k)$ can be normalized to be unitary. With this normalization, $|\gamma_P(k,l)|=1$ and
		\begin{equation}\label{eq:psistar}
		\psi_P(Y^*)=\overline{\psi_P(Y)}\,\gamma_P(h^{-1},h)^{-1}\quad\text{for }h\in G_P\text{ and }Y\in\Irr(\cC_A(h)).
		\end{equation}
		Every normalization in which each $\varphi_P(k)$ has finite order, in particular a genuine representation of a cyclic stabilizer, is unitary in this sense.
	\end{lem}
	\begin{proof}
		For $z=\sum_Yc_Y[Y]$, the trace $z\mapsto[z^*z:A]=\sum_Y|c_Y|^2$ is faithful and positive. So $K(\cC_A)$ is a $C^*$-algebra, and its finite-dimensional representations are unitarizable. We fix such inner products. Since $\rho_P([Y])^\dagger=\rho_P([Y^*])$ and $Y^*\in\cC_A(h^{-1})$, we get $\varphi_P(h)^\dagger\in\mathbb{C}\varphi_P(h^{-1})=\mathbb{C}\varphi_P(h)^{-1}$. So $\varphi_P(h)^\dagger\varphi_P(h)$ is a positive scalar, and it can be normalized to one. Then $\gamma_P(k,l)$ is a quotient of unitary operators, and 
		$$\psi_P(Y^*)\varphi_P(h^{-1})=\overline{\psi_P(Y)}\varphi_P(h)^{-1}=\overline{\psi_P(Y)}\gamma_P(h^{-1},h)^{-1}\varphi_P(h^{-1}).$$
		Finally, if $\varphi^n=\id$ for some $n\ge1$ and $\varphi^\dagger\varphi=c>0$, then $\varphi^\dagger=c\varphi^{-1}$, and $\id=(\varphi^n)^\dagger(\varphi^n)=c^n$ forces $c=1$.
	\end{proof}

	From now on, the $\varphi_P(k)$ are normalized as in Lemma~\ref{l:unitary}. Then the Plancherel formula \eqref{eq:plancherel} gives the following orthogonality relations for the coefficients $\psi_P$.

	\begin{coro}\label{c:orthogonality}
		Let $h\in G$. For $X,X'\in\Irr(\cC_A(h))$ and $P,P'\in\Irr(\cC_A^0)^h$,
		\begin{gather*}
		\sum_{P\in\Irr(\cC_A^0)^h}\frac{d_A(P)^2}{\dim(\cC_A^0)}\psi_P(X)\overline{\psi_P(X')}=\delta_{X,X'},\\
		\sum_{X\in\Irr(\cC_A(h))}\frac{d_A(P)d_A(P')}{\dim(\cC_A^0)}\psi_P(X)\overline{\psi_{P'}(X)}=\delta_{P,P'} .
		\end{gather*}
	\end{coro}
	\begin{proof}
		We apply \eqref{eq:plancherel} to $z=[X'^*][X]$, whose coefficient of the unit is $\delta_{X,X'}$. Then $\rho_P(z)=\psi_P(X'^*)\psi_P(X)\gamma_P(h^{-1},h)\id_P$, and \eqref{eq:psistar} gives the first relation. This relation means that the matrix 
		$$\left(\frac{d_A(P)\psi_P(X)}{\sqrt{\dim(\cC_A^0)}}\right)_{X,P}$$
		has orthonormal rows. By Corollary~\ref{c:sectors}, this matrix is square. Hence its columns are orthonormal, which is the second relation.
	\end{proof}

	Now we prove Theorems~\ref{main:verlinde} and~\ref{main:smatrix}. Recall that the operators $\varphi_P(k)$ are normalized to be unitary by Lemma~\ref{l:unitary}. Recall also the $S$-matrix $S^A$ of the characters of $A$ in Section~\ref{sec:lift}, that is, 
	$$Z_P(v,-\frac{1}{\tau})=\tau^{\mathrm{wt}[v]}\sum_QS^A_{P,Q}Z_Q(v,\tau)$$
	for $P\in\Irr(\cC_A^0)$ and homogeneous $v\in A$.

	As in Section~\ref{sec:intro}, we put
	\begin{equation}\label{eq:S}
	S_{X,P}:=S^A_{00}d_A(P)\psi_P(X)\quad\text{for }X\in\Irr(\cC_A(h))\text{ and }P\in\Irr(\cC_A^0)^h,
	\end{equation}
	so that $S_{A,P}=S^A_{0P}$ and, by \eqref{eq:psilocal}, $S_{L,P}=S^A_{P,L^*}$ for local $L$. We denote the block of sector $h$ by $S^{(h)}:=(S_{X,P})_{X\in\Irr(\cC_A(h)),\,P\in\Irr(\cC_A^0)^h}$.

	\begin{lem}\label{l:Sunitary}
		For every $h\in G$, the block $S^{(h)}$ is a unitary square matrix.
	\end{lem}
	\begin{proof}
		By Corollary~\ref{c:sectors}, $S^{(h)}$ is square. By Lemma~\ref{l:S00}, we have $S_{X,P}=\frac{d_A(P)\psi_P(X)}{\sqrt{\dim(\cC_A^0)}}$ up to the sign of $S^A_{00}$. Hence the second relation in Corollary~\ref{c:orthogonality} means that $S^{(h)}$ has orthonormal columns.
	\end{proof}

	The following theorem shows that the fusion rules among twisted $A$-modules are given by the coefficients $\psi_P$ and the multipliers $\gamma_P$.

	\begin{thm}\label{t:verlinde}
		Let $G$ be a finite group of automorphisms of a strongly rational VOA $A$, let $V=A^G$, and normalize the operators $\varphi_P$ to be unitary. Let $X\in\Irr(\cC_A(g))$, $Y\in\Irr(\cC_A(h))$ and $Z\in\Irr(\cC_A(k))$. Then $N_{XY}^Z=0$ unless $k=gh$, and for $k=gh$,
		\begin{align}
		N_{XY}^{Z}&=\sum_{P\in\Irr(\cC_A^0)^g\cap\Irr(\cC_A^0)^h}\frac{d_A(P)^2}{\dim(\cC_A^0)}\gamma_P(g,h)\psi_P(X)\psi_P(Y)\overline{\psi_P(Z)}\label{eq:verlinde-psi}\\
		&=\sum_{P\in\Irr(\cC_A^0)^g\cap\Irr(\cC_A^0)^h}\gamma_P(g,h)\frac{S_{X,P}\,S_{Y,P}\,\overline{S_{Z,P}}}{S_{A,P}} .\label{eq:verlinde-S}
		\end{align}
		The right sides do not change if $\varphi_P(k)$ is replaced by $\lambda_P(k)\varphi_P(k)$ with $|\lambda_P(k)|=1$.
	\end{thm}
	\begin{proof}
		Note that $N_{XY}^Z=[Z^*\otimes_AX\otimes_AY:A]$, and by the grading, it vanishes unless $k=gh$. By Theorem~\ref{t:graded}, $\rho_P([Z^*][X][Y])=0$ unless $g,h\in G_P$, and otherwise we have
		\begin{align*}
		\rho_P([Z^*][X][Y])&=\psi_P(Z^*)\psi_P(X)\psi_P(Y)\varphi_P(k^{-1})\varphi_P(g)\varphi_P(h)\\
		&=\psi_P(Z^*)\psi_P(X)\psi_P(Y)\gamma_P(g,h)\gamma_P(k^{-1},k)\id_P .
		\end{align*}
		By \eqref{eq:psistar}, we have $\psi_P(Z^*)\gamma_P(k^{-1},k)=\overline{\psi_P(Z)}$, and Theorem~\ref{t:plancherel} gives \eqref{eq:verlinde-psi}. Since $(S^A_{00})^2=\frac{1}{\dim(\cC_A^0)}$ by Lemma~\ref{l:S00}, and $S^A_{00}$ and $d_A(P)$ are real, the summands of \eqref{eq:verlinde-S} are equal to those of \eqref{eq:verlinde-psi}. Under the rescaling, $\psi_P(X)$ becomes $\lambda_P(g)^{-1}\psi_P(X)$, and similarly for $Y$ and $Z$, while $\gamma_P(g,h)$ is multiplied by $\frac{\lambda_P(g)\lambda_P(h)}{\lambda_P(gh)}$. Since $|\lambda_P(gh)|=1$, the product does not change.
	\end{proof}

	For $P\in\Irr(\cC_A^0)$ and $g_1,\dots,g_n\in G_P$ with $g_1\cdots g_n=1$, we define $\gamma_P(g_1,\dots,g_n)\in\mathbb{C}$ by $\varphi_P(g_1)\cdots\varphi_P(g_n)=\gamma_P(g_1,\dots,g_n)\id_P$. Applying the same argument to $z=[X_1]\cdots[X_n]$, we get the following genus-zero formula for $n$ points.

	\begin{coro}\label{c:npoint}
		Let $X_j\in\Irr(\cC_A(g_j))$ for $j=1,\dots,n$, with $g_1\cdots g_n=1$. Then
		\[
		\dim\Hom_{\cC_A}(A,X_1\otimes_A\cdots\otimes_AX_n)=\sum_{P\in\bigcap_j\Irr(\cC_A^0)^{g_j}}\gamma_P(g_1,\dots,g_n)\frac{S_{X_1,P}\cdots S_{X_n,P}}{S_{A,P}^{\,n-2}} .
		\]
	\end{coro}

	If a stabilizer $G_P$ is cyclic, we choose a generator $k_P$ of $G_P$, normalize $\varphi_P(k_P)$ so that $\varphi_P(k_P)^{|G_P|}=\id_P$, and put $\varphi_P(k_P^m)=\varphi_P(k_P)^m$ for $m\in\mathbb{Z}$. The following corollary shows that the multipliers can be removed when the stabilizers are cyclic.

	\begin{coro}\label{c:cyclic}
		Suppose that every stabilizer $G_P$ is cyclic, for instance that $G$ is cyclic, and that the operators $\varphi_P$ are chosen as above. Then $\gamma_P=1$, and
		\[
		N_{XY}^{Z}=\sum_{P\in\Irr(\cC_A^0)^g\cap\Irr(\cC_A^0)^h}\frac{S_{X,P}\,S_{Y,P}\,\overline{S_{Z,P}}}{S_{A,P}} .
		\]
	\end{coro}
	\begin{proof}
		With this choice, $\varphi_P$ is a genuine representation of $G_P$. So it is unitary by Lemma~\ref{l:unitary}, and $\gamma_P=1$.
	\end{proof}

	For cyclic $G$, it follows from Theorem~\ref{t:modular} below that Corollary~\ref{c:cyclic} is the twisted Verlinde formula in \cite{DLtw,JiangSun,JiangSun2}, where $\Irr(\cC_A^0)^g\cap\Irr(\cC_A^0)^h$ is the index set of untwisted $A$-modules stable under $g$ and $h$. In general, the multipliers cannot be omitted.

	\begin{prop}\label{p:necessity}
		Let $G$ be abelian. The following are equivalent.
		\begin{enumerate}[
			label=\textup{(\roman*)},
			leftmargin=*,
			itemsep=0pt,
			topsep=0pt,
			parsep=0pt
			]
			\item $K(\cC_A)$ is commutative, that is, $X\otimes_AY\cong Y\otimes_AX$ for all $X,Y\in\cC_A$.
			\item The class of $\gamma_P$ in $H^2(G_P,\mathbb{C}^\times)$ is trivial for every $P\in\Irr(\cC_A^0)$.
			\item For some choice of the $\varphi_P$, $N_{XY}^Z=\sum_{P\in\Irr(\cC_A^0)^g\cap\Irr(\cC_A^0)^h}\frac{S_{X,P}S_{Y,P}\overline{S_{Z,P}}}{S_{A,P}}$ for all simple $X\in\cC_A(g)$, $Y\in\cC_A(h)$ and $Z\in\cC_A(gh)$.
		\end{enumerate}
	\end{prop}
	\begin{proof}
		By Theorem~\ref{t:structure}, $K(\cC_A)$ is commutative if and only if every $\mathbb{C}^{\gamma_P}[G_P]$ is commutative. For abelian $G_P$, this holds if and only if $\gamma_P$ is symmetric, that is, its class is trivial. This proves the equivalence of (i) and (ii). If (ii) holds, then we can choose the $\varphi_P$ with $\gamma_P=1$, and (iii) follows from Theorem~\ref{t:verlinde}. Conversely, the right side of (iii) is symmetric in $X$ and $Y$, and $gh=hg$. So (iii) gives $N_{XY}^Z=N_{YX}^Z$ for all $X,Y,Z$, which is (i).
	\end{proof}

	Now we identify the coefficients with the orbifold $S$-matrix. For a twisted $A$-module $X$ and homogeneous $v\in A$, we write $Z_X(v,\tau)=\tr_Xo(v)q^{L(0)-\frac{c}{24}}$. For $h\in G$, $P\in\Irr(\cC_A^0)^h$ and homogeneous $v\in A^{\langle h\rangle}$, we put
	\[
	Z_P(v,(1,h),\tau)=\tr_Po(v)\varphi_P(h)q^{L(0)-\frac{c}{24}}.
	\]
	Note that this is well defined since $\varphi_P(h)$ commutes with $o(v)$ when $hv=v$. For $X\in\Irr(\cC_A(h))$, the dual $X^*$ is the contragredient module of $X$, and it lies in $\cC_A(h^{-1})$. Since $\cC_A(h^{\pm1})\subseteq\cC_A^{(\langle h\rangle)}$, both $X$ and $X^*$ restrict to ordinary $A^{\langle h\rangle}$-modules.

	\begin{thm}\label{t:modular}
		Let $G$ be a finite group of automorphisms of a strongly rational VOA $A$, let $V=A^G$, and normalize the operators $\varphi_P$ to be unitary. Let $h\in G$ and $B=A^{\langle h\rangle}$. Then for homogeneous $v\in B$:
		\begin{enumerate}[
			label=\textup{(\roman*)},
			leftmargin=*,
			itemsep=0pt,
			topsep=0pt,
			parsep=0pt
			]
			\item for $P\in\Irr(\cC_A^0)^h$,
			\[
			Z_P(v,(1,h),\tau)=\tau^{-\mathrm{wt}[v]}\sum_{X\in\Irr(\cC_A(h))}\overline{S_{X,P}}\,Z_{X^*}\Bigl(v,-\frac{1}{\tau}\Bigr);
			\]
			\item for $X\in\Irr(\cC_A(h))$,
			\[
			Z_{X^*}\Bigl(v,-\frac{1}{\tau}\Bigr)=\tau^{\mathrm{wt}[v]}\sum_{P\in\Irr(\cC_A^0)^h}S_{X,P}\,Z_P(v,(1,h),\tau),
			\]
			and equivalently
			\[
			Z_X\Bigl(v,-\frac{1}{\tau}\Bigr)=(-\tau)^{\mathrm{wt}[v]}\sum_{P\in\Irr(\cC_A^0)^h}S_{X,P}\,Z_P(v,(1,h),\tau).
			\]
		\end{enumerate}
	\end{thm}
	\begin{proof}
		Part (ii) follows from (i) and Lemma~\ref{l:Sunitary}. By Theorem~\ref{p:orbrat}, $B$ is strongly rational. So Theorem~\ref{p:zhuins} with $\gamma=-I$ gives $Z_N(v,\tau)=(-1)^{\mathrm{wt}[v]}Z_{N^*}(v,\tau)$ for every $B$-module $N$, since the square of the $S$-matrix of $B$ is the permutation matrix of duality by Propositions~\ref{p:s} and~\ref{p:sign}. This gives the equivalent form of (ii).

		Now we prove (i). By Lemma~\ref{l:compatible}, $\rho_P$ agrees on $K(\cC_A^{(\langle h\rangle)})$ with the fusion action for the extension $B\subseteq A$. We apply Corollary~\ref{c:insertions} to this extension, the lift $\beta(P)$ and the insertion $v\in B$. By Lemma~\ref{l:S00} for $B\subseteq A$, the constant is $S^B_{00}d_B(A)=S^A_{00}$. We denote the simple $B$-modules by $M^B_j$. Since the underlying $B$-module of the dual of a right $A$-module $N$ is the contragredient module of $\underline N$, we have $\sum_j[\underline N:M^B_j]Z^B_{j^*}=Z_{N^*}$. Hence, for $Y\in\cC_A(h)$, we have
		\[
		\begin{aligned}
		\tr_P\rho_P([Y])o(v)q^{L(0)-\frac{c}{24}}
		&=\tau^{-\mathrm{wt}[v]}\sum_{L\in\Irr(\cC_A^0)}S^A_{P,L}Z_{(Y\otimes_AL)^*}\Bigl(v,-\frac{1}{\tau}\Bigr)\\
		&=\tau^{-\mathrm{wt}[v]}\sum_{X\in\Irr(\cC_A(h))}\Bigl(\sum_LS^A_{P,L}N_{YL}^X\Bigr)Z_{X^*}\Bigl(v,-\frac{1}{\tau}\Bigr).
		\end{aligned}
		\]
		The left side is $\psi_P(Y)Z_P(v,(1,h),\tau)$. In order to evaluate the inner sum, we write $N_{YL}^X=[X^*\otimes_AY\otimes_AL:A]$. Then by Theorem~\ref{t:plancherel}, \eqref{eq:psistar}, \eqref{eq:psilocal} and Lemma~\ref{l:S00}, we have
		\[
		N_{YL}^X=\sum_{P'\in\Irr(\cC_A^0)^h}S^A_{0P'}\,\overline{\psi_{P'}(X)}\psi_{P'}(Y)S^A_{P',L^*} .
		\]
		By Proposition~\ref{p:s} for $S^A$, we have $\sum_LS^A_{P,L}S^A_{P',L^*}=\delta_{P,P'}$, and hence
		\begin{equation}\label{eq:BN}
		\sum_{L\in\Irr(\cC_A^0)}S^A_{P,L}N_{YL}^X=S^A_{0P}\psi_P(Y)\overline{\psi_P(X)} .
		\end{equation}
		By Corollary~\ref{c:sectors}, we can choose $Y\in\Irr(\cC_A(h))$ with $\psi_P(Y)\ne0$. Dividing by $\psi_P(Y)$ and using $S^A_{0P}\overline{\psi_P(X)}=\overline{S_{X,P}}$, we get (i), and the proof is complete.
	\end{proof}

	The following proposition shows that the coefficients in Theorem~\ref{t:modular}(ii) are determined by the twining characters.

	\begin{prop}\label{p:twindep}
		For $h\in G$, the functions $(v,\tau)\mapsto Z_P(v,(1,h),\tau)$, $P\in\Irr(\cC_A^0)^h$, on $A^{\langle h\rangle}\times\mathbb{H}$ are linearly independent. In particular, $S^{(h)}$ is uniquely determined by Theorem~\ref{t:modular}(ii).
	\end{prop}
	\begin{proof}
		We apply Lemma~\ref{l:endodecomp} to the cyclic group $\langle h\rangle$ acting on $A$ with fixed points $B$. For $P,P'\in\Irr(\cC_A^0)^h$, we get $\Hom_B(\underline P,\underline{P'})=\bigoplus_{k\in\langle h\rangle}\Hom_{\cC_A}(P\circ k,P')$. Since $P\circ k\cong P$ for $k\in\langle h\rangle\subseteq G_P$, this space is zero for $P\ne P'$. For $P'=P$, it is the commutative algebra spanned by the powers of $\varphi_P(h)$, and its dimension is $n=\ord(h)$. Hence, as a $B$-module, $\underline P$ is the direct sum of the eigenspaces $P_\zeta$ of $\varphi_P(h)$ for $n$ distinct eigenvalues $\zeta$, and the $P_\zeta$ are pairwise inequivalent irreducible $B$-modules. Moreover, different $P\in\Irr(\cC_A^0)^h$ give disjoint sets of irreducible $B$-modules, and $Z_P(v,(1,h),\tau)=\sum_\zeta\zeta Z_{P_\zeta}(v,\tau)$ with nonzero coefficients. Since the functions $Z_N(v,\tau)$ of inequivalent irreducible $B$-modules $N$ are linearly independent by Theorem~\ref{p:zhuins}, the assertion follows.
	\end{proof}

	Recall that the orbifold $S$-matrix is defined by the transformation in Theorem~\ref{p:dlm} for the pair $(g,1)$. Theorem~\ref{t:modular}(ii) has the same form, with $M=X^*\in\cC_A(h^{-1})$, $g=h^{-1}$ and the operator $\varphi_P(h)$ on the right. We identify the modules in $\cC_A(k)$ with the $k$-twisted $A$-modules in the convention of Theorem~\ref{p:dlm} by Theorem~\ref{p:gtwist}. Then the uniqueness in Proposition~\ref{p:twindep} shows that $S_{X,P}$ is the entry of the orbifold $S$-matrix at $(X^*,P)$, with the same normalization of the operators $\varphi_P(k)$. With the opposite monodromy convention in \eqref{eq:twist}, one replaces $h$ by $h^{-1}$ throughout. Since $N_{XY}^Z=N_{Y^*X^*}^{Z^*}$, Theorem~\ref{t:verlinde} keeps its form in terms of these entries, with the multipliers and the index sets relabelled accordingly.

	\begin{proof}[Proof of Theorems~\ref{main:verlinde} and~\ref{main:smatrix}]
		Theorem~\ref{main:verlinde} is \eqref{eq:verlinde-S}. Theorem~\ref{main:smatrix} follows from Theorem~\ref{t:modular}(ii), Proposition~\ref{p:twindep} and Lemma~\ref{l:Sunitary}.
	\end{proof}

	\section{Holomorphic Extensions of Realized Drinfeld Centers}\label{sec:center}

	Let $\cA$ be a spherical fusion category whose Drinfeld center is realized by a strongly rational vertex operator algebra $V$ through a ribbon equivalence $\Phi$, and let $B$ be the canonical algebra. Suppose that $\Phi(B)$ gives a holomorphic conformal extension of $V$. Then by Theorem~\ref{main:fusion}, the character of each free right $\Phi(B)$-module, evaluated at the inverted point, is a fusion trace, and its leading term at the cusp is a spherical dimension times the vacuum character. Therefore, the positivity of characters forces positive spherical dimensions. After fixing the sign of the $S$-matrix, we get nonnegative lowest weights.

	Firstly, we fix the sign of the $S$-matrix. Let $V$ be a strongly rational VOA and $\cC=\Rep(V)$. Let $\theta_i$, $d_i$, $D$, $s$, $\xi_\cC$, $\epsilon$ and $S$ be as in Section~\ref{sec:pre}, and let $\varpi$ be the label with $\frac{s_{i\varpi}}{s_{0\varpi}}=\FP(M_i)$ for all $i$, as in Section~\ref{sec:relative}. Then $S_{0\varpi}>0$ and $h_\varpi=\min_jh_j$ by Lemma~\ref{l:least}.

	\begin{lem}\label{l:liftsign}
		Let $V$ be a strongly rational VOA of central charge $c$. Then the sign in Proposition~\ref{p:sign} is $\epsilon=\sgn(s_{0\varpi})$, and $e^{\frac{\pi\mathrm i c}{4}}=\sgn(s_{0\varpi})\xi_\cC$. If every $d_i>0$, then $\varpi=0$, $\epsilon=1$ and $h_i\ge0$ for every $i$.
	\end{lem}
	\begin{proof}
		By Lemma~\ref{l:least}, we have $\epsilon s_{0\varpi}=S_{0\varpi}>0$. Note that $s_{0\varpi}=\frac{d_\varpi}{D}$ is real and nonzero by Proposition~\ref{p:square}. So $\epsilon=\sgn(s_{0\varpi})$, and Proposition~\ref{p:sign} gives the second identity. If every $d_i>0$, then the column ratios $\frac{s_{i0}}{s_{00}}=d_i$ form a character of the fusion ring which is positive on the simple basis. By Proposition~\ref{p:fp}, this character is $\FP$. So $\varpi=0$ and $\epsilon=\sgn(\frac{1}{D})=1$. Finally, Lemma~\ref{l:least} gives $h_i\ge h_0=0$.
	\end{proof}

	Now we consider the canonical algebra of a realized center. Fix a spherical fusion category $\cA$ over $\mathbb{C}$. We denote its global dimension by $\dim(\cA)=\sum_{x\in\Irr(\cA)}d_x^2$, where $d_x$ is the spherical dimension of $x$. Recall the forgetful functor $F\colon Z(\cA)\to\cA$, its right adjoint $I$ and the canonical algebra $B=I(\one)$ in Section~\ref{sec:pre}, and the holomorphic VOAs in Section~\ref{sec:intro}. Let $\cC=Z(\cA)$, and let $V$ be a strongly rational VOA with a ribbon equivalence $\Phi\colon\cC\to\Rep(V)$. We denote the simple objects of $\cC$ by $X_j$, where $X_0=\one$ and $\Phi(X_j)=M_j$. Then $\Phi(B)=\bigoplus_jm_jM_j$ with $m_j=[B:X_j]$. We put $m=(m_j)_j$, and let $s$, $D$, $\epsilon$ and $S$ be as above. By Propositions~\ref{p:square} and~\ref{p:centerD}, we have $\dim(\cA)>0$ and $D=\dim(\cA)$.

	\begin{lem}\label{l:extension}
		Let $\cA$ be a spherical fusion category, let $V$ be a strongly rational VOA, and let $\Phi\colon Z(\cA)\to\Rep(V)$ be a ribbon equivalence. Then the algebra $\Phi(B)$ gives a holomorphic conformal extension of $V$ if and only if every nonvacuum constituent $M_j$ with $m_j>0$ has $h_j>0$.
	\end{lem}
	\begin{proof}
		By Theorems~\ref{p:btwist} and~\ref{p:ribbon}, $m_j>0$ implies $e^{2\pi\mathrm i h_j}=1$, that is, $h_j\in\mathbb{Z}$. If $h_j<0$ for some $j$ with $m_j>0$, then $\Phi(B)$ has nonzero vectors of negative weight. If $h_j=0$ for some $j\ne0$ with $m_j>0$, then $M_j$ contributes $m_ja_j(0)>0$ to the weight-zero subspace in addition to $\mathbb{C}\one$. In both cases, $\Phi(B)$ is not of CFT type. This proves the necessity.

		Conversely, assume that the condition holds. Since $m_0=1$ by Proposition~\ref{p:canalg}, we have $\Phi(B)_n=0$ for $n<0$ and $\Phi(B)_0=\mathbb{C}\one$. Since $\Phi$ is a ribbon equivalence, $\Phi(B)$ is a commutative associative algebra in $\Rep(V)$ with trivial twist by Theorem~\ref{p:btwist}, and its unit is injective because $V$ is simple. Applying Theorem~\ref{p:hkl} to $\cC=\Rep(V)$, we see that $H=\Phi(B)$ is a VOA with the conformal vector of $V$, and its vertex operator corresponds to the multiplication of $\Phi(B)$. Note that an ideal of the VOA $H$ is a submodule of $H$ regarded as a right $\Phi(B)$-module. Since $\cC_B$ is semisimple by Proposition~\ref{p:canalg} and $\End_B(B)\cong\Hom_\cC(\one,B)=\mathbb{C}$, this module is simple. Hence $H$ is simple. Since the forgetful functor preserves spherical dimensions, Proposition~\ref{p:indobj} gives
		\[
		d_{\Rep(V)}(H)=d_\cA(FI(\one))=\sum_{x\in\Irr(\cA)}d_xd_{x^*}=\dim(\cA)>0 .
		\]
		Then it follows from Theorem~\ref{p:finiteindex} that $H$ is strongly rational. By Theorem~\ref{p:localvoa} and Proposition~\ref{p:canalg}, we have $\Rep(H)\simeq\cC_B^0\simeq\VecCat$. So $H$ is holomorphic.
	\end{proof}

	Next, we invert the characters of the free modules $\Phi(X_i\otimes B)$, without assuming that $\Phi(B)$ gives a conformal extension of $V$.

	\begin{lem}\label{l:branch}
		Let $\cA$ be a spherical fusion category, let $V$ be a strongly rational VOA, and let $\Phi\colon Z(\cA)\to\Rep(V)$ be a ribbon equivalence. Then $\epsilon=1$, and the character $g_i$ of $\Phi(X_i\otimes B)$ satisfies
		\begin{equation}\label{eq:caninv}
		g_i\Bigl(-\frac{1}{\tau}\Bigr)=\sum_\ell m_\ell\,\frac{s_{i\ell}}{s_{0\ell}}\, Z_\ell(\tau).
		\end{equation}
	\end{lem}
	\begin{proof}
		By \eqref{eq:charS} and Proposition~\ref{p:sign}, we have 
		$$Z_j(-\frac{1}{\tau})=\epsilon\sum_ks_{k^*,j}Z_k(\tau)=\epsilon\sum_ks_{jk}Z_k(\tau),$$
		where we use $s_{k^*,j}=s_{j,k^*}$ and $Z_{k^*}=Z_k$. Since $-\frac{1}{\mathrm i}=\mathrm i$, the vector $Z(\mathrm i)=(Z_j(\mathrm i))_j$ satisfies $Z(\mathrm i)=\epsilon sZ(\mathrm i)$. Note that $q=e^{-2\pi}$ at $\tau=\mathrm i$, so this vector is entrywise positive. Since $s$ is symmetric, Proposition~\ref{p:canalg} gives
		\[
		0<m^{\mathsf T}Z(\mathrm i)
		=\epsilon\, m^{\mathsf T}sZ(\mathrm i)
		=\epsilon\, m^{\mathsf T}Z(\mathrm i).
		\]
		Hence $\epsilon=1$, and $Z_k(-\frac{1}{\tau})=\sum_\ell s_{k\ell}Z_\ell(\tau)$. Since $g_i=\sum_{j,k}m_jN_{ij}^kZ_k$, Proposition~\ref{p:s} gives
		\[
		g_i\Bigl(-\frac{1}{\tau}\Bigr)
		=\sum_{\ell,j,k}m_jN_{ij}^ks_{k\ell}Z_\ell(\tau)
		=\sum_\ell\frac{s_{i\ell}}{s_{0\ell}}Z_\ell(\tau)\sum_j s_{\ell j}m_j
		=\sum_\ell\frac{s_{i\ell}}{s_{0\ell}}m_\ell Z_\ell(\tau). \qedhere
		\]
	\end{proof}
	Recall the fusion trace $F_z$ in Theorem~\ref{main:fusion} and the free right $A$-modules $\alpha(X)$. When the weight condition in Theorem~\ref{main:center} holds, \eqref{eq:caninv} is Theorem~\ref{main:fusion} for the extension $H=\Phi(B)$ in Lemma~\ref{l:extension} and $Y=\alpha(M_i)$. Indeed, in this case, $H$ is its only simple local module by Proposition~\ref{p:canalg}, $S_{00}d(H)=\frac{\dim(\cA)}{D}=1$, and Proposition~\ref{p:free} identifies the right side of \eqref{eq:caninv} with $F_{[Y]}(\tau)$. The proof of Lemma~\ref{l:branch} does not use an extension.

	\begin{proof}[Proof of Theorem~\ref{main:center}]
		The equivalence follows from Lemma~\ref{l:extension}. Now suppose that the weight condition holds, and let $\ell\ne0$ with $m_\ell>0$. Then as $y\to\infty$, we have
		\[
		\frac{Z_\ell(\mathrm i y)}{Z_0(\mathrm i y)}
		=e^{-2\pi yh_\ell}\bigl(a_\ell(0)+O(e^{-2\pi y})\bigr)\to0 .
		\]
		Since $g_i$ is the character of a nonzero $V$-module, \eqref{eq:caninv} gives
		\[
		0\le\lim\limits_{y\to\infty}\frac{g_i(\frac{\mathrm i}{y})}{Z_0(\mathrm i y)}
		=m_0\frac{s_{i0}}{s_{00}}=d_{X_i},
		\]
		and Proposition~\ref{p:square} rules out $d_{X_i}=0$. Let $x\in\cA$ be simple. Then $I(x)\ne0$, so its dimension in the center is a nonempty sum of positive simple dimensions. By Proposition~\ref{p:indobj}, we have
		\[
		0<d_{I(x)}=d_{FI(x)}=\sum_{w\in\Irr(\cA)}d_w d_x d_{w^*}
		=\dim(\cA)\,d_x ,
		\]
		and since $\dim(\cA)>0$, we get $d_x>0$. This completes the proof.
	\end{proof}

	In \cite{ER}, regular vertex operator algebras which are not of CFT type and realize the Drinfeld centers of Haagerup-Izumi categories with simple objects of negative spherical dimension were announced. Strongly rational VOAs realizing the Drinfeld center of the Haagerup fusion category, their characters and their holomorphic extensions were studied in \cite{EGHI,Riesen,HuangTC,DJX26,Arh1,Arh2,AHKZ}. For a category with a simple object of negative spherical dimension, such as the Yang-Lee category in Example~\ref{e:yl}, Theorem~\ref{main:center} excludes holomorphic extensions.

	The positivity of lowest weights was proved for nonvacuum simple currents of strongly rational VOAs in \cite{DSW} and for those of order two in \cite{LiL}, and the nonnegativity was proved for twisted modules of a holomorphic VOA in \cite{Mol}. Corollary~\ref{main:holo} is related to the question in \cite{MRII} whether every strongly rational VOA which is condensable to $\mathrm{Vect}$ has positive lowest weights on its nonvacuum simple modules.

	\begin{proof}[Proof of Corollary~\ref{main:holo}]
		By Theorem~\ref{p:ribbon}, Proposition~\ref{p:extcond} and Theorem~\ref{p:finiteindex}, $W$ is condensable in the modular category $\Rep(V)$. By Theorem~\ref{p:localvoa}, we have $\Rep(V)_W^0\simeq\Rep(W)\simeq\VecCat$, so $W$ is Lagrangian by Proposition~\ref{p:locfp}. We give $\cA=\Rep(V)_W$ the spherical structure in Proposition~\ref{p:sdim}. Then Corollary~\ref{p:lag} gives a braided equivalence $G:\Rep(V)\to\cC=Z(\cA)$ such that $FG(X)=X\otimes W$ and $G(W)\cong B$ as algebras. Since $F$ preserves spherical dimensions, Proposition~\ref{p:sdim} gives 
		$$d_\cC(G(X))=d_\cA(X\otimes W)=d_{\Rep(V)}(X)$$
		for every simple $X\in\Rep(V)$. Therefore, by Proposition~\ref{p:pivotal}, $G$ preserves the pivotal structures and the twists. So $\Phi=G^{-1}$ is a ribbon equivalence, and the extension $\Phi(B)\cong W$ is holomorphic. By Theorem~\ref{main:center}, we have $d_x>0$ for every simple $x\in\cA$, and hence $d_i=d_\cA(M_i\otimes W)>0$ for every $i$. Since $V$ realizes $\cC$ through $\Phi$, Lemma~\ref{l:liftsign} gives $h_i\ge0$. This completes the proof.
	\end{proof}

	\section{Examples and Open Questions}\label{sec:examples}

	In this section, we illustrate Theorems~\ref{main:orbifold}, \ref{main:verlinde}, \ref{main:smatrix} and~\ref{main:center} by three examples, and we give two open questions at the end. The second example is the icosahedral orbifold of $L_{\mathfrak{sl}_2}(1,0)$. In this example, the $120$ simple twisted modules fuse like $SL_2(\mathbb F_5)$, and the formula in Theorem~\ref{main:verlinde} without multipliers fails on a quaternion subgroup.

	\subsection{Lattice, Affine and Virasoro VOAs}\label{ss:building}

	Our examples are built from lattice VOAs, affine VOAs, Virasoro VOAs and their tensor products and orbifolds. Now we recall some known results about these VOAs.
	The strong rationality of simple affine VOAs at positive integral level follows from \cite{FZ,DLMreg,ABD}.
	\begin{prop}\label{p:affrat}
		Simple affine VOAs at positive integral level are strongly rational.
	\end{prop}
	The integrable $\widehat{\mathfrak{sl}}_2$-modules of level $k$ are labelled by the highest weight $0\le j\le k$ of their top level, which is a finite-dimensional $\mathfrak{sl}_2$-module of dimension $j+1$.
	The following explicit formula for the $S$-matrix of the characters at level $k$ is from \cite{KP,K}.
	\begin{prop}\label{p:aff}
		For integrable $\widehat{\mathfrak{sl}}_2$ characters at level $k$, the $S$-matrix is
		\[
		S_{ij}=\sqrt{\frac{2}{k+2}}\,\sin\frac{(i+1)(j+1)\pi}{k+2}.
		\]
	\end{prop}
	For a positive-definite even lattice $L$, we denote the associated VOA by $V_L$. The simple modules of $V_L$ were described in \cite{D,FLM}.
	\begin{thm}\label{p:lattice}
		The simple modules of the VOA of a positive-definite even lattice $L$ are precisely the inequivalent coset modules $V_{L+\lambda}$, $\lambda\in L^*/L$.
	\end{thm}
	The ribbon structure of the module category of a lattice VOA is given by the discriminant form \cite{MR}.
	\begin{prop}\label{p:lribbon}
		The ribbon category of the VOA of a positive-definite even lattice is the positive pointed modular category of the discriminant group with quadratic form $\lambda\mapsto e^{\pi\mathrm i(\lambda,\lambda)}$.
	\end{prop}
	Let $L_2=\mathbb{Z}\alpha$ with $(\alpha,\alpha)=2$. Then $V_{L_2}=L_{\mathfrak{sl}_2}(1,0)$ and $\Aut(V_{L_2})=PSL_2(\mathbb{C})=\Aut(\mathfrak{sl}_2)$. The rotation group of the icosahedron gives a subgroup of $PSL_2(\mathbb{C})$ isomorphic to $A_5$. The strong rationality of the fixed-point subalgebra was proved in \cite{Xu}, and it is also a special case of Theorem~\ref{p:orbrat}.
	\begin{thm}\label{p:icos}
		For a subgroup $G\cong A_5$ of $\Aut(V_{L_2})$, the fixed-point subalgebra $V_{L_2}^G$ is strongly rational.
	\end{thm}
	In \cite{WZ}, the irreducible modules of $V_{L_2}^G$ and their quantum dimensions were determined under the assumption that $V_{L_2}^G$ is rational and $C_2$-cofinite. Rational VOAs of central charge one satisfying suitable regularity and positivity conditions were classified in \cite{GRc1}, and each of them is a rank-one lattice VOA or its fixed-point subalgebra under a finite group of automorphisms.
	The Virasoro VOA $L(-\frac{22}{5},0)$ provides an example in which the lowest weight is attained away from the vacuum, and its module category, which is called the Yang-Lee category, has a negative spherical dimension. The simple modules and the fusion rule were determined in \cite{FZ,Wang}, and the spherical dimension was recorded in \cite{MRII}.
	\begin{prop}\label{p:yl}
		The Virasoro VOA $L(-\frac{22}{5},0)$ is strongly rational of central charge $-\frac{22}{5}$, with one nonvacuum simple module $x$, of lowest weight $-\frac{1}{5}$.
	\end{prop}
	The module $x$ has the following fusion rule and spherical dimension.
	\begin{prop}\label{p:ylcat}
		In the Yang-Lee category $\Rep(L(-\frac{22}{5},0))$ the nonvacuum simple object satisfies $x^2=\one+x$ and $d_x=\frac{1-\sqrt5}{2}$.
	\end{prop}
	The unitary minimal models $L(\frac12,0)$ and $L(\frac{7}{10},0)$ are strongly rational \cite{DMZ,Wang}. Their simple modules are $L(\frac12,h)$, $h\in\{0,\frac12,\frac1{16}\}$, and $L(\frac7{10},h)$, $h\in\{0,\frac3{80},\frac1{10},\frac7{16},\frac35,\frac32\}$, respectively, and their fusion rules, which determine the quantum dimensions \cite{DJX}, were given in \cite{Wang}. We write $[h_1,h_2,h_3]=L(\frac12,h_1)\otimes L(\frac7{10},h_2)\otimes L(\frac7{10},h_3)$ and $U=[0,0,0]$. Since the lowest weights and the quantum dimensions of tensor products of modules add and multiply, respectively, we get the following result.
	\begin{prop}\label{p:minimal}
		The VOA $U$ is strongly rational, and every nonvacuum simple $U$-module has positive lowest weight. The quantum dimensions of $L(\frac12,h)$, $h=0,\frac12,\frac1{16}$, are $1,1,\sqrt2$, and those of $L(\frac7{10},h)$, $h=0,\frac32,\frac7{16}$, are $1,1,\sqrt2$.
	\end{prop}
	Recall that an Ising vector of a VOA is a vector of weight two which generates a copy of $L(\frac12,0)$ with itself as the conformal vector. For an Ising vector $e$ of a VOA $W$, let $\tau_e$ be the linear map on $W$ which acts by $-1$ on the $L(\frac12,\frac1{16})$-isotypic component of $W$ for the Virasoro algebra of $e$ and by $1$ on the other isotypic components. The following proposition from \cite{MiyGriess} shows that $\tau_e$ is an involution of the VOA, which is called the Miyamoto involution of $e$.
	\begin{prop}\label{p:miyamoto}
		Let $e$ be an Ising vector of a VOA $W$. Then $\tau_e$ is an automorphism of $W$.
	\end{prop}
	The VOAs generated by two Ising vectors were constructed in \cite{LYY}, and their possible types were determined in \cite{Sakuma}. A VOA $W$ over $\mathbb R$ is said to be of moonshine type if $W=\bigoplus_{n\ge0}W_n$ with $W_0=\mathbb R\one$ and $W_1=0$. We use the following description from \cite{JZ}.
	\begin{thm}\label{p:u4b}
		Let $W$ be a VOA over $\mathbb R$ of moonshine type with a positive definite invariant bilinear form $\langle\cdot,\cdot\rangle$ such that $\langle\one,\one\rangle=1$. Let $e,f\in W$ be Ising vectors with $\langle e,f\rangle=2^{-8}$ and $(\tau_e\tau_f)^4=1$. Then the subalgebra $\mathcal U_{4B}$ of $\mathbb{C}\otimes_{\mathbb R}W$ generated by $e$ and $f$ is a VOA, and its conformal vector is a sum $\omega=\omega^1+\omega^2+\omega^3$ of mutually orthogonal Virasoro vectors of central charges $\frac12,\frac7{10},\frac7{10}$ with $\omega^1=e$. Moreover, as a module over the subalgebra $U=[0,0,0]$ generated by $\omega^1,\omega^2,\omega^3$,
		\[
		\mathcal U_{4B}\cong[0,0,0]\oplus[\tfrac12,\tfrac32,0]\oplus[\tfrac1{16},\tfrac7{16},\tfrac32].
		\]
	\end{thm}

	\subsection{Examples}\label{ss:examples}

	Firstly, we apply Theorem~\ref{main:orbifold} to an extension generated by two Ising vectors, and we use the Miyamoto involutions in Proposition~\ref{p:miyamoto} and the decomposition in Theorem~\ref{p:u4b}. We show that this extension is not a group orbifold, although it has a nontrivial automorphism fixing the subalgebra $U$ generated by $\omega^1,\omega^2,\omega^3$.

	\begin{example}\label{e:u4b}{\em
		Let $W$ be a VOA over $\mathbb R$ of moonshine type with a positive definite invariant bilinear form normalized by $\langle\one,\one\rangle=1$, and let $e,f\in W$ be Ising vectors with $\langle e,f\rangle=2^{-8}$ and $(\tau_e\tau_f)^4=1$, where $\tau_e$ and $\tau_f$ are their Miyamoto involutions. Let $A=\mathcal U_{4B}$ be the subalgebra of $\mathbb{C}\otimes_{\mathbb R}W$ generated by $e$ and $f$, and let $U\subset A$ be the subalgebra generated by the Virasoro vectors $\omega^1=e$, $\omega^2$ and $\omega^3$ in Theorem~\ref{p:u4b}. Then $U\cong[0,0,0]$, and 
		$$A\cong[0,0,0]\oplus\left[\frac12,\frac32,0\right]\oplus\left[\frac1{16},\frac7{16},\frac32\right]$$
		as $U$-modules. By Proposition~\ref{p:minimal}, $U$ is strongly rational, every nonvacuum simple $U$-module has positive lowest weight, and the three summands of $A$ have quantum dimensions $1,1,2$. Hence $d(A)=4$ and $\sum_im_i^2=3$. By Proposition~\ref{p:condensable}, $A$ is condensable in $\cC=\Rep(U)$.

		Since $\dim\End_U(A)=3\ne4=d(A)$, it follows from Theorem~\ref{main:orbifold} that $U$ is not the fixed-point subalgebra of a finite group of automorphisms of $A$. By Proposition~\ref{p:autvoa} and Corollary~\ref{c:orbineq}, the automorphisms of $A$ fixing $U$ pointwise form the group $\Aut^{\mathrm{alg}}_\cC(A)$, and its order is at most three. By Proposition~\ref{p:miyamoto}, the involution $\tau_e$ fixes $U$ pointwise, and it is nontrivial on $[\frac1{16},\frac7{16},\frac32]$. Note that a group of order at most three which contains an involution has order two. So this group is $\langle\tau_e\rangle\cong\mathbb{Z}_2$, and its fixed-point subalgebra is $[0,0,0]\oplus[\frac12,\frac32,0]\ne U$.

		By Theorem~\ref{p:canonical}, $\cC_A$ has $\sum_im_i^2=3$ components $\cM$. By Theorem~\ref{p:canonicalaut} and Lemma~\ref{lem:index}, $\cC_A^0$ and $\cC_A(\tau_e)$ are components with $d_A(\bar g_\cM)=1$. By Lemma~\ref{lem:gsum}, the sum of the values $d_A(\bar g_\cM)$ is $d(A)=4$. So the third component $\cM$ has $d_A(\bar g_\cM)=2$. Then by Lemma~\ref{lem:index} and Corollary~\ref{c:autcrit}, for every simple right $A$-module $X$ in this component, $X^*\otimes_AX$ is not local, and $T=\frac{\rho([X])}{d_A(X)}$ satisfies $\tau_A(T^*T)=\frac{1}{2}$.}
	\end{example}

	Secondly, we apply Theorems~\ref{main:verlinde} and~\ref{main:smatrix} to an orbifold by a nonsolvable group.

	\begin{example}\label{e:icos}{\em
		Let $A=L_{\mathfrak{sl}_2}(1,0)=V_{L_2}$ with $L_2=\mathbb{Z}\alpha$ and $(\alpha,\alpha)=2$. Let $\hat G\subset SU(2)$ be the binary icosahedral group, which is of order $120$ and isomorphic to $SL_2(\mathbb F_5)$, and let $G\cong A_5$ be its image in $PSL_2(\mathbb{C})=\Aut(\mathfrak{sl}_2)$. Then $G$ acts on $A$. By Theorem~\ref{p:icos}, $V=A^G$ is strongly rational, so the irreducible $V$-modules and their quantum dimensions are those determined in \cite{WZ}. For the tetrahedral subgroup, see \cite{DJ13,DJJJY}. In conformal field theory, this orbifold of the $SU(2)$ level-one model is one of the three exceptional theories of central charge one \cite{Ginsparg,EL}; see also \cite{GRc1}. 
		
		For $g\in G$, we fix a lift $\hat g\in\hat G$ with $\hat 1=1$, and we define $\epsilon(g,h)\in\{\pm1\}$ by $\hat g\hat h=\epsilon(g,h)\widehat{gh}$. By Theorem~\ref{p:lattice} and Propositions~\ref{p:aff} and~\ref{p:lribbon}, we have $\Irr(\cC_A^0)=\{A,J\}$ with $J=L_{\mathfrak{sl}_2}(1,1)=V_{\frac{\alpha}{2}+\mathbb{Z}\alpha}$, and
		\[
		d_A(J)=1,\quad \dim(\cC_A^0)=2,\quad S^A=\frac{1}{\sqrt2}\begin{pmatrix}1&1\\1&-1\end{pmatrix}.
		\]
		Since every $L(0)$-eigenspace of $J$ is a finite-dimensional $\mathfrak{sl}_2$-module, $J$ carries an action $\pi$ of $SL_2(\mathbb{C})$ with $\pi(x)Y_J(a,z)\pi(x)^{-1}=Y_J(\mathrm{Ad}(x)a,z)$. Since all $\mathfrak{sl}_2$-weights of $J$ are odd, we have $\pi(-1)=-\id_J$. Hence $G_A=G_J=G$, and we take $\varphi_A(g)=g$ and $\varphi_J(g)=\pi(\hat g)$. These operators have finite order, so they are normalized as in Lemma~\ref{l:unitary}, and $\gamma_A=1$ and $\gamma_J=\epsilon$. 
		
		Now we show that $\cC_A$ is pointed with fusion group $\hat G\cong SL_2(\mathbb F_5)$, and the twisted Verlinde formula is the multiplication of $\hat G$. By Corollary~\ref{c:sectors}, each $\cC_A(h)$ has exactly two simple objects. Since $\FP(\cC_A(h))=\FP(\cC_A^0)=2$, these simple objects have Frobenius-Perron dimension one by Proposition~\ref{p:grading}. So all $120$ simple objects are invertible, and they form a group $\Gamma$ with the central subgroup $\{A,J\}$ and $\Gamma/\{A,J\}\cong G$. By Theorem~\ref{t:graded}, we have $\psi_J(X\otimes_AY)=\epsilon(g,h)\psi_J(X)\psi_J(Y)$ for $X\in\cC_A(g)$ and $Y\in\cC_A(h)$, and $\psi_J(J)=\frac{S^A_{J,J}}{S^A_{0J}}=-1$ by \eqref{eq:psilocal}. Hence $X\mapsto d_A(X)$ and $X\mapsto\psi_J(X)^2$ are homomorphisms $\Gamma\to\mathbb{C}^\times$ which are trivial on $\{A,J\}$. Since $A_5$ is perfect, they are trivial. So $d_A(X)=\psi_A(X)=1$ and $\psi_J(X)=\pm1$ for every simple $X$. By Corollary~\ref{c:sectors}, the two simple objects of $\cC_A(h)$ have different values of $\psi_J$. For $u=\pm\hat h\in\hat G$, let $X_u\in\Irr(\cC_A(h))$ be the one with $\psi_J(X_u)=\pm1$, that is, $\rho_J([X_u])=\pi(u)$. Then $S_{X_u,A}=\frac{1}{\sqrt2}$ and $S_{X_u,J}=\pm\frac{1}{\sqrt2}$, and Theorem~\ref{main:verlinde} gives
		\[
		N_{X_uX_v}^{X_w}=\frac12\bigl(1+\epsilon(g,h)\,\psi_J(X_u)\psi_J(X_v)\psi_J(X_w)\bigr)=\delta_{w,uv}
		\]
		for $u,v,w\in\hat G$ with images $g,h,gh$, since $uv=\psi_J(X_u)\psi_J(X_v)\epsilon(g,h)\widehat{gh}$ and $w=\psi_J(X_w)\widehat{gh}$. Hence $X_u\otimes_AX_v\cong X_{uv}$, the map $u\mapsto X_u$ is an isomorphism $\hat G\cong\Gamma$, and $K(\cC_A)\cong\mathbb{C}[SL_2(\mathbb F_5)]$. In the classification of $G$-crossed braided extensions \cite{ENO10}, the group $\Gamma$ is determined by the symmetry fractionalization class \cite{BBCW}, and in this case, this class is the nontrivial element of $H^2(A_5,\mathbb{Z}/2\mathbb{Z})\cong\mathbb{Z}/2\mathbb{Z}$. Moreover, Theorem~\ref{main:smatrix} gives
		\[
		Z_{X_u^*}\Bigl(v,-\frac{1}{\tau}\Bigr)=\frac{\tau^{\mathrm{wt}[v]}}{\sqrt2}\Bigl(\tr_Ao(v)h\,q^{L(0)-\frac{c}{24}}+\tr_Jo(v)\pi(u)q^{L(0)-\frac{c}{24}}\Bigr)\quad\text{for }v\in A^{\langle h\rangle}.
		\]

		The multipliers cannot be omitted. Indeed, the preimage in $\hat G$ of a Klein four-subgroup of $G$ is a quaternion group $\{\pm1,\pm\mathbf i,\pm\mathbf j,\pm\mathbf k\}$, and $X_{\mathbf i}\otimes_AX_{\mathbf j}\cong X_{\mathbf k}$, while $X_{\mathbf j}\otimes_AX_{\mathbf i}\cong X_{-\mathbf k}$. Since the images of $\mathbf i$ and $\mathbf j$ in $G$ commute, the formula in Theorem~\ref{main:verlinde} without the multipliers would be symmetric in $X$ and $Y$ for these modules, as in the proof of Proposition~\ref{p:necessity}. So it fails for every choice of the operators $\varphi_P$.

		The insertions cannot be omitted in Proposition~\ref{p:twindep} either. Let $g\in G$ be an involution. Then $\hat g$ is conjugate in $SU(2)$ to $\mathrm{diag}(\mathrm i,-\mathrm i)$, and the character of the irreducible $SU(2)$-module of highest weight $n$ takes the value $\sin\frac{(n+1)\pi}{2}$ at this element. This value vanishes for odd $n$. Since every $L(0)$-eigenspace of $J$ is a sum of such modules, we have $Z_J(\one,(1,g),\tau)=0$. Hence both simple objects of $\cC_A(g)$ have the character $\frac{1}{\sqrt2}Z_A(\one,(1,g),-\frac{1}{\tau})$, and only insertions can detect the column of $J$ in $S^{(g)}$.

		Both phenomena involve only a Klein four-subgroup or a subgroup of order two of $G$. Hence they should also occur for other finite groups of automorphisms containing such subgroups, for instance, for the tetrahedral and octahedral groups acting on $L_{\mathfrak{sl}_2}(1,0)$. More generally, the multipliers should be needed whenever some $\gamma_P$ is not symmetric on a pair of commuting elements of $G_P$, and the insertions should be needed whenever some twisted trace $Z_P(\one,(1,h),\tau)$ vanishes.}
	\end{example}

	Note that a twisted $A$-module $X$ and its contragredient module $X^*$ have the same character, so the dual in Theorem~\ref{t:modular}(ii) matters only for insertions of odd weight. For $h=1$ and $X=L\in\Irr(\cC_A^0)$, we have $S_{L,P}=S^A_{P,L^*}=S^A_{L^*,P}$ by \eqref{eq:S} and \eqref{eq:psilocal}, and Theorem~\ref{t:modular}(ii) is Theorem~\ref{p:zhuins} for $A$ and the $A$-module $L^*$. If $A=V_L$ is a lattice VOA and $v=\alpha(-1)\one$ with $\alpha\in\mathbb{C}\otimes_{\mathbb{Z}} L$, then $Z_{-\lambda+L}(v,\tau)=-Z_{\lambda+L}(v,\tau)$. So $X^*$ cannot be replaced by $X$ in Theorem~\ref{t:modular}(ii).

	Finally, we show that Theorem~\ref{main:center} excludes holomorphic extensions when the fusion category has a simple object of negative spherical dimension.

	\begin{example}\label{e:yl}{\em
		Let $\cA$ be the Yang-Lee category $\Rep(L(-\frac{22}{5},0))$, regarded as a spherical fusion category. By Proposition~\ref{p:ylcat}, its nonvacuum simple object has negative spherical dimension. Hence, by Theorem~\ref{main:center}, for every strongly rational VOA $V$ and every ribbon equivalence $\Phi\colon Z(\cA)\to\Rep(V)$, the algebra $\Phi(B)$ does not give a holomorphic conformal extension of $V$.}
	\end{example}

	\subsection{Open Questions}\label{sec:questions}

	The results in Section~\ref{sec:trace} suggest two directions for a finite conformal extension $V\subset A$ of vertex operator algebras. One is to drop the positivity of lowest weights, and the other is to replace finite groups by finite hypergroups, as for finite index subnets of conformal nets \cite{Bi}; see also \cite{GR}.

	\begin{question}\label{q:negative}{\em
		Let $V\ne\mathbb{C}\one$ be a strongly rational vertex operator algebra such that some nonvacuum simple $V$-module has nonpositive lowest weight, and let $V\subset A$ be a finite conformal extension of CFT type such that $A$ is condensable in $\Rep(V)$. Theorem~\ref{t:leading} gives $\tau_A\circ\rho$, but the dimensions $d_A$ can fail to be positive. Is there an analogue of Proposition~\ref{prop:orth} with the spherical dimensions replaced by Frobenius-Perron dimensions?}
	\end{question}

	For the second direction, we ask the following question.

	\begin{question}\label{q:hypergroup}{\em
		Let $V\ne\mathbb{C}\one$ be a strongly rational VOA such that every nonvacuum simple $V$-module has positive lowest weight, and let $V\subset A$ be a finite conformal extension of CFT type such that $A$ is condensable in $\Rep(V)$. Do the components $\cM$ of $\cC_A$, with the products of the elements $\bar g_\cM$ in the ring $e_1K(\cC_A)$ and with the weights $d_A(\bar g_\cM)$, form a hypergroup as for conformal nets, whose fixed points in $A$ are $V$? The extension $U\subset\mathcal U_{4B}$ of Example~\ref{e:u4b}, whose three components have $d_{\mathcal U_{4B}}(\bar g_\cM)=1,1,2$, is a first case that is not a group orbifold.}
	\end{question}

	\flushbottom

\end{document}